\documentclass{article}
\usepackage[utf8]{inputenc}
\usepackage[T1]{fontenc}
\usepackage{amsmath,amssymb,amsthm,amscd}
\usepackage{mathrsfs}
\usepackage{tikz-cd}
\usetikzlibrary{matrix,arrows,decorations.pathmorphing}
\usepackage{enumitem}
\setlist[description]{leftmargin=\parindent,labelindent=\parindent}
\usepackage{xcolor}
\usepackage{fullpage}
\usepackage{url}
\usepackage{cite}
\usepackage{booktabs}
\usepackage[colorlinks=true,linkcolor=blue!60!black,citecolor=green!45!black,urlcolor=blue!60!black]{hyperref}
\usepackage{sample}
\numberwithin{equation}{section}

\title{Equivariant Levi isomorphism}
\author{ Wenqing Wei
  \and
  Peisheng Yu
}

\newcommand{\Addresses}{{
  \bigskip
  \footnotesize

  Wenqing Wei, \textsc{University of California Berkeley, Department of Mathematics, Berkeley, CA, 94720, USA}\par\nopagebreak
  \textit{E-mail address}, Wenqing Wei: \texttt{weiwenqing@berkeley.edu}

  \medskip

  Peisheng Yu, \textsc{University of California Berkeley, Department of Mathematics, Berkeley, CA, 94720, USA}\par\nopagebreak
  \textit{E-mail address}, Peisheng Yu: \texttt{peishengyu@berkeley.edu}

}}

\date{}

\begin{document}

\maketitle

\begin{abstract}
For a Levi subgroup $\check L\subset\check G$, the $\check L(\mathcal O)\rtimes\Gm$-equivariant costalk restriction of spherical perverse sheaves from $\Gr_{\check G}$ to $\Gr_{\check L}$ was described in \cite{macerato2026equivariantlevirestriction}, by the ring $D_\hbar(G/U,\psi_L)$ of partially Whittaker twisted differential operators on the base affine space $G/U$. We prove that this agrees with the quantization of Ginzburg's formula \cite{ginzburg2025pointwisepurityderivedsatake}, that there is an isomorphism of algebras over $U_\hbar(\g)$:
\[
D_\hbar(G/U,\psi_L)\ \cong\ \big(\W_{L,\hbar}\otimes_{Z_\hbar(\g)}D^\psi_\hbar(G/N)\big)^{Z_\hbar(\g)} .
\]
We give two proofs: the first one by localization at the height-one primes of $\mathrm H_{\check T\times\Gm}(\pt)$, using \cite{macerato2026equivariantlevirestriction} and Gannon's classical theorem \cite{Gannon_2025}. The second one following Ginzburg--Kazhdan, through a relative Miura bimodule, the Iwahori filtration of $\mathrm H^{\check T\times\Gm}_{BM}(\Gr_{\check L})$ and a deformation argument. As a by-product:
\[
D_\hbar(G/U)\ \cong\ \big(D_\hbar(T)\otimes_{Z_\hbar(\lfr)}D_\hbar(G/U,\psi_L)\big)^{Z_\hbar(\lfr)} .
\]
The first isomorphism yields an action of $N_W(W_L)/W_L$ on $D_\hbar(G/U,\psi_L)$, which is the Gelfand--Graev action for $L=T$. The second isomorphism intertwines it with the Gelfand--Graev action on $D_\hbar(G/U)$.
\end{abstract}

\tableofcontents

\section{Introduction}

\subsection{The isomorphism}
Let $\check G$ be a connected reductive group over $\C$, and $G$ its Langlands dual. Objects on the automorphic side carry a check. For $\rho:\check H\to\check G$, Ginzburg \cite{ginzburg2025pointwisepurityderivedsatake} computed the $!$-restriction of the regular perverse sheaf:
\begin{equation}\label{eq:ginzburg}
\mathrm H_{\check H(\mathcal O)}\big(\Gr_{\check H},\rho^!\IC_{\reg}\big)\ \cong\ \Oc\big(Wh_G(J_H)\big),
\qquad Wh_G(J_H)=\big(J_H\times_{\cc_G}T^*_\psi(G/\bar U)\big)/\!\!/J_G ,
\end{equation}
where $J_H$, $J_G$ are the regular centralizers, and $T^*_\psi(G/\bar U)\cong G\times\cc_G$ is the Whittaker cotangent bundle. Their quantizations are:
\[
\Oc(J_H)\ \rightsquigarrow\ \W_{H,\hbar},\qquad
\Oc(T^*_\psi(G/\bar U))\ \rightsquigarrow\ D^\psi_\hbar(G/\bar U),\qquad
\C[\cc_G]\ \rightsquigarrow\ \Zg,
\]
Here $\W_{H,\hbar}$ is the bi-Whittaker reduction of $D_\hbar(H)$ (Definition~\ref{def:W}); by \cite{BFM2005}, it is $\mathrm H^{\check H(\mathcal O)\rtimes\Gm}_{BM}(\Gr_{\check H})$. Taking $J_G$-invariants become taking $\Zg$-equalizer (\S\ref{sec:qhr}).

Let $\check L\subset\check G$ be a Levi subgroup, dual to $L\subset G$, $P=L\cdot U_P\supset B=T\cdot U$, $\psi_L$ a character of $U$ trivial on $U_P$ and non-degenerate on $U_L=U\cap L$, $N:=U_L\bar U_P$, and $\psi$ a non-degenerate character of $N$, extending $\psi_L|_{U_L}$ (\S\ref{sec:groups}). By \cite{macerato2026equivariantlevirestriction} (Theorem~\ref{thm:G}), the $\check L(\mathcal O)\rtimes\Gm$-equivariant version of the left side of \eqref{eq:ginzburg} for the Levi case, $\check H=\check L$ is:
\[
\cD:=D_\hbar(G/U,\psi_L),
\]
It is an algebra over $U_\hbar(\g)\otimes\Zl$. Left translations give $i:U_\hbar(\g)\to\cD$, right translations give $\mu:\Zl\to\cD$ (\S\ref{sec:structures}). Similarly, $D^\psi:=D^\psi_\hbar(G/N)$ is an algebra over $U_\hbar(\g)\otimes\Zg$, via $i^\psi$ and $\mu^\psi$.

\begin{theorem}\label{thm:main}
There is a $G$-equivariant isomorphism of graded $\C[\hbar]$-algebras:
\begin{equation}\label{eq:main}
    \Phi_\hbar:\ D_\hbar(G/U,\psi_L)\ \xrightarrow{\ \sim\ }\ \cB:=\big(\W_{L,\hbar}\otimes_{\Zg}D^\psi_\hbar(G/N)\big)^{\Zg},
\end{equation}
such that, for $x\in U_\hbar(\g)$ and $z\in\Zl$, we have:
\begin{equation}\label{eq:main-strong}
\Phi_\hbar(i(x))=1\otimes i^\psi(x),\qquad \Phi_\hbar(\mu(z))=z\otimes1 .
\end{equation}
Here $\Zg$ acts on $\W_{L,\hbar}$ through $\hc^L_G:\Zg\to\Zl$ (Lemma~\ref{lem:relHC}). The tensor product identifies the parameter structure $\sP$ of $\W_{L,\hbar}$, with the left structure $\sL$ of $D^\psi$; the equalizer compares the characteristic structure $\sC$, with the right structure $\sR$ (Remark~\ref{rem:convention}). At $\hbar=1$: $D(G/U,\psi_L)\cong(\W_{L}\otimes_{Z(\g)}D^\psi(G/N))^{Z(\g)}$.
\end{theorem}

Modulo $\hbar$, $\Phi_\hbar$ is Gannon's isomorphism of $\Sym(\g)\otimes\C[\cc_L]$-algebras: $\Oc(X)\cong\Oc(J_L\times_{\cc_G}T^*_\psi(G/N))^{J_G}$, $X=T^*(G/U,\psi_L)$ \cite{Gannon_2025}. Thus, \eqref{eq:main-strong} quantizes the compatibility with the moment map $X\to\g^*$, and with $X\to\cc_L$. Conjugating by $w_0^L$ (Remark~\ref{rem:w0L}), \eqref{eq:main} reads:
\begin{equation}\label{eq:main2}
D_\hbar(G/\Uo,\psio)\cong(\W_{L,\hbar}\otimes_{\Zg}D^{\psi'}_\hbar(G/\bar U))^{\Zg},
\end{equation}
which is the form used in \cite{Gannon_2025}. For $L=T$, Theorem~\ref{thm:main} is \cite[Theorem 1.2.2]{ginzburg2022differentialoperatorsgugelfandgraev}.

\subsection{Relative Ginzburg--Kazhdan isomorphism}\label{sec:intro-rel}
Replace $\check L\subset\check G$, by $\check T\subset\check L$. Recall that $D_\hbar(T)=\W_{T,\hbar}\supset\St=U_\hbar(\tfr)$, with right and left multiplication by $\St$ as $\sP$ and $\sC$. Let $\mu_T:\St\to D_\hbar(G/U)$ be given by right translations.

\begin{theorem}\label{thm:relmain}
There is a $G$-equivariant isomorphism of graded $\C[\hbar]$-algebras:
\begin{equation}\label{eq:relmain}
\Phi^T_\hbar:\ D_\hbar(G/U)\ \xrightarrow{\ \sim\ }\ \cB^T:=\big(D_\hbar(T)\otimes_{\Zl}D_\hbar(G/U,\psi_L)\big)^{\Zl},
\end{equation}
such that, $\Phi^T_\hbar(i(x))=1\otimes i(x)$ for $x\in U_\hbar(\g)$, and $\Phi^T_\hbar(\mu_T(s))=s\otimes1$ for $s\in\St$. Here $\Zl$ acts on $D_\hbar(T)$ on both sides through $\hc_L:\Zl\to\St$, with the conventions of Theorem~\ref{thm:main}. At $\hbar=1$: $D(G/U)\cong(D(T)\otimes_{Z(\lfr)}D(G/U,\psi_L))^{Z(\lfr)}$.
\end{theorem}

For $L=T$, \eqref{eq:relmain} is the weight decomposition of $D_\hbar(G/U)$ (Remark~\ref{rem:deltaT}); for $L=G$ it is again \cite[Theorem 1.2.2]{ginzburg2022differentialoperatorsgugelfandgraev}. Geometrically it is transitivity of \eqref{eq:ginzburg} along $\check T\subset\check L\subset\check G$ (\S\ref{sec:geo-trans}).

\subsection{The Weyl group action}\label{sec:intro-weyl}
Let $\Omega_L:=\{w\in W:\ w\Delta_L=\Delta_L\}$, so that $N_W(W_L)=W_L\rtimes\Omega_L$, and $\Omega_L\cong N_{\check G}(\check L)/\check L$. The group $N_W(W_L)$ acts on $\Gr_{\check L}$ through $\Omega_L$, hence on $\W_{L,\hbar}$ by automorphisms $\sigma_w$, fixing the image of $\Zg$. Transport the action through \eqref{eq:main} gives:

\begin{theorem}\label{thm:weyl-intro}
\begin{enumerate}[label=(\alph*)]
\item $N_W(W_L)$ acts on $D_\hbar(G/U,\psi_L)$ through $\Omega_L$, by $G$-equivariant graded algebra automorphisms $\sigma^{\cD}_w$, such that:
\[
\sigma^{\cD}_w(i(x))=i(x),\qquad \sigma^{\cD}_w(\mu(z))=\mu(wz)\qquad(x\in U_\hbar(\g),\ z\in\Zl),
\]
Intertwine with: $\Phi_\hbar\circ\sigma^{\cD}_w=(\sigma_w\otimes1)\circ\Phi_\hbar$. Modulo $\hbar$, it acts on $X$ over $\g^*$, which covers the action $w:\cc_L\to\cc_L$.
\item For $L=T$, $\Omega_T=W$, and $\sigma^{D_\hbar(G/U)}$ is the Gelfand--Graev action, $\mathrm{GK}$, of \cite{ginzburg2022differentialoperatorsgugelfandgraev}.
\item For $w\in N_W(W_L)$, we have: $\ \Phi^T_\hbar\circ\mathrm{GK}_w=(w\otimes\sigma^{\cD}_w)\circ\Phi^T_\hbar$. For $w\in W_L$, this says that $\mathrm{GK}_w$ acts on the first factor $D_\hbar(T)$ only.
\end{enumerate}
\end{theorem}

\subsection{Strategy}\label{sec:strategy}
The maps we construct are:
\[
\begin{tikzcd}[column sep=large,row sep=small]
\cD\arrow[r,"\delta"]&\cD^\natural:=(\W_{L,\hbar}\otimes_{\Zl}\cD)^{\Zl}\arrow[r,"\kappa=\mathrm{id}\otimes\nu"]&\cB,\\
D_\hbar(G/U)\arrow[r,"\delta^T"]&(D_\hbar(T)\otimes_{\St}D_\hbar(G/U))^{\St}\arrow[r,"\kappa^T=\mathrm{id}\otimes\nu'"]&\cB^T,
\end{tikzcd}
\]
with $\Phi_\hbar=\kappa\circ\delta$, $\Phi^T_\hbar=\kappa^T\circ\delta^T$. Here, $\delta$ is a coaction of $\W_{L,\hbar}$ (constructed in \S\ref{sec:coaction}), $\delta^T$ is the weight decomposition, and $\nu:\cD\to\Nn$, $\nu':D_\hbar(G/U)\to\Nn^T$ are the Miura maps. These are given by the action on the generators: $1_{\Nn}, 1_{\Nn^T}$, of the Miura bimodules $\Nn$, $\Nn^T$. They are $\Tor$-groups over $D_\hbar(G)$ (\S\ref{sec:miura}).
\begin{itemize}
\item \emph{Base change} along $\Zl\to\St$, turns $\kappa$ into maps $\tilde\kappa:\widetilde D_V\to\widetilde{\cB}_V$, between reflexive $\St$-modules, $V\in\Rep(G)$, which are equalizers in $\HH_L\otimes_{\St}\tE_H$, $\HH_L=\mathrm H^A_{BM}(\Gr_{\check L})$ (\S\S\ref{sec:kappa}, \ref{sec:generic-sat}). Generically everything splits into the twisted equalizers $\tE_H^{(\lambda)}$.
\item \emph{Classical limit} (\S\ref{sec:classical}): 
At $\hbar=0$, $\Phi_0$ is Gannon's isomorphism, and the Miura maps are pull-backs along maps of torsors (Corollary~\ref{cor:clGK}).
\item \emph{Theorem~\ref{thm:relmain}} (\S\ref{sec:relGK}): deformation of the classical statement, eigenspace by eigenspace.
\item \emph{Proof I} (\S\ref{sec:proofI}): $\tilde\kappa$ is an isomorphism at each height-one prime. Off the $\alpha$-walls since $\nu$ is (by \cite{macerato2026equivariantlevirestriction}), at the $\alpha$-walls by Nakayama over $(\St)_{(\check\alpha,\hbar)}$.
\item \emph{Proof II} (\S\ref{sec:proofII}): the Iwahori filtration of $\HH_L$. $\gr\tilde\kappa=\bigoplus_\eta\tilde\nu^{(\eta)}$ is an isomorphism by deformation. Surjectivity of the leading coefficients by an $\mathrm{Ext}^1$-argument (combining with Broer's theorem, $W$-symmetry, localize to rank one).
\item \emph{The coaction} (\S\ref{sec:coaction}): construction of $\delta$ by Kostant--Whittaker reduction of $D_\hbar(L)\otimes_{U_\hbar(\lfr)}p_*\mathcal D_{G/U_P}$, and $\delta$ is an isomorphism.
\item \emph{The Weyl group} (\S\ref{sec:weyl}): Theorem~\ref{thm:weyl-intro}, by a torsor computation at $\hbar=0$, and a rigidity argument.
\end{itemize}
Proof I uses \ref{I1}, \ref{I2} and not \S\ref{sec:relGK}; Proof II uses \S\ref{sec:relGK} and not \ref{I2}. Section~\ref{sec:geometry} explains the geometry behind the constructions and is not used elsewhere.

\subsection*{Acknowledgements}
The second author is grateful to his advisor, David Nadler, for his generous mathematical support. We thank David for many helpful discussions about the proof, for sharing his ideas and view points, and for pointing out many gaps in the draft, at the very early stage of this work. This work is motivated by \cite{ginzburg2022differentialoperatorsgugelfandgraev},\cite{ginzburg2025pointwisepurityderivedsatake}, in order to double-check our main result in \cite{macerato2026equivariantlevirestriction}. From formulation, to methods, and proofs, this work is done by the authors, including all the calculations and possible errors. The authors only used open-source AI for fact-checking, recalling existing theory, and reviewing the draft.

\section{Notation and preliminaries}\label{sec:notation}

\subsection{Groups}\label{sec:groups}
Let $G$ be connected reductive over $\C$, with torus and Borel: $T\subset B=T\cdot U$. Denote by $\bar U$, the opposite unipotent, and by: $\Phi\supset\Phi^+\supset\Delta$, the roots. Let $\rho$ be the half-sum of positive roots, $W$ the Weyl group. Let $\Delta_L\subset\Delta$, $P=L\cdot U_P\supset B$, be the standard parabolic subgroup, with Levi subgroup $L\supset T$. Let $\Phi_L\subset\Phi$ be the roots of $L$, $U_L=U\cap L$, $\bar U_L=\bar U\cap L$, so that: $\ufr=\ufr_L\oplus\ufr_P$, and $\ub=\ub_L\oplus\ub_P$. Denote:
\[
\zfr=\mathrm{Lie}\,Z(L),\quad W_L\subset W,\quad \rho_L=\frac12\sum_{\beta\in\Phi_L^+}\beta,\quad \rho_P=\rho-\rho_L
\]
Then we have: $w\rho_P=\rho_P$, for $w\in W_L$. Similarly, $\rho^\vee$ and $\rho^\vee_L$ denote the half-sums of the positive coroots of $G$ and of $L$, and $\rho^\vee_P:=\rho^\vee-\rho^\vee_L$. Put $n_L:=\dim\ufr_L$, and $n_P = \dim\ufr_P$. Throughout, $\alpha$ denotes a root in $\Phi\smallsetminus\Phi_L$, $\beta$ a root in $\Phi_L$, and $\gamma \in \Phi$ an arbitrary root.

Fix a character $\psi_L$ of $\ufr$, with $\psi_L|_{\ufr_P}=0$ and $\psi_L(e_\beta)\neq0$ for $\beta\in\Delta_L$. Let $w_0^L\in N_L(T)$ represent the longest element of $W_L$, and put:
\[
\nfr:=\ufr_L\oplus\ub_P=\Ad( w_0^L)(\ub),\qquad N:=U_L \cdot \bar U_P ,
\]
Then $\nfr$ is a maximal unipotent subalgebra, and $N$ is a maximal unipotent subgroup. The simple root vectors of $\nfr$, with respect to the Borel $\bfr_\nfr :=\tfr\oplus\nfr$, are: $e_\beta$, $\beta\in\Delta_L$, and $f_{w_0^L\alpha}$, $\alpha\in\Delta\smallsetminus\Delta_L$. Let $\psi$ be a character of $\nfr$, non-zero on all of these, with $\psi|_{\ufr_L}=\psi_L|_{\ufr_L}$. Since $w_0^L\alpha$ is the highest root of its $L$-string,
\begin{equation}\label{eq:normalize}
[\ufr_L,\ub_P]\subset\ub_P\quad\text{and}\quad\psi([\ufr_L,\ub_P])=0 .
\end{equation}

\begin{remark}\label{rem:w0L}
$\Ad(w_0^L)$ normalizes $U_P,\bar U_P$, and swaps $U_L,\bar U_L$. It carries $(U,\psi_L)$ to $(\Uo,\psio)$, where $\Uo:=U_P\bar U_L$, $\psio:=\psi_L\circ\Ad( w_0^L)^{-1}$. $\psio$ is non-degenerate on $\bar U_L$, trivial on $U_P$. $\Ad(w_0^L)$ also carries $(N,\psi)$ to $(\bar U,\psi')$, $\psi'$ non-degenerate on $\bar U$. Right translation by $w_0^L$ gives: $D_\hbar(G/U,\psi_L)\cong D_\hbar(G/\Uo,\psio)$, and $D^\psi_\hbar(G/N)\cong D^{\psi'}_\hbar(G/\bar U)$, compatibly with the left $U_\hbar (\g)$-structure given by $i$, and with right $\Zl$, $\Zg$ structures (on which $\Ad(w_0^L)$ is trivial). The pair $(\Uo,\psio)$ is the one of \cite{Gannon_2025} and \cite[\S4.4]{bezrukavnikov2008equivariantsatake}.
\end{remark}

On the dual side (the automorphic side): $\check T \subset \check{L} \subset \check{G}$, denote by $A:=\check T\times\Gm$ the extended torus, and $\Lambda:=X_*(\check T)=X^*(T)$ the coweight lattice of $\check{T}$ (or the weight lattice of $T$). For $V\in\Rep(G)$ and $\lambda\in\Lambda$, we write $V_\lambda$ for the $\lambda$-weight space.

\subsection{Asymptotic algebras and grading}\label{sec:asymptotic}
All algebras under consideration are asymptotic.
The asymptotic algebra: $U_\hbar(\mathfrak k)$, has relations $xy-yx=\hbar[x,y]$. Put $\St:=U_\hbar(\tfr)=\C[\tfr^*\times\mathbb A^1]$, with $\deg\hbar=2$. A $\mathfrak k$-module $V$ is a $U_\hbar(\mathfrak k)$-module, via $x\mapsto\hbar x_V$. Now we introduce the grading that will be used throughout this article.

\subsubsection*{Kazhdan grading}
All Rees algebras are taken for the Kazhdan filtration, with respect to the unipotent $N = U_L\cdot\bar U_P$, $\nfr = \ufr_L \oplus \bar\ufr_P$. It is the order filtration, twisted by right translation by the cocharacter defined by $N$:
\begin{equation}\label{eq:lambdaN}
\lambda_N:=2\rho^\vee_L-2\rho^\vee_P=-w_0^L(2\rho^\vee),
\end{equation}
$\lambda_N$ can be viewed as the "$2\rho^\vee$" of the Borel $\bfr_\nfr =\tfr\oplus\nfr$. Therefore, the degrees are:
\[
\deg\hbar=2,\qquad \deg x=2-\langle\gamma,\lambda_N\rangle\quad(x\in\g_\gamma),\qquad \deg h=2\quad(h\in\tfr).
\]
Because $\langle\gamma,\lambda_N\rangle=2$, for the simple roots $\gamma$ of $\tfr\oplus\nfr$, i.e.\ $\gamma\in\Delta_L$ and $\gamma=-w_0^L\alpha$, with $\alpha\in\Delta\smallsetminus\Delta_L$. Under this filtration, ideals become homogeneous: the elements $x-\psi(x)$, $x\in\nfr$, and $x-\psi_L(x)$, $x\in\ufr$, are homogeneous of degree $0$, recall that $\psi_L|_{\ufr_P}=0$, cf.\ \cite[\S3]{ginzburg2018nilheckealgebraswhittaker}. Classically, $t\in\Gm$ acts on $T^*G$, by dilation of the fibers by $t^2$, composed with right translation by $\lambda_N(t)$. This $\Gm$ action preserves $\psi_L+\ufr^\perp$ and $\psi+\nfr^\perp$. On invariant polynomials, translation by $\lambda_N(t)$ doesn't have an effect, and only the dilation by $t^2$ is seen:
\begin{equation}\label{eq:deg-c}
\C[\cc_L],\ \C[\cc_G]\ \text{are polynomial rings on generators $\bar z_i$ of degree $2d_i\ge2$},\qquad \deg\{\,,\}=-2,
\end{equation}
where $d_i$ the fundamental degrees. The Possion bracket: $\{\bar a,\bar b\}=\hbar^{-1}[a,b]\bmod\hbar$. We write:
\[
\afr^*:=\Spec(\St)=\tfr^*\times\mathbb A^1,\quad K:=\mathrm{Frac}\,\St,\quad \bS:=\St/\hbar=\C[\tfr^*],\quad \bar K:=\mathrm{Frac}\,\bS .
\]

\subsubsection*{Walls}
For $\gamma\in\Phi$ and $n\in\mathbb Z$, by the \emph{wall} $H_{\gamma,n}\subset\afr^*$, we actually refer to the hyperplane in $\afr^*$, defined by the equation $\check\gamma+n\hbar=0$, where $\check\gamma\in\tfr\subset\St$ is the coroot. We call it an \emph{$\alpha$-wall}, if $\gamma\in\Phi\smallsetminus\Phi_L$; and call it a \emph{$\beta$-wall}, if $\gamma\in\Phi_L$. We denote: $\afr^*_\alpha$, $\afr^*_\beta$, $\afr^*_{rs}$, for the complements of the $\alpha$-walls, of the $\beta$-walls, and of all walls. Similarly, a subscript $\alpha$, $\beta$, $rs$ on an $\St$-module will denote the corresponding localization. For a prime ideal: $\mathfrak p \subset \St$, a subscript $\mathfrak p$ denotes localization at $\mathfrak p$. Note that $(\hbar)$ is not a wall.

\subsection{Translation fields, quantum moment maps}\label{sec:moment}
In this subsection, we write $H$ for an algebraic group, $H$ can be taken to be $G$, $L$.

\subsubsection*{Moment maps, right and left}
We fix the right trivialization of $T^*H = H\times \mathfrak h^*$, and denote $y=(g,\xi) \in H\times \mathfrak h^*$. There are two actions of $H$ on itself, by left and right translations. On cotangent bundle $T^*H$, they induce:
\[
h \cdot (g,\xi) \mapsto (hg,\xi)\quad \mathrm{left \,\,translation}\, , \qquad (g,\xi) \cdot h \mapsto (gh^{-1},\, \Ad (h)\xi := h\xi h^{-1}) \quad \mathrm{right\,\, translation}
\]
Denote the moment map for right $H$ translation by:
\[
\mu_r: T^*H = H\times \mathfrak h^* \to \mathfrak h^*,\quad \mu_r (g,\xi) = \xi
\]
Then we have $\mu_r (y\cdot h) = \Ad (h) \mu_r (y)$. Since the left $H$ translation commute with the right, $\mu_r$ is invariant for left $H$ action: $\mu_r (h\cdot (g,\xi)) = \mu_r (hg, \xi) = \xi$. Under this right trivialization, the moment map for left $H$ translation reads:
\[
\mu_l : T^*H = H\times \mathfrak h^* \to \mathfrak h^*,\quad \mu_l (g,\xi) = \Ad(g)\xi = g\xi g^{-1}
\]
which satisfies $\mu_l (h\cdot y) =\Ad(h) \mu_l (y)$, and $\mu_l(y\cdot h) = \mu_l (y)$.

\subsubsection*{Translation fields, right and left}
Dual to the moment maps and covectors, for $x \in \mathfrak h$, we have right translation vector field $r(x)$, and left field $l(x)$. Still under the right trivialization $TH = H\times \mathfrak h$, we have $r(x)|_g = (g,x)$, and $l(x)|_g = (g, -\Ad(g^{-1})x:=-g^{-1}xg )$. Then it's clear that $r(x)$ is invariant under left $H$ translation, $l(x)$ is invariant under the right one; at a point $g\in H$, they are related by $l(x)|_g = -r(g^{-1}xg)|_g$.

An equivalent way to think about translation fields is viewing them as differential operators on $\Oc(H)$. For $x\in\mathfrak h$, $f\in\Oc(H)$, we have:
\[
(\partial^r_xf)(g)=\tfrac{d}{dt}\big|_0f(ge^{tx}),\qquad (\partial^l_xf)(g)=\tfrac{d}{dt}\big|_0f(e^{-tx}g).
\]
The corresponding fields give algebra maps $r,l:U_\hbar(\mathfrak h)\to D_\hbar(H)$ with:
\begin{equation}\label{eq:rl}
[r(x),f]=\hbar\,\partial^r_xf,\qquad [l(x),f]=\hbar\,\partial^l_xf,\qquad [l(x),r(y)]=0,\qquad l(x)=-\sum_jc^j_x\,r(x_j),
\end{equation}
where $c^j_x(g)=\langle x^j,\Ad(g^{-1})x\rangle$, for dual bases $(x_j),(x^j)$. Then it follows: $l(x)|_g=-r(\Ad(g^{-1})x)|_g$, as predicted. In the quantization $D_\hbar(H)=\Oc(H)\otimes U_\hbar(\mathfrak h)$, we still use the right trivialization, such that the right translation fields can be expressed simply: $r(x) \leftrightarrow 1\otimes x$, and $fr(x) \leftrightarrow f\otimes x$. Then on $D_\hbar (H)$, the left and right multiplication by $1\otimes x = r(x)$, the adjoint action by $l(x)$, take the form:
\begin{equation}\label{eq:mult}
(f\otimes u)\,r(x)=f\otimes ux,\qquad r(x)\,(f\otimes u)=\hbar\,\partial^r_xf\otimes u+f\otimes xu,\qquad [l(x),f\otimes u]= \hbar \,\partial^l_xf\otimes u .
\end{equation}

\subsubsection*{Quantum momentum maps}
\begin{definition}\label{def:qmm}
Let $H$ act algebraically on a $\C[\hbar]$-algebra $A$, by algebra automorphisms, with derivative action $x\cdot a$. A \emph{quantum moment map} is an algebra map $\mu_A:U_\hbar(\mathfrak h)\to A$, with:
\[
\hbar\,(x\cdot a)=\mu_A(x)a-a\mu_A(x),\qquad h\cdot\mu_A(x)=\mu_A(\Ad(h)x) = \mu_A(hxh^{-1})
\]
\end{definition}

\begin{lemma}\label{lem:qmm}
Let $H$ act on a smooth variety $Y$, from the right $Y\times H \to Y$. It induces algebraic $H$-action, right translation $H$-action, on $D_\hbar(Y)$, by:
\[
h,\, R_h : D_\hbar(Y) \to D_\hbar(Y),\quad h\cdot a = R_h a R_h^{-1},\quad (R_h f)(y) = f(yh)
\]
Similarly, from the left $H\times Y \to Y$, induces:
\[
h,\, L_h : D_\hbar(Y)\to D_\hbar(Y),\quad h\cdot a = L_h aL_h^{-1}, \quad (L_hf)(y) = f(h^{-1}y)
\]
Then, the algebraic maps: (right) $x \mapsto \hbar\,\xi_x^r$, with $\xi_x^rf(y)=\frac{d}{dt}|_0f(ye^{tx})$; (left) $x \mapsto \hbar \,\xi_x^l$, with $\xi_x^l f(y)=\frac{d}{dt}|_0f(e^{-tx}y)$, give us quantum moment maps $\mu_r, \,\mu_l: U_\hbar(\mathfrak h) \to D_\hbar(Y)$.
\end{lemma}
\begin{proof}
The left case is the right one for $y\cdot h:=h^{-1}y$, so we focus on the right action. Let $a:Y\times H\to Y$ be the action. In the below, we simply denote $\xi_x^r$ by $\xi_x$. Associativity gives : $a^*\circ\xi_x=(1\otimes\partial^r_x)\circ a^*$, with $a^*$ injective. Thus,  $x\mapsto\xi_x$ is a Lie algebra map. In the Rees embedding: $D_\hbar(Y)\subset D(Y)[\hbar]$, in which an operator of order $\le k$ goes to $\hbar^kD$,
\[
\xi_x \mapsto \hbar\,\xi_x, \qquad \frac{d}{dt}|_0R_{e^{tx}}DR_{e^{-tx}}=\xi_xD-D\xi_x
\]
Therefore, $[\hbar\,\xi_x,a]=\hbar\,(x\cdot a)$. Finally, under the right $H$ action, we have:
\[
yhe^{tx}h^{-1}=ye^{t\Ad(h)x} \,\Rightarrow \, h\cdot\xi_x=\xi_{\Ad(h)x}
\]
\end{proof}

\begin{remark}
In the above Lemma,

(1) We can take $H=H$, $Y=H$ itself. Then we see $r,l$ are the quantum moment maps of right and left translation of $H$ on $D_\hbar(H)$. 

(2) We can take $H=G$, and $Y=G/K$, for a subgroup $K\subset G$. The left translation action of $G$ on $G/K$ gives left-translation fields, which in turn gives a quantum moment map $i:U_\hbar(\g)\to D_\hbar(G/K)$. 
\end{remark}

\subsection{Quantum Hamiltonian reduction and equalizers}\label{sec:qhr}
In this subsection, we list different forms of quantum Hamiltonian reduction, that will be used later.
\subsubsection*{Reduction}
For a left ideal $I$ of a ring $A$, with normalizer $N(I)=\{a\in A:\ Ia\subset I\}$, we have:
\[
N(I)/I\ \xrightarrow{\ \sim\ }\ \End_A(A/I)^{\op},\qquad a\mapsto(x\mapsto xa).
\]
If $\imath:\mathfrak k\to A$ is map of Lie algebras, whose image in $A$ generates the left ideal $I=A\,\imath(\mathfrak k)$, then we have: $N(I)/I=(A/A\mathfrak k)^{\mathfrak k}$. The later is the centralizer of $\imath(\mathfrak k)$ in $A/A\mathfrak k$. For a left $A$-module $M$, $(A/A\mathfrak k)^{\mathfrak k}$ acts on $\Hom_A(A/A\mathfrak k,M)=M^{\mathfrak k}$. Similarly, for a right module $R$, $(A/A\mathfrak k)^{\mathfrak k}$ acts on $R/R\mathfrak k=R\otimes_A(A/A\mathfrak k)$.

Same construction holds for a right ideal $I$, its normalizer $N(I)=\{a\in A:\ aI\subset I\}$, and $N(I)/I\cong\End_{A^{\op}}(A/I)$ by left multiplication; e.g.\ $(\mathfrak k\backslash A)^{\mathfrak k}$.
\subsubsection*{Whittaker reduction}
If $\mu_A$ is a quantum moment map for $H$, $K\subset H$ is unipotent, and $\chi$ is a character of $\mathrm{Lie}(K):=\mathfrak k$. We put $\mathfrak k^\chi:=\{x-\chi(x):x\in\mathfrak k\}$, and $\mu_A(\mathfrak k^\chi) \subset A$ its image under the quantum moment map. Then on the quotient $A/A\mu_A(\mathfrak k^\chi)$, we have:
\begin{equation}\label{eq:whitt}
\hbar\,(x\cdot[a])=\big(\mu_A(x)-\chi(x)\big)[a]\qquad(x\in\mathfrak k),
\end{equation}
All the quotients are $\hbar$-torsion free quotients. Also $K$ is connected. Then, the $K$-invariants are the same as $\chi$-Whittaker vectors for the \emph{left} multiplication. Thus, $(A/A\mu_A(\mathfrak k^\chi))^K=N(I)/I$, which is an algebra. The quotient is by  the \emph{right} multiplication.
\subsubsection*{Equalizer}
Let $\iota_1:Z\to A_1$, $\iota_2:Z\to A_2$ be ring maps, $I\subset A_1^{\op}\otimes A_2$ the right ideal generated by $\iota_1(z)\otimes1-1\otimes\iota_2(z)$, for $\forall\, z \in Z$. Then $(A_1^{\op}\otimes A_2)/I=A_1\otimes_ZA_2$, and:
\begin{equation}\label{eq:red}
(A_1 \otimes_Z A_2)^Z:=N(I)/I = \Big\{\sum a_1 \otimes a_2:\ \sum\iota_1(z)a_1 \otimes a_2 = \sum a_1 \otimes a_2\iota_2(z)\ \ \forall z \in Z\Big\},
\end{equation}
\[
(a_1 \otimes a_2) \cdot (a'_1 \otimes a'_2) = a'_1 a_1 \otimes a_2 a'_2 .
\]
It acts on $A_1\otimes_ZA_2$ by the \emph{inner} action $a_1 \otimes a_2 : a'_1 \otimes a'_2 \mapsto a'_1 a_1 \otimes a_2  a'_2$. The inner action commutes with the \emph{outer} actions by $a_1\otimes a_2 \in A_1 \otimes A_2$, defined as: $a'_1\otimes a'_2\mapsto a_1a'_1\otimes a'_2a_2$.

\subsection{Harish-Chandra homomorphisms}\label{sec:HC}
Let $p_G:U_\hbar(\g)\to\St$ be the projection along $\ub U_\hbar(\g)+U_\hbar(\g)\ufr$, and $p_L$ its analogue for $\lfr$, which projects along: $\ub_LU_\hbar(\lfr)+U_\hbar(\lfr)\ufr_L$. Then we have the following Harish-Chandra homomorphisms for $G$ and for $L$:
\[
\hc:=p_G|_{\Zg}:\Zg\xrightarrow{\sim}\St^{W\cdot},\qquad \hc_L:=p_L|_{\Zl}:\Zl\xrightarrow{\sim}\St^{W_L\cdot},\qquad w\cdot y=w(y+\hbar\rho)-\hbar\rho ,
\]
Thus, $\hc(z)(y)$ is the scalar, by which $z$ acts on the universal highest weight module $U_\hbar(\g)/U_\hbar(\g)\ufr$, specialized at $y\in\tfr^*$. Since $w\rho_P=\rho_P$ for $w\in W_L$, the $W_L$-dot actions defined with $\rho$ and with $\rho_L$ agree, so $\St^{W\cdot}\subset\St^{W_L\cdot}$. For $\lambda\in\Lambda$, let $\tau_\lambda$ be the translation:
\[
(\tau_\lambda f)(y)=f(y+\hbar \lambda),\qquad f\in\St .
\]

\begin{lemma}\label{lem:relHC}
By PBW, we can write $U_\hbar(\g)=U_\hbar(\lfr)\oplus K_P$, where $K_P:=\ub_PU_\hbar(\g)+U_\hbar(\g)\ufr_P$, with the projection:
\[
\pi_\lfr: U_\hbar(\g)=U_\hbar(\lfr)\oplus K_P \to U_\hbar(\lfr)
\]
and define the relative Harish-Chandra homomorphism by: 
\[
\hc^L_G:=\pi_\lfr|_{\Zg}: \Zg \to U_\hbar (\lfr)
\]
Then we have the followings: {\rm(a)} $\hc^L_G(\Zg)\subset\Zl$. {\rm(b)} It is an algebra homomorphism. {\rm(c)} Compatible, their composition is: $\hc=\hc_L\circ\hc_G^L$. {\rm(d)} $\hc_G^L$ is injective, with image equals $\hc_L^{-1}(\St^{W\cdot})$.
\end{lemma}

\begin{proof}
(a) First, $\pi_\lfr$ is $\mathrm{ad}(\lfr)$-equivariant, because both $\ub_P$ and $\ufr_P$ are $\mathrm{ad}(\lfr)$-stable. Therefore, the image is acted on trivially by $\mathrm{ad}(\lfr)$, so must lie in $\Zl$. 
(b) For central $z,z'$, we write $z=\pi_\lfr z+a$, $z'=\pi_\lfr z'+a'$, with $a,a'\in K_P$. Then because $K_Pz'=z'K_P\subset K_P$, and $U_\hbar(\lfr)K_P\subset K_P$, we have: $zz'\equiv\pi_\lfr(z)\pi_\lfr(z')$ mod $K_P$. (c) On the PBW basis, ordered $\ub_P,\ub_L,\tfr,\ufr_L,\ufr_P$, both $p_G$ and $p_L\circ\pi_\lfr$ fix the monomials in $\St$, and kill all others. It follows that they must be the same homomorphism. (d) follows from (c) and the injectivity of $\hc_L$.
\end{proof}

The following seperation lemma will be frequently used later.
\begin{lemma}\label{lem:casimir}
For $\lambda\neq \lambda'$ in $\Lambda$ there is $z\in\Zg$ with $\tau_\lambda(\hc z)\neq\tau_{\lambda'}(\hc z)$, and $\bar z\in\C[\tfr^*]^W$ with $\partial_{\lambda-\lambda'}\bar z\neq0$. The same holds for $\Zl$, $\hc_L$.
\end{lemma}
\begin{proof}
For the Casimir $C$, in the coordinates of Remark~\ref{rem:nor} below, we have: $\hc(C)=(y,y)+c\hbar^2$. Therefore we have: $\tau_\lambda\hc(C)-\tau_{\lambda'}\hc(C)=2\hbar(y,\lambda-\lambda')+\hbar^2((\lambda,\lambda)-(\lambda',\lambda'))\neq0$, and $\partial_{\lambda-\lambda'}(y,y)\neq0$.
\end{proof}

\begin{remark}[Normalization]\label{rem:nor}
Identify $\St=\mathrm H_A(pt)$ via $f\mapsto f(y-\hbar\rho)$, $\rho=\rho_G$ for both $G$ and $L$. Dot-invariants become invariants, the shifts $\tau_\lambda$ are unchanged, and $\hc$, $\hc_L$, $\hc^L_G$ become the restriction maps
\[
\mathrm H_{\check G(\mathcal O)\rtimes\Gm}(\pt)\to\mathrm H_{\check L(\mathcal O)\rtimes\Gm}(\pt)\to\mathrm H_A(\pt).
\]
In \cite{bezrukavnikov2008equivariantsatake} this is the twist $\mathcal W_L^-(-\rho+\rho_L)$. Under these coordinates, $W$ acts on $\St$ linearly (i.e.\ by the dot action), and $N_W(W_L)$ preserves $\St^{W_L}$.
\end{remark}

\subsection{The algebras and their structures}\label{sec:structures}
In this subsection, we list out quantum algebras and their bimodule structures, for later use.
\subsubsection*{Algebras}
On $D_\hbar(G)$, left translation gives $i:U_\hbar(\g)\to D_\hbar(G)$. Right translation gives  $r: U_\hbar(\g)\to D_\hbar(G)$, and the right trivialization $D_\hbar(G)=\Oc(G)\otimes U_\hbar(\g)$ via $r$. We put:
\begin{gather*}
\cW_L:=U_\hbar(\lfr)/U_\hbar(\lfr)\ufr_L^{\psi_L},\qquad
\mathbf M(\psi_L):=U_\hbar(\g)/U_\hbar(\g)\ufr^{\psi_L}=U_\hbar(\g)\otimes_{U_\hbar(\pfr)}\cW_L
\\
\cD:=D_\hbar(G/U,\psi_L):=\big(D_\hbar(G)/D_\hbar(G)\ufr^{\psi_L}\big)^{\ufr,\psi_L}=(\Oc(G)\otimes\mathbf M(\psi_L))^{\ufr,\psi_L},\\ \cW:=U_\hbar(\g)/U_\hbar(\g)\nfr^{\psi},\qquad
D^\psi:=D^\psi_\hbar(G/N):=(\Oc(G)\otimes\cW)^{\nfr,\psi}.
\end{gather*}
The reductions are taken with respect to right translations; in other words, The quotients are by right multiplication by $r(\mathfrak k^\chi)$. By by \eqref{eq:whitt}, the superscript $(-)^{\mathfrak k,\chi}$ is taking $\chi$-Whittaker vectors:
\[
\{v:\,x\cdot v=\chi(x)\cdot v,\, x\in\mathfrak k\} = \{v:\ (r(x)-\chi(x))v=0,\ x\in\mathfrak k\},\quad \chi \in \{\psi, \psi_L \}
\]
for the left multiplication by $r(x)$, which by \eqref{eq:mult} is the \emph{diagonal} action
\begin{equation}\label{eq:diag}
r(x)\cdot(f\otimes m)=\hbar\,\partial^r_xf\otimes m+f\otimes xm .
\end{equation}
By Peter--Weyl, we have: $\Oc(G)=\bigoplus_VV^*\otimes V$ ($r$ acting on $V$, $l$ on $V^*$). Thus the decomposition:
\[
\cD=\bigoplus_VV^*\otimes E_L(V),\quad D^\psi=\bigoplus_VV^*\otimes E_G(V),\qquad E_L(V):=(V\otimes \mathbf M(\psi_L))^{\ufr,\psi_L},\ E_G(V):=(V\otimes\cW)^{\nfr,\psi},
\]
where sums is over irreducible $V$. Note that $V\in \Rep(G)$ is viewed as a $U_\hbar(\g)$-module, via $x\mapsto\hbar x_V$. We also denote $\Wh_L(F):=(F\otimes\cW_L)^{\ufr_L,\psi_L}$, for $F\in\Rep(L)$.

\subsubsection*{Structures}
All the quantum algebras listed above carry more than one structure. After decomposing into $V$-isotypic parts, they are bimodules over some ring $Z$; before decomposition, there are additional $U_\hbar(\g)$-structures on them: the $\Oc(G)$-part allows quantum moment maps from $U_\hbar(\g)$. 
\begin{itemize}
\item $G$ acts by left translations, on the factors $V^*$. The left-translation fields commute with $r$, hence descend to quantum moment maps (Lemma~\ref{lem:qmm})
\[
i:U_\hbar(\g)\to\cD,\qquad i^\psi:U_\hbar(\g)\to D^\psi .
\]
\item For $z\in\Zl$: $[z,\ufr_L]=0$, and $z\ufr_P\subset U_\hbar(\lfr)\ufr_P$. So $r(z)$ normalizes $D_\hbar(G)\ufr^{\psi_L}$, and descends to $\mu:\Zl\to\cD$. Similarly, $\mu^\psi:\Zg\to D^\psi$. Note that for general $x\in\lfr$, $r(x)$ does not descend, because $\Ad(L)$ does not preserve $(\ufr,\psi_L)$.
\item $\sL(z)$, $\sR(z)$ are left and right multiplication by $\mu(z)$, resp.\ $\mu^\psi(z)$. On $E_H(V)$, $\sR$ is right multiplication on $\mathbf M(\psi_L)$, $\cW$, $\cW_L$, and $\sL(z)$ is the action of $z\in U_\hbar(\g)$ on $V\otimes(-)$ \cite[\S6.1]{macerato2026equivariantlevirestriction}. $\sL$ and $\sR$ commute with $i$.
\end{itemize}
Thus, $\cD$ and $D^\psi$ are algebras over $U_\hbar(\g)\otimes\Zl$, resp.\ $U_\hbar(\g)\otimes\Zg$. After moduloing $\hbar$, the quantum momentum maps $i$ and $i^\psi$, become the classical moment maps to $\g^*$ (\S\ref{sec:clcounterparts}).

\begin{definition}[{\cite{ginzburg2018nilheckealgebraswhittaker}}]\label{def:W}
Let $l(\ufr_L)^{-\psi_L}:=\{l(x)+\psi_L(x):\ x\in \ufr_L\}$ and $r(\ufr_L)^{\psi_L}:=\{r(x)-\psi_L(x):\ x\in \ufr_L\}$. The \emph{bi-Whittaker reduction} of $D_\hbar(L)$, along the left and right translations by $U_L$, is:
\[
\W:=\W_{L,\hbar}:=\Big(D_\hbar(L)\big/D_\hbar(L)\big(l(\ufr_L)^{-\psi_L}+r(\ufr_L)^{\psi_L}\big)\Big)^{U_L\times U_L}.
\]
It is the Rees algebra, with Kazhdan filtration twisted by $2\rho_L^\vee$ on both sides. For $z\in\Zl$, $r(z)$ commutes with $l(\ufr_L)$ and with $r(\ufr_L)$, and is fixed by $U_L\times U_L$; so left and right multiplication by $r(z)$ descend to $\W$. They give two commuting $\Zl$-structures on $\W$:
\[
\sC(z)w:=r(z)\,w,\qquad \sP(z)w:=w\,r(z).
\]
We call them the \emph{characteristic} ($\sC$) and \emph{parameter} ($\sP$) structures (Remark~\ref{rem:W-classical}). For $z\in\Zl$, we write $z\in\W$ for $\sP(z)1=\sC(z)1$.
\end{definition}

\begin{remark}\label{rem:W-classical}
Replacing $D_\hbar(L)$ by $\Oc(T^*L)$ in Definition~\ref{def:W}, the same formula gives the functions on the bi-Whittaker Hamiltonian reduction $T^*L/\!\!/_{(-\psi_L,\psi_L)}(U_L\times U_L)$, which is the universal centralizer $J_L$. Therefore, $\W$ is a quantization of $\Oc(J_L)$, as Theorem~\ref{thm:W}(a). $\sC$, $\sP$ quantize the projection $J_L\to\cc_L$. The names come from the geometric description of $\W$, in Theorem~\ref{thm:Wgeo}(a): $\sP$ is the action of the equivariant parameters, and $\sC(z)$ is the cap product with a characteristic class.
\end{remark}

\begin{remark}[Convention]\label{rem:convention}
In \eqref{eq:red} we always take $A_1=\W$ (or $\HH_L$, $D_\hbar(T)$) and $A_2=\cD$ or $D^\psi$. Throughout this paper, our convention is always:
\[
\text{tensor product:}\quad \sP\ \leftrightarrow\ \sL,\qquad\qquad \text{equalizer:}\quad \sC\ \leftrightarrow\ \sR,
\]
\begin{itemize}
\item tensor product identifies the parameter structure $\sP$ of $\W$, with the left structure $\sL$ of $\cD$, resp.\ $D^\psi$;
\item equalizer compares the characteristic structure $\sC$ of $\W$, with the right structure $\sR$ of $\cD$, resp.\ $D^\psi$;
\item base change to $\St$ is along $\sL$, i.e.\ $\tE_H:=\St\otimes_{Z,\sL}E_H(V)$, where $H=L,G$, and the twisted equalizers of \S\ref{sec:kappa} are eigenspaces for $\sR$.
\end{itemize}
This is the pattern produced by the coaction, by Skryabin's equivalence (Proposition~\ref{prop:N}(a)) and by the bimodule $\Nn$ (\S\ref{sec:Ndef}). Freeness over $Z$ do not depend on the choice: since $\sL\equiv\sR$ modulo $\hbar$ and $E_H(V)$ is graded, $\hbar$-torsion free and bounded below with $\deg\hbar>0$, it is free over $Z$ for $\sL$, if and only if it is free for $\sR$, by the graded Nakayama's Lemma.
\end{remark}

\subsection{Inputs}\label{sec:inputs}

\begin{theorem}[\cite{ginzburg2018nilheckealgebraswhittaker,Kostant1978}]\label{thm:W}
\begin{enumerate}[label=(\alph*)]
\item $\W_{L,\hbar}/\hbar\cong\Oc(J_L)$ as Poisson algebras over $\C[\cc_L]$; $\sP$ and $\sC$ reduce to $J_L\to\cc_L$.
\item $D^\psi/\hbar\cong\Oc(T^*_\psi(G/N))=\Oc(G\times\cc_G)$, and $E_G(V)$ is free of rank $\dim V$ over $\Zg$. Hence $\tE_G:=\St\otimes_{\Zg,\sL}E_G(V)$ is free of rank $\dim V$ over $\St$.
\end{enumerate}
\end{theorem}

\begin{lemma}\label{lem:reductive}
Theorem~\ref{thm:W}(a), proved in \cite[Thm.~1.2.2]{ginzburg2018nilheckealgebraswhittaker} for $L$ simply connected semisimple, holds for connected reductive $L$.
\end{lemma}
\begin{proof}
Let $\tilde L=Z(L)^0\times L_{\mathrm{der,sc}}\to L$, with finite central kernel $\Gamma$. Then $D(L)=D(\tilde L)^\Gamma$. Taking $\Gamma$-invariants are exact, and commute with the reduction, we have: $\W_L=(D(Z(L)^0)\otimes\W_{L_{\mathrm{der,sc}}})^\Gamma$, and $\gr\W_L=\Oc(J_{\tilde L})^\Gamma=\Oc(J_L)$.
\end{proof}

From \cite{macerato2026equivariantlevirestriction} we use:
\begin{enumerate}[label=(I\arabic*)]
\item\label{I1} (Throughout). $\cD/\hbar\cD\cong\Oc(X)$, $X:=T^*(G/U,\psi_L)$, and $E_L(V)$ is free of rank $\dim V$ over $\Zl$. Hence $\tE_L:=\St\otimes_{\Zl,\sL}E_L(V)$ is free of rank $\dim V$. The case $L=T$ is Theorem~\ref{thm:ET}.
\item\label{I2} (Proof I only). \cite[Cor.~4.2, Prop.~4.6, Cor.~4.7, Prop.~4.8]{macerato2026equivariantlevirestriction} off the $\alpha$-walls, \cite[Thm.~5.8]{macerato2026equivariantlevirestriction} off the $\beta$-walls, and \cite[Lemma 2.8, Remark 2.10]{macerato2026equivariantlevirestriction}.
\end{enumerate}
We also need: Kostant's theorems and Skryabin's equivalence \cite{Kostant1978}, \cite{PREMET20021}; the generic splitting of \cite{bezrukavnikov2008equivariantsatake}; Gannon's theorem \cite[Cor.~2.8]{Gannon_2025}; the deformation lemma \cite[Lemma 7.4.5]{ginzburg2022differentialoperatorsgugelfandgraev}; in Proof II, Broer's theorem \cite{Broer1997}. The geometric description of $\W$ and $\tE_G$ (Theorem~\ref{thm:Wgeo}) is recalled in \S\ref{sec:iwahori-strata}.

\section{The Miura bimodules}\label{sec:miura}

In this section we construct the two bimodules used in this paper: the \emph{Miura bimodule} $\Nn$, a $(\cD,D^\psi)$-bimodule, used for Theorem~\ref{thm:main}, and the \emph{relative Miura bimodule} $\Nn^T$, a $(D_\hbar(G/U),\cD^\circ)$-bimodule, used for Theorem~\ref{thm:relmain} and in Proof II. Both are $\Tor$-groups over $D_\hbar(G)$, in the degree equal to the dimension of the intersection of the two unipotent subalgebras involved \footnote{for $\Nn$ it is $\ufr\cap\nfr=\ufr_L$, with $\dim (\ufr \cap \nfr) = n_L$; for $\Nn^T$ it is  $\ufr\cap\ufr^\circ=\ufr_P$, with $\dim (\ufr \cap \ufr^\circ) =n_P$}.
Resolving the first variable, we will see the shape of the target algebra (Propositions~\ref{prop:N}(a), \ref{prop:NT}(b)); Resolving the second helps us to understand the Miura maps. Indeed, it will
give an explicit model in which the Miura maps $\nu(d)=d\cdot1_\Nn$, $\nu'(d)=d\cdot1_{\Nn^T}$ are simply restriction maps (Lemmas~\ref{lem:nu-explicit}, \ref{lem:nuprime}(c)). For $L=T$ (resp.\ $L=G$), $\Nn$ (resp.\ $\Nn^T$) is the Miura bimodule of \cite[\S6]{ginzburg2022differentialoperatorsgugelfandgraev}.

\subsection{$\Tor$-bimodules over $D_\hbar(G)$}\label{sec:torbimod}
The $\Tor$-bimodules we are going to study have the following form.
Let $K,K' \subset G$ be two subgroups, and let
$\mathfrak k,\mathfrak k'\subset\g$ be their corresponding Lie algebras \footnote{viewed as right vector fields, acting through $r$}. Denote by $\chi,\chi'$ the characters of $\mathfrak k, \mathfrak k'$. We define:
\[
R_{\mathfrak k}^{\chi}:=\mathfrak k^{\chi}\backslash D_\hbar(G)=\C_\chi\otimes_{U_\hbar(\mathfrak k)}D_\hbar(G),\qquad M_{\mathfrak k'}^{\chi'}:=D_\hbar(G)/D_\hbar(G)\,\mathfrak k'^{\chi'} .
\]
Then $\Tor_k^{D_\hbar(G)}(R_{\mathfrak k}^{\chi},M_{\mathfrak k'}^{\chi'})$ can be viewed as a bimodule over:
\[
\End_{D_\hbar(G)^{\op}}(R^\chi_{\mathfrak k})=(\mathfrak k^\chi\backslash D_\hbar(G))^{\mathfrak k,\chi}\quad\text{(left)},\qquad \End_{D_\hbar(G)}(M^{\chi'}_{\mathfrak k'})^{\op}=D_\hbar(G/K',\chi')\quad\text{(right)},
\]
There is also a $G$-action, given by left translation of both variables. Note that $D_\hbar(G)$ is free over $U_\hbar(\mathfrak k)$. Also note that we have a decomposition:
\[
M^{\chi'}_{\mathfrak k'}=\bigoplus_VV^*\otimes V\otimes U_\hbar(\g)/U_\hbar(\g)\mathfrak k'^{\chi'}
\]
So we have the corresponding decomposition for $\Tor$:
\begin{equation}\label{eq:torPW}
\Tor_k^{D_\hbar(G)}(R_{\mathfrak k}^{\chi},M_{\mathfrak k'}^{\chi'})=\bigoplus_VV^*\otimes\Tor_k^{U_\hbar(\g)}\big(\mathfrak k^\chi\backslash U_\hbar(\g),\ V\otimes U_\hbar(\g)/U_\hbar(\g)\mathfrak k'^{\chi'}\big),
\end{equation}
where the $V$-isotypic part equals: $\mathrm H_k\big(\mathfrak k,\C_{-\chi}\otimes V\otimes U_\hbar(\g)/U_\hbar(\g)\mathfrak k'^{\chi'}\big)$. Under this, $h\in\tfr$ acting on the first variable by left multiplication acts on the Chevalley--Eilenberg complex $\Lambda^\bullet\mathfrak k\otimes(-)$ diagonally,when $[\tfr,\mathfrak k]\subset\mathfrak k$.

\begin{lemma}\label{lem:dagger}
Let $\theta_P$ be the automorphism $x\mapsto x+2\hbar\rho_P(x)$ ($x\in\lfr$) of $U_\hbar(\lfr)$. On $\Zl$, under $\hc_L$, it is $\tau_{2\rho_P}$. The formal adjoints give an isomorphism of graded $G$-equivariant algebras
\[
\vartheta:\ \cD^\dagger:=\big(\ufr^{\psi_L}\backslash D_\hbar(G)\big)^{\ufr,\psi_L}\xrightarrow{\ \sim\ }\cD,\qquad \vartheta(i(x))=i(x),\qquad \vartheta(r(z))=\mu(\theta_Pz)\quad(z\in\Zl).
\]
For $L=T$, it becomes $\vartheta:D_\hbar(G/U)^\dagger:=(\ufr\backslash D_\hbar(G))^{\ufr}\xrightarrow{\sim}D_\hbar(G/U)$, $\vartheta(r(s))=\mu_T(\tau_{2\rho}s)$.
\end{lemma}
\begin{proof}
Since the desired isomorphism needs to send right ideal to left ideal, we need a map which can interchange left and right. Fortunately, this is provided by:

\emph{Formal adjoints}. For a smooth variety $Y$, with a volume form $\omega$, define $\mathrm{div}_\omega\,\xi$ by $\mathcal L_\xi\,\omega=(\mathrm{div}_\omega\,\xi)\,\omega$. The formal adjoint $t_\omega$ is the anti-automorphism of $D_\hbar(Y)$ with
\[
t_\omega(f)=f,\qquad t_\omega(\hbar\,\xi)=-\hbar\,\xi-\hbar\,\mathrm{div}_\omega\xi,
\]
It comes from the adjoint: $\langle P \varphi\, ,\,\phi\rangle_{\omega} = \langle \varphi\,, \, t_\omega (P)\, \phi\rangle_\omega $, where $\langle-,-\rangle_\omega$ denotes the integration of the product on $Y$, against $\omega$. It commutes with the automorphisms of $Y$ preserving $\omega$. Due to $t_\omega (P\cdot Q) = t_\omega (Q)\cdot t_\omega (P)$, it turns left ideal into right ideal. We need two adjoints to get an isomorphism between $\cD^\dagger$, a quotient by a right ideal, with $\cD$, a quotient by a left ideal.

\emph{Step 1: on $G$}. Let $t:=t_{\omega_G}$ be the formal adjoint, for the bi-invariant volume form $\omega_G$ on $G$, so $r(x),l(x)$ have $\mathrm{div}_{\omega_G}=0$. Then:
\[
t(f)=f,\quad t\circ r=r\circ S,\quad t\circ l=l\circ S,\quad S(x)=-x
\]
where $S: U_\hbar(\g) \to U_\hbar(\g)$ is the antipode. Thus, we have:
\[
t(r(x)-\psi_L(x))=-(r(x)+\psi_L(x)),\quad t: \ufr^{\psi_L}D_\hbar(G) \xrightarrow{\sim} D_\hbar(G)\ufr^{-\psi_L}
\]
Hence, $t$ induces an anti-isomorphism:
\[
t:\ \cD^\dagger\xrightarrow{\ \sim\ }D_\hbar(G/U,-\psi_L),\qquad i(x)\mapsto-i(x),\quad r(z)\mapsto\mu(Sz).
\]
\emph{Step 2: on $G/U$}. Consider the right $L$-action on $G/U_P$, denote $\mu_P:U_\hbar(\lfr)\to D_\hbar(G/U_P)$, the quantum moment map. Then, $D_\hbar(G/U,c)$ is the Whittaker reduction of $D_\hbar(G/U_P)$ along $(U_L, c)$. Viewed as twisted differential operators on $G/U$, $D_\hbar(G/U,c)$ acts on $\Oc_{c}:=\{F\in\Oc(G/U_P):\ (\mu_P(x)-c(x))F=0,\ x\in\ufr_L\}$. Let $\omega$ be a left $G$-invariant volume form on $G/U_P$. Since $xg=g\cdot g^{-1}xg$, right translation by $g\in L$ multiplies $\omega$ by:
\[
\det\Ad(g^{-1})|_{\g/\ufr_P}=\det\Ad(g)|_{\ufr_P}=e^{2\rho_P}(g)
\]
So, writing $\mu_P(x)=\hbar\,\xi_x$, we have: $\mathrm{div}_\omega\,\xi_x=2\rho_P(x)$, and:
\[
t_\omega(\mu_P(x))=-\mu_P(x)-2\hbar\rho_P(x),\quad \Rightarrow \quad t_\omega\circ\mu_P=\mu_P\circ\theta_P\circ S,
\]
Left-translation fields have $\mathrm{div}_\omega (-)=0$. Since $e^{2\rho_P}|_{U_L}=1$, locally, we write : $\omega=\pi^*\omega_U\wedge\nu$, $\omega_U$ on $G/U$ being $G$-invariant, $\nu$ being $U_L$-invariant, along fibers of the $U_L$-torsor $\pi: G/U_P \to G/U$. The $\omega_U$-part gives an anti-isomorphism: 
\[
t_U :=t_{\omega_U} : D_\hbar(G/U,c)\xrightarrow{\sim} D_\hbar(G/U,-c)
\]
Because the product of $F\in\Oc_{c}$, and $H\in\Oc_{-c}$, is a function on $G/U$. Now we take $c=-\psi_L$. On the classes of $U_L$-equivariant operators $P$, e.g. the left-translation fields and $\mu_P(z)$, for $z\in\Zl$, integration over the $U_L$-fiber against $\nu$, gives: $t_U[P]=[t_\omega P]$. Hence $t_U(i(x))=-i(x)$, and $t_U(\mu(z))=\mu(\theta_PSz)$.

\emph{Conclusion}. $\vartheta:=t_U\circ t$ is an algebra isomorphism, with $\vartheta(i(x))=i(x)$, and $\vartheta(r(z))=\mu(\theta_PS^2z)=\mu(\theta_Pz)$. On $\St\subset U_\hbar(\lfr)$, $\theta_P$ is: $h\mapsto h+2\hbar\rho_P(h)$, which is \ $\tau_{2\rho_P}$, and $\theta_P$ fixes $\ufr_L$ and $\ub_L$, so: $\hc_L\circ\theta_P=\tau_{2\rho_P}\circ\hc_L$. For $L=T$, $U_L=1$, and $t_U=t_\omega$ on $G/U$.
\end{proof}

\begin{lemma}\label{lem:HCbimod}
On the $\Tor$-bimodule $\Tor_k^{D_\hbar(G)}(R_{\mathfrak k}^{\chi},M_{\mathfrak k'}^{\chi'})$, we denote by $x\cdot n$ the infinitesimal $G$-action. Also denote by $i : U_\hbar(\g) \to R_{\mathfrak k}^\chi$, $i : U_\hbar(\g) \to M_{\mathfrak k'}^{\chi'}$ the left-translation fields \footnote{acts via $l$} acting on both sides. Then we have:
\[
i(x)\cdot n-n\cdot i(x)=\hbar\,(x\cdot n).
\]
Therefore, $i(y)\cdot n=n\cdot i(y)$ holds for $y\in U_\hbar(\g)$ and $G$-invariant $n$.
\end{lemma}
\begin{proof}
For a right $D_\hbar(G)$-module $R$ and a left module $M$ with compatible $G$-actions, the derivative of the diagonal $G$-action on $R\otimes_{D_\hbar(G)}M$ is given by:
\[
\hbar\,x\cdot(a\otimes b)=\big(l(x)a-a\,l(x)\big)\otimes b+a\otimes\big(l(x)b-b\,l(x)\big)=l(x)a\otimes b-a\otimes b\,l(x),
\]
where the middle terms cancelled, because the tensor product is over $D_\hbar(G)$. It is easy to see that this passes to $\Tor$, after writing out the $G$-equivariant resolutions. The second claim follows, simply because $G$-invariant element $n$ satisfies $x\cdot n=0$ for $x \in \g$.
\end{proof}

\subsection{The Miura bimodule}\label{sec:Ndef}

\begin{definition}\label{def:N}
Denote by $\mathbf M(\psi_L)^\vee:=\ufr^{\psi_L}\backslash U_\hbar(\g)$, the right module corresponds to $\mathbf M(\psi_L)$. We define the Miura bimodule as follows:
\[
\Nn:=\Tor^{D_\hbar(G)}_{n_L}\big(\ufr^{\psi_L}\backslash D_\hbar(G),\ D_\hbar(G)/D_\hbar(G)\nfr^{\psi}\big)=\bigoplus_VV^*\otimes\Nn(V)
\]
where the $V$-isotypic parts are: $\Nn(V):=\Tor^{U_\hbar(\g)}_{n_L}\big(\mathbf M(\psi_L)^\vee,\ V\otimes\cW\big)$.
Via $\vartheta$, we can view $\Nn$ as a $G$-equivariant $(\cD,D^\psi)$-bimodule. On $\Nn(V)$, the left $\Zl$ structure ,$\sL(z)$ for $z\in\Zl$, comes from the actions of $\mu(z)$ on $\ufr^{\psi_L}\backslash D_\hbar(G)$; the right $\Zg$ structure,  $\sR(z)$ for $z\in\Zg$, comes from the actions of $\mu^\psi(z)$ on $D_\hbar(G)/D_\hbar(G)\nfr^{\psi}$.
\end{definition}

\begin{proposition}\label{prop:N}
We can rewrite $\Nn (V)$ in two ways, by resolving the two variables in $\Tor$:
\begin{enumerate}[label=(\alph*)]
\item \emph{Resolving the first variable}. $\Nn(V)\cong\Zl\otimes_{\Zg,\sL}E_G(V)$. The tensor product is defined using $\hc^L_G: \Zg \to \Zl$. This isomorphism is compatible with $\sL(\Zl)$-action and $\sR(\Zg)$-action. In particular, for the trivial representation we have: $\Nn(\mathrm{triv})=\Zl\cdot1_\Nn$, and
\begin{equation}\label{eq:unitN}
\mu(\hc^L_G(z))\cdot1_\Nn=1_\Nn\cdot\mu^\psi(z)\quad \mathrm{for}\,\,z\in\Zg,\qquad i(y)\cdot1_\Nn=1_\Nn\cdot i^\psi(y)\quad\mathrm{for}\,\,y\in U_\hbar(\g)
\end{equation}
\item \emph{Resolving the second variable}. $\Nn(V)\cong\big(\ub_P^\psi\backslash(V\otimes \mathbf M(\psi_L))\big)^{\ufr_L,\psi_L}\cong\Wh_L(V|_L)$. We write $\Wh_L(F):=(F\otimes\cW_L)^{\ufr_L,\psi_L}$ for $F\in\Rep(L)$. Thus, $\Nn(V)$ is free of rank $\dim V$ over $\Zl$, and base change to $\St$ via $\hc_L$ gives: $\St\otimes_{\Zl,\sL}\Nn(V)=\tE_G$.
\end{enumerate}
\end{proposition}

\begin{proof}
(a) By \eqref{eq:torPW}, $\Nn(V)=\mathrm H_{n_L}(\ufr,\C_{-\psi_L}\otimes V\otimes\cW)$. First, it is easy to see that $V\otimes\cW$ is free over $U_\hbar(\ufr_P)$, because $\cW\cong U_\hbar(\bar\bfr_\nfr)$, where $\bar\bfr_\nfr\supset\ufr_P$ denotes the Borel opposite to $\tfr\oplus\nfr$. So we have:
\[
\mathrm H_{q>0}(\ufr_P,V\otimes\cW)=0, \quad \mathrm H_0(\ufr_P,V\otimes\cW)=\ufr_P\backslash(V\otimes\cW)
\]
Using Hochschild--Serre spectral sequence for $\ufr_P\subset\ufr$ gives:
$\Nn(V)=\mathrm H_{n_L}(\ufr_L,\C_{-\psi_L}\otimes\ufr_P\backslash(V\otimes\cW))$.
By Poincar\'e duality for $\ufr_L$ \footnote{which is an isomorphism between the top homology and the zeroth cohomology: $\mathrm H_{n_L}(\ufr_L,M)\cong \mathrm H^0(\ufr_L,M)$} we obtain:
\[
\Nn(V) =\big(\ufr_P \backslash (V\otimes \cW)\big)^{\ufr_L,\psi_L} .
\]
As an $\lfr$-module $\ufr_P\backslash\cW\cong\cW_L$, and $z\in\Zg$ acts on it on the right through its projection along $\ufr_PU_\hbar(\g)+U_\hbar(\g)\ub_P$. To see this, we can write a central $z \in \Zg$ into PBW monomials :
$z=\sum y\,m\,x$, with $y\in U_\hbar(\ufr_P)$, $m\in U_\hbar(\lfr)$, and $x\in U_\hbar(\ub_P)$. Note that such $z$ has $\mathrm{ad}(\zfr)$-weight $0$, because $[z,\zfr]=0$. Therefore, if $x\neq 1$ then $y\neq 1$, and that goes to $0$ in $\ufr_P\backslash\cW$. Thus, only terms with $y=x=1$ will survive, which is $\theta_P^{-1}\circ\hc^L_G$. By Skryabin's equivalence \cite{PREMET20021}, $V \otimes \cW = \cW \otimes_{\Zg} E_G(V)$, where the tensor product used $\sL$-action of $\Zg$ on $E_G(V)$. So by Skryabin again for $L$:
\[
\Nn(V) = \big(\cW_L \otimes_{\Zl} (\Zl \otimes_{\Zg,\theta_P^{-1}\circ\hc^L_G} E_G(V))\big)^{\ufr_L,\psi_L}  = \Zl \otimes_{\Zg,\theta_P^{-1}\circ\hc^L_G} E_G(V),
\]
Under this, the left multiplication on $\mathbf M(\psi_L)^\vee$ acts on the factor $\Zl$. By Lemma~\ref{lem:dagger}, $\mu(z')$, for $z'\in\Zl$, acts by $\theta_P^{-1}(z')$. Thus, $s\otimes e\mapsto\theta_P(s)\otimes e$ gives an identification: $\Nn(V) \cong \Zl\otimes_{\Zg,\hc^L_G}E_G(V)$, with $\mu(z')$ acting by $z'$. For $V=\mathrm{triv}$, this gives \eqref{eq:unitN}, with Lemma~\ref{lem:HCbimod} for $i$.

(b) As $\bar\pfr:=\lfr\oplus\ub_P$-modules, $V\otimes \mathbf M(\psi_L)\cong U_\hbar(\ub_P)\otimes(V|_L\otimes\cW_L)$, since $\mathbf M(\psi_L)=U_\hbar(\bar\pfr)\otimes_{U_\hbar(\lfr)}\cW_L$.In particular, it is free over $U_\hbar(\ub_P)$. Resolving the second variable, using Hochschild--Serre for $\ub_P\subset\nfr$, combining with Poincar\'e duality for $\ufr_L$ gives:
\[
\Nn(V)=\mathrm H^0(\ufr_L,\C_{-\psi_L}\otimes\ub_P^\psi\backslash V\otimes \mathbf M(\psi_L))= (\ub_P^\psi\backslash V\otimes \mathbf M(\psi_L))^{\ufr_L,\psi_L} 
\]
which is the first isomorphism. Using the fact that $\ub_P^\psi\backslash(V\otimes\mathbf M(\psi_L))\cong V|_L\otimes\cW_L$ as $\ufr_L$-modules (by \eqref{eq:normalize}) gives the second. Freeness is Kostant's theorem for $L$; the last claim follows from (a).
\end{proof}

\begin{definition}\label{def:nu}
The \emph{Miura map} is defined by acting on $1_\Nn$:
\[
\nu:\cD\to\Nn, \quad \nu(d):=d\cdot1_\Nn
\]
Again, we have a decompositon:
\[
\nu=\bigoplus_V\mathrm{id}\otimes\nu_V,\quad \nu_V:E_L(V)\to\Nn(V)
\]
By \eqref{eq:unitN}, $\nu$ is compactible with the following module structures:
\[
\nu(\mu(z)\,d)=\mu(z)\cdot\nu(d),\qquad \nu\big(d\,\mu(\hc^L_Gz)\big)=\nu(d)\cdot\mu^\psi(z),\qquad \nu(i(y)d)=i(y)\cdot\nu(d),
\]
So $\nu_V$ commutes with $\sL(\Zl)$ and $\sR(\Zg)$, and the base change of $\nu$ to $\St$, denoted by  $\tilde\nu:=\St\otimes\nu_V:\tE_L\to\tE_G$, is $\St$-linear and commutes with $\sR(\Zg)$.
\end{definition}

\begin{lemma}\label{lem:nu-explicit}
Under the isomorphism of Proposition~\ref{prop:N}(b), we have the following description of the Miura map:
\[
\nu_V=\Wh(c):\ E_L(V)=\big((V\otimes \mathbf M(\psi_L))^{\ufr_P}\big)^{\ufr_L,\psi_L}\longrightarrow\big(\ub_P^\psi\backslash V\otimes \mathbf M(\psi_L)\big)^{\ufr_L,\psi_L},
\]
\[
c:\ (V\otimes \mathbf M(\psi_L))^{\ufr_P}\hookrightarrow V\otimes \mathbf M(\psi_L)\twoheadrightarrow\ub^\psi_P\backslash V\otimes \mathbf M(\psi_L).
\]
\end{lemma}
\begin{proof}
In the proof of (b), by Hochschild--Serre and Poincar\'e duality, the class of $y\in(\ub_P^\psi\backslash V\otimes\mathbf M(\psi_L))^{\ufr_L,\psi_L}$ equals $y\otimes\omega$, where $\omega$ is a top form, i.e. a generator of $\Lambda^{n_L}\ufr_L$. So $1_\Nn=[1\otimes\omega]$, and $d\cdot1_\Nn=[c(d)\otimes\omega]$.
\end{proof}

\begin{remark}
Proposition~\ref{prop:N} is the computation $\mathcal W^-_L\otimes^{L}_{U_\hbar(\check{\mathfrak n}^L_-)}\psi_L\cong Z(U_\hbar(\check{\mathfrak l}))[n_L]$ of \cite[\S4.4]{bezrukavnikov2008equivariantsatake}; (a)$\Leftrightarrow$(b) is their ``transitivity for a pair of Levi subgroups'' (\S\ref{sec:geo-trans}).
\end{remark}

\subsection{The Verma model of $D_\hbar(G/U)$}\label{sec:verma}
Let $\mathbf{M}:=U_\hbar(\g)/U_\hbar(\g)\ufr\cong U_\hbar(\ub)\otimes\St$, a $(U_\hbar(\g),\St)$-bimodule, and (the case $L=T$ of \S\ref{sec:structures})
\[
E_T(V):=(V\otimes \mathbf{M})^{\ufr}=\Hom_{U_\hbar(\g)}(\mathbf{M},V\otimes \mathbf{M}),\qquad D_\hbar(G/U)=\bigoplus_VV^*\otimes E_T(V).
\]
Left and right multiplication by $\mu_T(s)$ are given by: $\sL^T(s)$ (left), the diagonal action of $s$ on $V\otimes\mathbf M$; and $\sR^T(s)$ (right), multiplication of $s$ on the second factor $\mathbf{M}$, only. It decomposes into \emph{relative weight spaces}, under the adjoint $\tfr$-action, which are the twisted equalizers:
\[
E_T^{(\mu)}:=\{e\in E_T(V):\ \sR^T(s)e=\sL^T(\tau_\mu s)e\ \ \forall s\in\St\},\qquad \mu\in\Lambda ,
\]
In other words, $V^*\otimes E_T^{(\mu)}=\{d:\ d\,\mu_T(s)=\mu_T(\tau_\mu s)\,d\}$. Note that $ \hbar \cdot \mathrm{ad}(s) = \sL^T(s)-\sR^T(s)=\hbar(\lambda-\gamma)(s)$, on $v\otimes y\otimes1$ , where $v\in V_\lambda$, $y\in U_\hbar(\ub)_{-\gamma}$. We have a decomposition:  $E_T(V)=\bigoplus_\mu E_T^{(\mu)}$.

\begin{theorem}[{\cite[\S\S6--7]{ginzburg2022differentialoperatorsgugelfandgraev}}]\label{thm:ET}
$E_T(V)$ is free of rank $\dim V$ over $\St$, with $E_T(V)/\hbar\cong\Oc(T^*(G/U))_V$. Each $E_T^{(\mu)}$ is free over $\St$, and non-zero only for $\mu\in\mathrm{wt}(V)$. The fiber at $\hbar=0$, $E_T^{(\mu)}/\hbar=\bE_T^{(\mu)}$, is the $\mu$-weight space for the right $T$-action.
\end{theorem}

\subsection{The relative Miura bimodule}\label{sec:relmiura}
With $(\Uo,\psio)$ of Remark~\ref{rem:w0L}, $\ufr^\circ=\ufr_P\oplus\ub_L$, put
\[
\cW_L^\circ:=U_\hbar(\lfr)/U_\hbar(\lfr)\ub_L^{\psio},\qquad
\mathbf M(\psio):=U_\hbar(\g)\otimes_{U_\hbar(\pfr)}\cW_L^\circ,\qquad
E_L^\circ(V):=(V\otimes\mathbf M(\psio))^{\ufr^\circ,\psio},
\]
and $\cD^\circ:=D_\hbar(G/\Uo,\psio)=\bigoplus_VV^*\otimes E_L^\circ(V)\cong\cD$. This identification is compatible with $i$ and $\mu$ (Remark~\ref{rem:w0L}).

\begin{definition}\label{def:NT}
With $\mathbf{M}^\vee:=\ufr\backslash U_\hbar(\g)$, we define the relative Miura bimodule as follows:
\[
\Nn^T:=\Tor^{D_\hbar(G)}_{n_P}\big(\ufr\backslash D_\hbar(G),\ D_\hbar(G)/D_\hbar(G)(\ufr^\circ)^{\psio}\big)=\bigoplus_VV^*\otimes\Nn^T(V),
\]
\[
\Nn^T(V):=\Tor^{U_\hbar(\g)}_{n_P}\big(\mathbf{M}^\vee,\ V\otimes\mathbf M(\psio)\big).
\]
Via $\vartheta$ (Lemma~\ref{lem:dagger} for $L=T$), $\Nn^T$ becomes a $G$-equivariant $(D_\hbar(G/U),\cD^\circ)$-bimodule. On $\Nn^T(V)$, $\St$ acts by its action on the first variable $\mathbf{M}^{\vee}$: $s\cdot n:=\mu_T(s)\cdot n$; and $\Zl$ acts by its action on the second variable $V\otimes \mathbf{M}(\psio)$: $\sR(z)n:=n\cdot\mu(z)$.
\end{definition}

The reason we use $\ufr^\circ$ instead of $\mathfrak u$ is the following: with $\ufr$ on both sides, the $\Tor$ would vanish. This is due to the fact that $\ufr_L$ acts locally nilpotently on $\mathbf{M}$, while $\psi_L|_{\ufr_L}\neq0$. The following Lemma is needed for computing the $\Tor$.

\begin{lemma}\label{lem:filt}
Let $\mathfrak k \subset \g$ be a nilpotent Lie subalgebra, and let $\mathfrak i \subset\mathfrak k$ be an ideal, such that
$\mathfrak k=\mathfrak a\ltimes\mathfrak i$. Denote by $\chi$ a character of $\mathfrak k$, with $\chi|_{\mathfrak i}=0$. Let $Y$ be a $\mathfrak k$-module, which is free over $U(\mathfrak a)$. Then $\mathrm H_q(\mathfrak k,\C_{-\chi}\otimes Y)\cong\mathrm H_q(\mathfrak a^\chi\backslash C_\bullet(\mathfrak i,Y))$, the $q^{\mathrm{th}}$ homology for the Chevalley-Eilenberg chain complex $\mathfrak a^\chi\backslash C_\bullet(\mathfrak i,Y)$. For $d=\dim\mathfrak i$, we have:
\[
\mathrm H_d(\mathfrak k,\C_{-\chi}\otimes Y)\ \cong\ \ker\big(\mathfrak a^\chi\backslash Y\to\mathfrak a^\chi\backslash(\mathfrak i^*\otimes Y)\big)\otimes\Lambda^d\mathfrak i ,
\]
\end{lemma}
\begin{proof}
The proof is essentially the same with the argument in Proposition~\ref{prop:N}. 
We filter the complex $C_\bullet(\mathfrak k,\C_{-\chi}\otimes Y)$ by the $\mathfrak i$-degree. The first page of the Hochschild-Serre spectral,  $E^1_{p,q}=\mathrm H_q(\mathfrak a,\Lambda^p\mathfrak i\otimes\C_{-\chi}\otimes Y)$, vanishes for $q>0$ by freeness; for $q=0$, we have $E^1_{p,0}=\mathfrak a^\chi\backslash(\Lambda^p\mathfrak i\otimes Y)$. Then use the Poincar\'e duality $C_\bullet(\mathfrak i,Y)\cong C^{d-\bullet}(\mathfrak i,Y)\otimes\Lambda^d\mathfrak i$, which is $\mathfrak a$-equivariant, we see that:
\[
\mathrm H_d(\mathfrak a^\chi \backslash C_\bullet (\mathfrak i, Y)) \cong \mathrm H^0(\mathfrak a^\chi \backslash C^\bullet (\mathfrak i, Y)\otimes \Lambda^d\mathfrak i) \cong \ker\big(\mathfrak a^\chi\backslash Y\to\mathfrak a^\chi\backslash(\mathfrak i^*\otimes Y)\big)\otimes\Lambda^d\mathfrak i 
\]
\end{proof}

\begin{proposition}\label{prop:NT}
We can rewrite $\Nn^T (V)$ in two ways, by resolving the two variables in $\Tor$:
\begin{enumerate}[label=(\alph*)]
\item \emph{Resolving the second variable}. For $Y:=V\otimes \mathbf{M}$, we have $\Nn^T(V)\cong\ker\big(\ub_L^{\psio}\backslash Y\to\ub_L^{\psio}\backslash(\ufr_P^*\otimes Y)\big)$.
\item \emph{Resolving the first variable}. $\Nn^T(V)\cong\tE_L=\St\otimes_{\Zl,\sL}E_L(V)$, as $(\St, \Zl)$-bimodule. The left $\St$ action on $\Nn^T(V)$ comes from the first factor: $s\cdot n\leftrightarrow s\otimes1$; and the right $\Zl$ action on $\Nn^T(V)$ is identified with right action of $\Zl$ on $E_L(V)$: $\sR(z)\leftrightarrow1\otimes\sR(z)$.\footnote{No translation of $\St$ occurs: two shifts by $2\hbar\rho_L$ cancel, one from $\hc^\circ_L=\tau_{-2\rho_L}\circ\hc_L$, the other from the action of $\mu_T$ on the first variable ($\tau_{-2\rho}$ from Lemma~\ref{lem:dagger}, $\tau_{2\rho_P}$ from $\Lambda^{n_P}\ufr_P$). This is why the relative weight spaces $E_T^{(\eta)}$ and the eigenspaces $\tE_L^{(\eta)}$ below carry the same index $\eta$, and why $\Phi^T_\hbar(\mu_T(s))=s\otimes1$ exactly. Likewise in Proposition~\ref{prop:N}(a) two shifts by $\theta_P^{\pm1}$ cancel. For $L=T$, $\nu'=\mathrm{id}$; for $L=G$ this is the normalization of \cite[Thm.~1.2.2]{ginzburg2022differentialoperatorsgugelfandgraev}.} In particular, for trivial representation, we have  $\Nn^T(\mathrm{triv})=\St\cdot1_{\Nn^T}$, and:
\begin{equation}\label{eq:unitNT}
\mu_T(\hc_L(z))\cdot1_{\Nn^T}=1_{\Nn^T}\cdot\mu(z)\quad(z\in\Zl),\qquad i(y)\cdot1_{\Nn^T}=1_{\Nn^T}\cdot i(y)\quad(y\in U_\hbar(\g)).
\end{equation}
\end{enumerate}
\end{proposition}
\begin{proof}
(a) By \eqref{eq:torPW} and the antipode, we deduce $\Nn^T(V)=\mathrm H_{n_P}(\ufr^\circ,\C_{-\psio}\otimes Y)$. Apply Lemma~\ref{lem:filt}, with $(\mathfrak k,\mathfrak i,\mathfrak a)=(\ufr^\circ,\ufr_P,\ub_L)$. Note that $Y = V\otimes \mathbf{M}$ is free over $U_\hbar(\ub_L)$.

(b) By \eqref{eq:torPW}, we have $\Nn^T(V)=\mathrm H_{n_P}(\ufr,Y')$, with $Y':=V\otimes\mathbf M(\psio)$. Apply Lemma~\ref{lem:filt} again, with $(\mathfrak k,\mathfrak i,\mathfrak a)=(\ufr,\ufr_P,\ufr_L)$, $\chi=0$. Note that $\mathbf M(\psio)\cong U_\hbar(\ub_P)\otimes\cW_L^\circ$ is free over $U_\hbar(\ufr_L)$. Each term of the Chevalley-Eilenberg cochain complex $C^\bullet(\ufr_P,Y')$, is of the form $F_P\otimes\cW_L^\circ$, where $F_P$ can be written as sum of finite-dimensional $L$-modules. Therefore, by Skryabin for $L$, we have $C^\bullet\cong\cW_L^\circ\otimes_{\Zl}\Wh(C^\bullet)$, (where $\Wh=(-)^{\ub_L,\psio}$). Taking $\ufr_L$-coinvariants, recall that (same argument as in the proof of Proposition~\ref{prop:N}) $\ufr_L\backslash\cW_L^\circ\cong\St$, with $z\in\Zl$ acting on the right by $\hc^\circ_L(z)$, the Harish-Chandra map of $\tfr\oplus\ub_L$. Then, by exactness of $\Wh$, and the exactness of $\St\otimes_{\Zl}-$:
\[
\Nn^T(V) \cong \mathrm H^0(\ufr_L \backslash \cW_L^\circ \otimes_{\Zl} \Wh(C^\bullet))\otimes \Lambda^{n_P} \ufr_P \cong \St \otimes_{\Zl} \Wh(\mathrm{H}^0(C^\bullet))
\]
Notice that $\Wh(\mathrm{H}^0(C^\bullet) = ((C^0)^{\ufr_P})^{\bar\ufr_L,\psio} = (Y')^{\ufr^\circ,\psio} = E_L^\circ(V)$, we obtain: 
\[
\Nn^T(V)\cong\St\otimes_{\Zl,\hc^\circ_L}E_L^\circ(V)\otimes\Lambda^{n_P}\ufr_P ,
\]
Under the above isomorphism, $\sR(z)$ acting on $\Nn^T(V)$ goes to $\sR(z)$ acting on $E^\circ_L(V)$. Left multiplication by $s\in\St$ on $\mathbf M^\vee$ acts diagonally, i.e.\ by $\tau_{2\rho_P}(s)$ on $\St$. By Lemma~\ref{lem:dagger} for $L=T$, $\mu_T(s)$ acts as left multiplication by $\tau_{-2\rho}(s)$ on $\mathbf M^\vee$, hence by: $\tau_{2\rho_P}\tau_{-2\rho}(s)=\tau_{-2\rho_L}(s)$ on $\St$. Since
\[
\hc^\circ_L(z)(y)=\hc_L(z)(w_0^Ly)=\hc_L(z)(y-2\hbar\rho_L)
\]
i.e.\ $\hc^\circ_L=\tau_{-2\rho_L}\circ\hc_L$, the map $s\otimes e\mapsto\tau_{2\rho_L}(s)\otimes e$, becomes an isomorphism:
\[
\St\otimes_{\Zl,\hc^\circ_L}E_L^\circ(V)\xrightarrow{\sim}\St\otimes_{\Zl,\hc_L}E_L^\circ(V)
\]
carrying the action of $\mu_T(s)$ to left multiplication by $s$. Finally $E_L^\circ(V)\cong E_L(V)$. For $V=\mathrm{triv}$, we have: $1_{\Nn^T}\cdot\mu(z)=\hc_L(z)\cdot1_{\Nn^T}$. Lemma~\ref{lem:HCbimod} gives the claim for $i$.
\end{proof}

\subsection{The relative Miura map}\label{sec:relmiuramap}
\begin{definition}\label{def:nuprime}
In the same fashion of Definition~\ref{def:nu},
the \emph{relative Miura map} is defined by the action of $d \in D_\hbar(G/U)$ on $1_{\Nn^T}$:
\[
\nu':D_\hbar(G/U)\to\Nn^T,\quad \nu'(d):=d\cdot1_{\Nn^T}
\]
Similarly, the relative Miura map decomposes into $V$-isotypic components:
\[
\nu'=\bigoplus_V\mathrm{id}\otimes\nu'_V, \quad \nu'_V:E_T(V)\to\Nn^T(V)=\tE_L
\]
\end{definition}

\begin{lemma}\label{lem:nuprime}
We have the following properties of the relative Miura map $\nu'$:
\begin{enumerate}[label=(\alph*)]
\item $\nu'_V$ is graded and $\St$-linear, for the left $\St$ structure on the source given by $\sL^T$ on $E_T(V)$; $\nu'_V$ is also compatible with the right $\Zl$ structure, in the sense that: $\nu'_V\circ\sR^T(\hc_Lz)=\sR(z)\circ\nu'_V$ for $z\in\Zl$.
\item $\nu'_V$ sends $\eta$-eigenspace into $\eta$-eigenspace:
\[
\nu'_V(E_T^{(\eta)})\subset\tE_L^{(\eta)}:=\{e\in\tE_L:\ \sR(z)e=\tau_\eta(\hc_Lz)e\ \forall z\in\Zl\}
\]
We write $\nu'_\eta$ for the restriction.
\item In the model of Proposition~\ref{prop:NT}(a), $\nu'_V$ is induced by:
\[
E_T(V)=(Y^{\ufr_P})^{\ufr_L}\subset\mathrm H^0(C^\bullet(\ufr_P,Y))\longrightarrow\mathrm H^0(\ub_L^{\psio}\backslash C^\bullet(\ufr_P,Y)).
\]
For $L=G$ it is the map $d\mapsto d\cdot1$ of \cite[\S6]{ginzburg2022differentialoperatorsgugelfandgraev}.
\end{enumerate}
\end{lemma}
\begin{proof}
(a) It is clear that $\nu'$ is left $D_\hbar(G/U)$-linear, so is left $\St$ linear. As for the right $\Zl$ structure, we have:
\[
\nu'(d\,\mu_T(\hc_Lz))=d\cdot1_{\Nn^T}\cdot\mu(z)=\nu'(d)\cdot\mu(z)
\]
by \eqref{eq:unitNT}. 

(b) For $d\in V^*\otimes E_T^{(\eta)}$, we have: $\nu'(d)\cdot\mu(z)=\nu'(d\,\mu_T(\hc_Lz))=\mu_T(\tau_\eta\hc_Lz)\cdot\nu'(d)$. 

(c) In the resolution of the second variable, by Lemma~\ref{lem:filt}, the class of $y\in\mathrm H^0(\ub_L^{\psio}\backslash C^\bullet(\ufr_P,-))$ is $y\otimes\omega$, where $\omega$ a generator of $\Lambda^{n_P}\ufr_P$. Therefore, $1_{\Nn^T}=[1\otimes\omega]$, and $d\cdot1_{\Nn^T}=[d\otimes\omega]$.
\end{proof}

\section{The comparison maps}\label{sec:kappa}

\subsection{The coaction}\label{sec:coaction-intro}
We abbreviate by $Z:=\Zl$ and $\cD^\natural:=(\W\otimes_Z\cD)^Z$ (Remark~\ref{rem:convention}). In \S\ref{sec:coaction} we will construct a $G$-equivariant homomorphism of graded $\C[\hbar]$-algebras
\[
\delta:\cD\longrightarrow\cD^\natural
\]
and prove that it is an isomorphism (Theorem~\ref{thm:deltaiso}). We use the following properties (Propositions~\ref{prop:step3}, \ref{prop:counit-id}, \S\ref{sec:classical-limit}):
\begin{enumerate}[label=($\delta$\arabic*)]
\item\label{d1} $\delta(i(x))=1\otimes i(x)$ and $\delta(\mu(z))=1\otimes\mu(z)=z\otimes1$; hence $\delta(\mu(z)\,d\,\mu(z'))=(\sP(z)\sC(z')\otimes1)\,\delta(d)$ for $z,z'\in\Zl$.
\item\label{d2} $(\varepsilon\otimes1)\circ\delta=\mathrm{id}_\cD$ for the counit $\varepsilon:\W\to Z$ (Definition~\ref{def:counit}); in particular $\delta$ is injective.
\item\label{d3} Modulo $\hbar$, $\delta$ is the coaction $\Oc(X)\to\Oc(J_L)\otimes_{\C[\cc_L]}\Oc(X)$ of the canonical action of $J_L$ on $X=T^*(G/U_P)/\!\!/_{\psi_L}U_L$.
\end{enumerate}

\begin{remark}[$L=T$]\label{rem:deltaT} In this case, we have 
$\W_{T,\hbar}=D_\hbar(T)=\bigoplus_{\eta}e^\eta\St$ already splits, and $fe^\eta=e^\eta\tau_\eta(f)$, $Z=\St$. $\cD^\natural$ \footnote{which is denoted by $\cD^\dagger$ in \cite[(6.2.4)]{ginzburg2022differentialoperatorsgugelfandgraev}} is just a shift of $D_\hbar(G/U)$:
\[
\big(D_\hbar(T)\otimes_{\St}D_\hbar(G/U)\big)^{\St}=\bigoplus_\eta e^\eta\otimes D_\hbar(G/U)_{(\eta)},\]\[
D_\hbar(G/U)_{(\eta)}:=\{d:\ d\,\mu_T(f)=\mu_T(\tau_\eta f)\,d\}=\bigoplus_VV^*\otimes E_T^{(\eta)},
\]
where we use $\sC(f)(e^\eta\otimes d)=e^\eta\tau_\eta(f)\otimes d=e^\eta\otimes\mu(\tau_\eta f)d$. Therefore, $\delta^T:d=\sum_\eta d_\eta\mapsto\sum_\eta e^\eta\otimes d_\eta$ is an isomorphism of graded $G$-equivariant algebras, with inverse $\varepsilon\otimes1$, given by $\varepsilon(e^\eta f)=f$. This is the coaction map $\delta$ for $L=T$ \cite[(6.2.4)]{ginzburg2022differentialoperatorsgugelfandgraev}.
\end{remark}

\subsection{The map $\kappa$}\label{sec:kappamap}
We view $\W$ and $D^\psi$ as $(\Zg,\Zg)$-bimodules:
\[
\Zg \xrightarrow{\hc_G^L} \Zl \xrightarrow{\sC} \W \xleftarrow{\sP} \Zl \xleftarrow{\hc_G^L} \Zg \xrightarrow{\sR} D^\psi \xleftarrow{\sL} \Zg ,
\]\[
\cB:=(\W\otimes_{\Zg}D^\psi)^{\Zg}\quad(\sP\circ\hc^L_G\leftrightarrow\sL,\ \ \sC\circ\hc^L_G\leftrightarrow\sR).
\]
We define $\MM := \W\otimes_{\Zl}\Nn$, then by Proposition~\ref{prop:N}(a), we have:
\begin{equation}\label{eq:M}
\MM=\W\otimes_{\Zl}\Nn=\W\otimes_{\Zg}D^\psi ,
\end{equation}
with $\nu(d\,\hc^L_G(z))=\nu(d)\,z$ by \eqref{eq:unitN}. Therefore, $\mathrm{id}\otimes\nu$ maps the $\Zl$-equalizer of $\W\otimes_{\Zl}\cD$, to the $\Zg$-equalizer of $\MM$:
\[
\kappa:=(\mathrm{id}_\W\otimes\nu)\big|_{\cD^\natural}:\ \cD^\natural\longrightarrow \cB,\qquad \Phi_\hbar:=\kappa\circ\delta .
\]

\begin{lemma}\label{lem:kappa}
$\cD^\natural$ acts on $\MM$ by the inner action, commuting with the outer actions of $\W$ and $D^\psi$. The identity element, $1_\MM:=1\otimes1_\Nn\in\MM^{\Zg}=\cB$, and by definition, $\kappa$ is given by: $\kappa(u)=u\cdot1_\MM$, such that $u\cdot m=\kappa(u)\cdot m$. Hence $\kappa$ is a $G$-equivariant, graded, $\sP$-linear algebra homomorphism.
\end{lemma}
\begin{proof}
The inner action of $u=\sum_iw_i\otimes d_i \in \cD^\natural$, on $\W \otimes_{\Zl} \Nn$ is given by:
$w'\otimes n\mapsto\sum_iw'w_i\otimes d_in$. 
This action is well defined, due to the equalizer condition. Note that the inner action naturally commutes with the outer actions, as $\Nn$ is a bimodule. $1_\MM\in \cB$ by \eqref{eq:unitN}, and the inner action preserves $\MM^{\Zg}$, so $\kappa(u):=u\cdot1_\MM=\sum_iw_i\otimes\nu(d_i)\in \cB$. Moreover, every $m\in\MM$ can be written into a sum of $w\cdot1_\MM\cdot d$ (the outer action).
Since the inner action of $u$ commutes with the outer actions, we have:
\[
u\cdot(w\cdot1_\MM\cdot d)=w\cdot(u\cdot1_\MM)\cdot d=w\cdot\kappa(u)\cdot d=\kappa(u)\cdot(w\cdot1_\MM\cdot d),
\]
where the last equality is the definition of the inner action of $\kappa(u)\in \cB$ on $\W\otimes_{\Zg}D^\psi$, which also commutes with the outer actions (\S\ref{sec:qhr}). So $u$ and $\kappa(u)$ act in the same way on $\MM$. Therefore
\[
\kappa(uu')=(uu')\cdot1_\MM=u\cdot(u'\cdot1_\MM)=u\cdot\kappa(u')=\kappa(u)\cdot\kappa(u')=\kappa(u)\kappa(u'),
\]
the last product being in $\cB$, since the inner action of $\cB$ on the element $\kappa(u')$ is left multiplication in $\cB$. Also $\kappa(1)=1_\MM$. Therefore, $\kappa$ is a algebra homomorphism.
This is the argument of \cite[(6.2.5)]{ginzburg2022differentialoperatorsgugelfandgraev}; cf.\ also \cite[Thm.~8.1.2(ii)]{ginzburg2018nilheckealgebraswhittaker}. Equivariance, the grading and $\sP$-linearity are clear.
\end{proof}

\begin{proposition}\label{prop:Phi-strong}
$\Phi_\hbar=\kappa\circ\delta$ is a $G$-equivariant homomorphism of graded algebras satisfying \eqref{eq:main-strong}:
\[
\Phi_\hbar(i(x))=1\otimes i^\psi(x),\qquad \Phi_\hbar(\mu(z))=z\otimes1 .
\]
\end{proposition}
\begin{proof}
By \ref{d1}, we have: $\Phi_\hbar(i(x))=1\otimes\nu(i(x))=1\otimes i(x)\cdot1_\Nn=1\otimes1_\Nn\cdot i^\psi(x)$ by \eqref{eq:unitN}. 

For the second identity, $\Phi_\hbar(\mu(z))=\kappa(z\otimes1)=z\otimes1_\Nn$.
\end{proof}

Given Theorem~\ref{thm:deltaiso}, Theorem~\ref{thm:main} is equivalent to: $\kappa$ is an isomorphism.

\subsection{The map $\kappa^T$}\label{sec:kappaT}
Replace $(\W,\cD,\Nn,D^\psi,\Zl,\Zg,\hc^L_G)$ by $(D_\hbar(T),D_\hbar(G/U),\Nn^T,\cD,\St,\Zl,\hc_L)$, using $\cD^\circ\cong\cD$:
\[
D_\hbar(G/U)^\natural:=\big(D_\hbar(T)\otimes_{\St}D_\hbar(G/U)\big)^{\St},\qquad \cB^{T}=\big(D_\hbar(T)\otimes_{\Zl}\cD\big)^{\Zl},
\]
\begin{equation}\label{eq:MT}
\MM^T:=D_\hbar(T)\otimes_{\St}\Nn^T=D_\hbar(T)\otimes_{\Zl}\cD ,\qquad
\kappa^T:=(\mathrm{id}\otimes\nu')\big|_{D_\hbar(G/U)^\natural},\qquad \Phi^T_\hbar:=\kappa^T\circ\delta^T .
\end{equation}

\begin{lemma}\label{lem:kappaT}
$\kappa^T:D_\hbar(G/U)^\natural\to \cB^{T}$ is a well-defined $G$-equivariant graded algebra homomorphism.
\end{lemma}
\begin{proof}
By Lemma~\ref{lem:nuprime}(a), $\nu'$ is left $\St$-linear and $\nu'(d\,\mu_T(\hc_Lz))=\nu'(d)\,\mu(z)$; the rest is the proof of Lemma~\ref{lem:kappa}.
\end{proof}

\begin{proposition}\label{prop:PhiT-strong}
The homomorphism $\Phi^T_\hbar$ is compatible with both $U_\hbar(\g)$ and $\St$ structures. We have: 
$\Phi^T_\hbar(i(x))=1\otimes i(x)$ for $x\in U_\hbar(\g)$, and $\Phi^T_\hbar(\mu_T(s))=s\otimes1$ for $s\in\St$.
\end{proposition}
\begin{proof}
Since $i(x)$ and $\mu_T(s)$ have weight $0$, we have $\delta^T(i(x))=1\otimes i(x)$ and $\delta^T(\mu_T(s))=1\otimes\mu_T(s)=s\otimes1$. By \eqref{eq:unitNT}, $\kappa^T(1\otimes i(x))=1\otimes i(x)\cdot1_{\Nn^T}=1\otimes1_{\Nn^T}\cdot i(x)$, and $\kappa^T(s\otimes1)=s\otimes1_{\Nn^T}$. Finally the identification $\cD^\circ\cong\cD$ fixes $i$ and $\mu$.
\end{proof}

\begin{lemma}\label{lem:relexplicit}
For $V\in\Rep(G)$, the $V$-isotypic parts of the objects under consideration are:
\[
\big(D_\hbar(G/U)^\natural\big)_V=V^*\otimes\bigoplus_{\eta}e^\eta\otimes E_T^{(\eta)},\qquad
\big(\cB^{T}\big)_V=V^*\otimes\bigoplus_{\eta}e^\eta\otimes\tE_L^{(\eta)},\qquad \kappa^T=\mathrm{id}\otimes\textstyle\bigoplus_\eta\nu'_\eta .
\]
Therefore, $\Phi^T_\hbar$ is an isomorphism, iff every $\nu'_\eta:E_T^{(\eta)}\to\tE_L^{(\eta)}$ is.
\end{lemma}
\begin{proof}
The first equality is Remark~\ref{rem:deltaT}. In Proposition~\ref{prop:NT}(b), we have $\MM^T_V=V^*\otimes\bigoplus_\eta e^\eta\otimes\tE_L$, and $\sC(\hc_Lz)(e^\eta\otimes n)=e^\eta\otimes\tau_\eta(\hc_Lz)\,n$. So the equalizer condition on $e^\eta\otimes\tE_L$ cuts out $\tE_L^{(\eta)}$. The formula for $\kappa^T$ is Lemma~\ref{lem:nuprime}(b).
\end{proof}

\subsection{Base change to $\St$}\label{sec:basechange}
Let $\HH_L:=\St\otimes_{\Zl,\sP}\W$, with the commuting structure $\sC$; geometrically, $\HH_L=\mathrm H^{A}_{BM}(\Gr_{\check L})$ (\S\ref{sec:iwahori-strata}). Since $\St$ is free over $\Zl$, base change commutes with taking equalizers. For the $V$-isotypic parts $\cD^\natural_V$, $\cB_V$, we denote their base change by:
\begin{equation}\label{eq:tilde-D}
\widetilde D_V:=\St\otimes_{\Zl}\cD^\natural_V=\{a\in \mathcal Y_L:\ \sC(z)a=\sR(z)a\ \ \forall z\in\Zl\},\qquad \mathcal Y_L:=\HH_L\otimes_{\St}\tE_L,
\end{equation}
\begin{equation}\label{eq:tidle-B}
    \widetilde{\cB}_V:=\St\otimes_{\Zl}\cB_V=\{a\in \mathcal Y_G :\ \sC(\hc^L_Gz)a=\sR(z)a\ \ \forall z\in\Zg\},\qquad \mathcal Y_G:=\HH_L\otimes_{\St}\tE_G,
\end{equation}
We also have the base change of the coaction map $\delta$, denoted by $\tilde\delta$:
\[
\tE_L\xrightarrow{\tilde\delta}\widetilde D_V\xrightarrow{\tilde\kappa=(\mathrm{id}\otimes\tilde\nu)|_{\widetilde D_V}}\widetilde{\cB}_V
\]
By faithful flatness, $\kappa$ (resp.\ $\delta$) is an isomorphism iff $\tilde\kappa$ (resp.\ $\tilde\delta$) is, for all $V$.

\subsection{Twisted equalizers}\label{sec:twisted}
Let $(E,Z)$ be $(\tE_L,\Zl)$ or $(\tE_G,\Zg)$, $\hc_Z:=\hc_L$, resp.\ $\hc$. Note that $\sL(z)\equiv\sR(z)$ modulo $\hbar$ on $E_L(V)$ and $E_G(V)$, simply because both reduce to the structure map at $\hbar=0$ (Theorem~\ref{thm:W}(b), \ref{I1}). Moreover, $\tau_\lambda\equiv\mathrm{id}$ modulo $\hbar$. Thus, the operators:
\[
\theta_{\lambda,z}:=\hbar^{-1}\big(\sR(z)-\tau_\lambda(\hc_Z z)\big),\qquad z\in Z,\ \lambda\in\Lambda,
\]
are well defined on the $\hbar$-torsion free module $E$. The \emph{twisted equalizers} are the $\lambda$-eigenspaces
\[
E^{(\lambda)}:=\{e\in E:\ \sR(z)e=\tau_\lambda(\hc_Z z)\,e\ \ \forall z\in Z\}=\bigcap_z\ker\theta_{\lambda,z} .
\]
Similarly, at the fiber $\hbar=0$, we put $\bE:=E/\hbar E$, and define: $\bE^{(\lambda)}:=\bigcap_z\ker\bar\theta_{\lambda,z}$. We pick homogeneous generators $z_1,\dots,z_n$ of $Z$, and define the following homomorphism that cuts out $E^{(\lambda)}$ inside $E$
\[
\theta_\lambda:=(\theta_{\lambda,z_i})_{i=1,\cdots ,n}:E\to\bigoplus_{i=1}^nE(\deg z_i-2), \quad E^{(\lambda)} = \ker (\theta_\lambda)
\]
All modules are graded, with $\deg \hbar =2$, bounded below, so that the  graded Nakayama's Lemma applies. For $E=\tE_L$, one may also use $\sR\circ\hc^L_G$, because the eigenspaces are the same (Lemma~\ref{lem:ZlZg}).

\subsection{Iwahori strata}\label{sec:iwahori-strata}
We now recall the geometric description of $\W$ and $\tE_G$. It enters the proofs only through Proposition~\ref{prop:HL} below (via Lemma~\ref{lem:sat}), and is used directly in \S\ref{sec:rankone}, \S\ref{sec:weyl} and \S\ref{sec:geometry}.

\begin{theorem}[\cite{BFM2005,bezrukavnikov2008equivariantsatake,ginzburg2018nilheckealgebraswhittaker}]\label{thm:Wgeo}
\begin{enumerate}[label=(\alph*)]
\item $\W_{L,\hbar}\cong \mathrm H^{\check L(\mathcal O)\rtimes\Gm}_{BM}(\Gr_{\check L})$, under which $\Zl=\mathrm H_{\check L(\mathcal O)\rtimes\Gm}(\pt)$, $\sP$ is given by the equivariant parameters, and $\sC(z)=-\cap c_z$, where $c_z$ is the characteristic class of the tautological $\check L(\mathcal O)$-torsor on $\Gr_{\check L}$, attached to $z$. Hence $\HH_L=\mathrm H^A_{BM}(\Gr_{\check L})$.
\item $\tE_G\cong \mathrm H_A(\Gr_{\check G},\IC_V)$, with $\sR(z)=c_z\cup-$.
\end{enumerate}
\end{theorem}

The $\check T$-fixed points of $\Gr_{\check L}$ are $t^\eta$, for all $\eta\in\Lambda$. The connected components of $\Gr_{\check L}$ are labeled by: $\pi_0(\Gr_{\check L})=\Lambda/\mathbb Z\Phi_L^\vee=X^*(Z(L))$, and $Z(\check L)$ acts trivially on $\Gr_{\check{L}}$. Let $I_\eta=I_{\check L}t^\eta\cong\mathbb A^{d(\eta)}$ be the Iwahori orbits, and let $\le$ be a total order on each component,  refining the order defined by orbit closure. Let $Z_{\le\eta}=\bigsqcup_{\eta'\le\eta}I_{\eta'}$ be the closure, and $F_{\le\eta}\HH_L$ the image of $\mathrm H^A_{BM}(Z_{\le\eta})$. Note that $F_\bullet := F_{\leq \eta}$ gives a filtration on $\HH_L$.

\begin{proposition}\label{prop:HL}
The closures of Iwahori orbits $x_\eta:=[\overline{I_\eta}]$ form a basis of the algebra $\HH_L$, with the following nice properties:
\begin{enumerate}[label=(\alph*)]
\item The maps $\mathrm H^A_{BM}(Z_{\le\eta})\to\HH_L$ are injective, and:
\[
\gr_\eta\HH_L=\St\cdot x_\eta,\qquad x_\eta=[\overline{I_\eta}],\ \quad \mathrm{with}\,\, \deg x_\eta=-2d(\eta) 
\]
So that up to the correction terms from lower filtration $F_{<\eta}$, the $(\Zl,\Zl)$-bimodule structure at $x_\eta$ is simply a shift by $\tau_\eta$:
\[
x_\eta\cap c_z\equiv\tau_\eta(\hc_L z)\,x_\eta\ \text{ mod }F_{<\eta}\quad\forall z\in\Zl.
\]
In particular $\{x_\eta\}_{\eta\in\Lambda}$ is an $\St$-basis of $\HH_L$.
\item  After inverting all the roots hyperplanes for $\beta \in \Delta_L$, $\HH_L$ splits. More precisely,
$\HH_{L,\beta}=\bigoplus_{\lambda\in\Lambda}\C[\afr^*_\beta]\,[t^\lambda]$, where $[t^\lambda]$ is the class of the fixed point, and $\sC(z)[t^\lambda]=\tau_\lambda(\hc_Lz)[t^\lambda]$. Moreover, $x_\eta\in\sum_{\lambda\le\eta}K[t^\lambda]$, where $K = \mathrm{Frac}(\St)$.
\item At the fiber $\hbar=0$: $\bar\HH_L:=\HH_L/\hbar=\bS\otimes_{\C[\cc_L]}\Oc(J_L)$, and its restriction to $\{\check\beta\neq0\ \forall\beta\}$ is $\bigoplus_\lambda\Oc\cdot e^\lambda$, the functions on $T\times\tfr^*_{L\text{-}rs}$. A function $f\in\bar\HH_L\otimes_{\bS}\bE$ has $T$-weight $\lambda$, if and only if: $\xi_{\bar z}f=(\partial_\lambda\bar z)f$ for all $\bar z\in\C[\cc_L]$. Here, $\xi_{\bar z}=\hbar^{-1}(\sC(z)-\sP(z))$ mod $\hbar$ denotes the Hamiltonian vector field of $\bar z$.
\end{enumerate}
\end{proposition}
\begin{proof}
(a) Odd vanishing for affine pavings gives the injectivity and $\gr_\eta\HH_L=\St x_\eta$. The last formula holds because $c_z|_{t^\eta}=\tau_\eta(\hc_Lz)$ in the normalization of \S\ref{sec:HC}, and $x_\eta\cap c_z-\tau_\eta(\hc_Lz)x_\eta$ is supported on $\overline{I_\eta}\smallsetminus I_\eta$. (b) is the localization theorem: the $A$-weights on the tangent spaces of the $A$-stable curves in $\Gr_{\check L}$ are the $\check\beta+n\hbar$, $\beta\in\Phi_L$, so the Euler classes of the fixed points become units off the $\beta$-walls. (c) $J_L$ is the constant torus $T$ over the regular semisimple locus of $\cc_L$, and $\bS\otimes_{\C[\cc_L]}-$ is the pull-back along $\tfr^*\to\cc_L$.
\end{proof}

\begin{remark}\label{rem:HL-alg}
Part (c) is classical: it only uses Theorem~\ref{thm:W}(a). Parts (a) and (b) could also be derived from the description of $\W$ as a spherical nil-Hecke algebra in \cite{ginzburg2018nilheckealgebraswhittaker}, using its Bruhat filtration and its localization at the $\beta$-walls; we do not pursue this.
\end{remark}

\section{The classical limit}\label{sec:classical}

\subsection{Classical counterparts}\label{sec:clcounterparts}
For a subalgebra $\mathfrak k\subset\g$, and a character $\chi$ of $\mathfrak k$, we put $\chi+\mathfrak k^\perp:=\{\xi\in\g^*:\ \xi|_{\mathfrak k}=\chi\}$. We denote:
\[
X:=T^*(G/U,\psi_L)=G\times_U(\psi_L+\ufr^\perp)=T^*G/\!\!/_{\psi_L}U,\qquad T^*_\psi(G/N)=G\times_N(\psi+\nfr^\perp)=T^*G/\!\!/_{\psi}N,
\]
They are Hamiltonian reductions of $T^*G$ for the right translation actions. The left $G$-actions are Hamiltonian, with moment maps:
\begin{equation}\label{eq:mom}
\mu_X:X\to\g^*,\qquad \mu^\psi:T^*_\psi(G/N)\to\g^*,\qquad (g,\xi)\mapsto\Ad(g)\xi=g\xi g^{-1}
\end{equation}
For $\xi\in\psi_L+\ufr^\perp$, we have: $\xi|_{\ufr_P}=0$, thus, $\xi|_\pfr\in(\pfr/\ufr_P)^*=\lfr^*$. This is well defined up to the coadjoint action of $U_L$. Denote $\chi_L: \lfr^* \to \cc_L = \lfr^* /\!\!/L$, and $\chi_G: \g^* \to \cc_G=\g^*/\!\!/G $, then this gives:
\[
\pi_L:X\to\cc_L,\quad (g,\xi)\mapsto\chi_L(\xi|_\pfr),\qquad \pi:=\chi_G\circ\mu^\psi:T^*_\psi(G/N)\to\cc_G .
\]
An equivalent way to describe $\pi_L$ is via the right $L$ action on $G/U_P$, using the fact that $L$ normalize $U_P$. We obtain the moment map $\mu_L: T^*(G/U_P) \to \lfr^*$, given by $(g,\xi) \in G\times_{U_P} \ufr_P^\perp =T^*(G/U_P)  \mapsto \xi|_{\lfr} \in \lfr^*$. Composing with $\chi_L:\lfr^*\to\cc_L$, it descends to $X=T^*(G/U_P)/\!\!/_{\psi_L}U_L$, and the induced map $X\to\cc_L$ is $\pi_L$. 
Since $\chi_G$ restricted to $\ufr_P^\perp$ factors through $\lfr^*$, these form commutative squares:
\begin{equation}\label{eq:mom-square}
\begin{tikzcd}
X\arrow[r,"\mu_X"]\arrow[d,"\pi_L"']&\g^*\arrow[d,"\chi_G"]\\
\cc_L\arrow[r]&\cc_G
\end{tikzcd}
\qquad\qquad
\begin{tikzcd}
T^*_\psi(G/N)\arrow[r,"\mu^\psi"]\arrow[dr,"\pi"']&\g^*\arrow[d,"\chi_G"]\\
&\cc_G
\end{tikzcd}
\end{equation}
Therefore, $X$ is a $G$-scheme over $\g^*\times_{\cc_G}\cc_L$. The structures of \S\ref{sec:structures} have the following classical limits:

\begin{center}
\begin{tabular}{lll}
\toprule
quantum & classical & structure maps\\
\midrule
$\cD$ & $\Oc(X)$ & $i\mapsto\mu_X^*$, $\ \mu|_{\Zl}\mapsto\pi_L^*$, $\ \hbar^{-1}(\sL(z)-\sR(z))\mapsto\xi_{\bar z}:=\{\pi_L^*\bar z,-\}$\\
$D^\psi$ & $\Oc(T^*_\psi(G/N))$ & $i^\psi\mapsto(\mu^\psi)^*$, $\ \mu^\psi|_{\Zg}\mapsto\pi^*$\\
$\W_{L,\hbar}$ & $\Oc(J_L)$ & $\sP,\sC\mapsto(J_L\to\cc_L)$\\
$\Nn$ & $\Oc(Z_{\rm Miura})$ & $\nu\mapsto$ restriction\\
$\MM$, $\cB$ & $\MM_0$, $\cB_0$ & see below\\
\bottomrule
\end{tabular}
\end{center}

All these are $\Sym(\g)$-algebras via the moment maps to $\g^*$, and all maps considered below are maps between $\Sym(\g)$-algebras. The vector fields $\xi_{\bar z}$, $\bar z\in\C[\cc_L]$, are the infinitesimal action of $J_L$, which preserves $\mu_X$. The Lie algebra of $J_L$ is $\mathrm{Lie} (J_L) = T^*\cc_L$.

\subsubsection*{The Miura variety}
Define the Miura variety, $Z_{\rm Miura}\subset X$ by:
\[
Z_{\rm Miura}:=G\times_{U_L}\{\xi\in\g^*:\ \xi|_\ufr=\psi_L,\ \xi|_\nfr=\psi\}\ \cong\ G\times\cc_L\ \cong\ \cc_L\times_{\cc_G}T^*_\psi(G/N),
\]
where we use Kostant for $L$. We define the $G$-equivariant Miura map, by the natural inclusion: $Z_{\rm Miura}\to X$, $(g,\xi)_{U_L}\mapsto(g,\xi)_U$. Note that this is a morphism over $\g^*\times_{\cc_G}\cc_L$. Then $\Oc(Z_{\rm Miura})=\Oc(\cc_L)\otimes_{\Oc(\cc_G)}\Oc(T^*_\psi(G/N))=\Nn/\hbar$, and $\nu\bmod\hbar$ is the pull-back: $\Oc(X)\to\Oc(Z_{\rm Miura})$. We define the classical analog of $\MM$, as the function ring on $J_L \times_{\cc_L} Z_{\rm Miura}$:
\[
\MM_0:=\Oc\big(J_L\times_{\cc_G}T^*_\psi(G/N)\big)=\Oc(J_L\times_{\cc_L}Z_{\rm Miura})=\MM/\hbar ,
\]
It is a $\Sym(\g)$-algebra via $\mu^\psi$. Let $p_1:J_L\to\cc_L\to\cc_G$, $p_2=\pi$. With the product symplectic structure on $J_L\times T^*_\psi(G/N)$, $J_L\times_{\cc_G}T^*_\psi(G/N)$ can be viewed as a smooth coisotropic subvariety, whose zero foliation is spanned by the Hamiltonian vector fields: $\xi_{\bar z}\,$  of  $\, p_1^*\bar z-p_2^*\bar z$ \footnote{such that $ \xi_z f = \{p_1^*(\bar z) - p_2^*(\bar z), f \}$, by definition $\xi_{\bar z}$ is the Hamiltonian vector field generated by $p_1^*(\bar z) - p_2^*(\bar z)$}, $\bar z\in\C[\cc_G]$. Note that $\hbar^{-1}(za-az)\bmod\hbar=\xi_{\bar z}(\bar a)$ for $a\in\MM$, $z\in\Zg$. Therefore, the classical counterpart of $\cB$ becomes the Poisson centralizer:
\[
\cB_0:=\{f\in \MM_0:\ \xi_{\bar z}f=0\ \ \forall\bar z\in\C[\cc_G]\}.
\]

\begin{lemma}\label{lem:P}
$\cB_0= \MM_0^{J_G} = \Oc (J_L \times_{\cc_L} Z_{\mathrm{Miura}})^{J_G}$.
\end{lemma}
\begin{proof}
The vector fields $\xi_{\bar z}$, are the infinitesimal action of the sections $d\bar z$, of $T^*\cc_G=\mathrm{Lie}\,J_G$, which generate $\mathrm{Lie}\,J_G$. Therefore, $\cB_0$ is the space of invariants of the fiberwise identity component $J_G^0$. Since $J_G$ is flat over $\cc_G$ with connected generic fibers, we see that $J_G^0$ is dense in $J_G$. Similarly, the same holds in $J_G\times_{\cc_G}X'$, for $X'=J_L\times_{\cc_G}T^*_\psi(G/N)$, which is flat and reduced over $\cc_G$. For $f\in \cB_0$ the functions $\mathrm{act}^*f$ and $\mathrm{pr}^*f$ equals on a dense open subset, hence equals everywhere.
\end{proof}

\subsection{The classical limit of $\Phi_\hbar$}\label{sec:clGannon}
The classical counterpart of Theorem~\ref{thm:main} reads as follows, which has been proved in \cite{Gannon_2025}:
\begin{theorem}[{\cite[Cor.~2.8]{Gannon_2025}}]\label{thm:gannon}
$\Oc(X)\cong \cB_0= \MM_0^{J_G}$ as $\Sym(\g)\otimes\C[\cc_L]$-algebras, compatible with $G$ and $J_L$ actions. In other word, this isomorphism are $G$- and $J_L$-equivariant. Moreover:
\begin{enumerate}[label=(\roman*)]
\item restriction to a Kostant section gives an equivalence:
\[
\kappa_G:\cc_G\to\g^*_\reg,\quad \mathrm{QCoh}(\g^*_\reg)^G\simeq\Oc(J_G)\text{-comod}
\]
This is Kostant--Whittaker descent, see \cite[Prop.~2.3, Lemma 2.4]{Gannon_2025}. Under this equivalence, we have: $\kappa_G^*(\cB_0)  = \kappa_G^* (\MM_0^{J_G})=\Oc(J_L)$. 
\item 
 $\Oc(X)=\Oc(X_\reg)$ \cite[Prop.~2.6]{Gannon_2025}.
\item 
The Kostant--Whittaker slice of $X$, we denote by 
$\mathcal S:=X\times_{\g^*}\kappa_G(\cc_G)$. $\mathcal{S}$ is a trivial $J_L$-torsor over $\cc_L$ \footnote{Indeed, we can pick a section to identify $\mathcal{S} \cong J_L$} over $\cc_L$.
\end{enumerate}
\end{theorem}
Gannon states this for $(\Uo,\psio)$; we transport it by Remark~\ref{rem:w0L}.

\begin{proposition}\label{prop:classical}
$\Phi_0:=\Phi_\hbar\bmod\hbar:\Oc(X)\to \MM_0$ is the pull-back along the action map:
\[
a:\ J_L\times_{\cc_L}Z_{\rm Miura}\to X,\qquad (j,x)\mapsto j\cdot x,
\]
It gives an isomorphism of $\Sym(\g)\otimes\C[\cc_L]$-algebras, with image: $\cB_0= \MM_0^{J_G}$.
\end{proposition}
\begin{proof}
The first statement is \ref{d3} together with the description of $\nu$ mod $\hbar$ above. Note that $\Phi_0$ is a map of $G$-equivariant $\Sym(\g)$-algebras, and the $G$-moment functions are $J_L$-invariant. Thus we have:
\[
\delta_0(\mu^*x)=1\otimes\mu^*x,\quad \mathrm{and}\quad \kappa(1\otimes i(x))=1\otimes i^\psi(x)
\]
It is $\C[\cc_L]$-linear and $J_L$-equivariant. Restricting to $\g^*_\reg$, then applying $\kappa_G^*$, we get a $J_L$-equivariant morphism: $J_L\to \mathcal S$, of $J_L$-torsors over $\cc_L$. By (iii), it is an isomorphism. By (i) and (ii), $\Phi_0$ is an isomorphism onto $\MM_0^{J_G}$, and $\MM_0^{J_G}=\cB_0$ by Lemma~\ref{lem:P}.
\end{proof}

\begin{remark}\label{rem:Bbar}
The notation is justified: $\cB/\hbar=\cB_0$. Indeed, $\cB$ is the kernel of $m\mapsto\big(\hbar^{-1}(z_im-mz_i)\big)_i$ (for generators $z_i$ of $\Zg$, acting by $\sC\circ\hc^L_G$ on the left, and by $\sR$ on the right), it is a map into the $\hbar$-torsion free module $\MM^{\oplus n}$. Hence, $\cB\cap\hbar\MM=\hbar\cB$, so $\cB/\hbar\hookrightarrow\MM/\hbar=\MM_0$, and its image lies in $\cB_0$, since $\hbar^{-1}(za-az)\bmod\hbar=\xi_{\bar z}(\bar a)$. Conversely, $\Phi_0$ factors through $\cB/\hbar$, and its image is $\cB_0$ by Proposition~\ref{prop:classical}. Note that, in general, taking equalizers does not commute with reduction modulo $\hbar$.
\end{remark}

\begin{corollary}\label{cor:classical}
Let $\bar{\mathfrak q}\subset\bS = \C[\tfr^*]$, be a prime containing no $\check\beta$, $\beta\in\Phi_L$. Then $\bE_{L,\bar{\mathfrak q}}=\bigoplus_\lambda\bE^{(\lambda)}_{L,\bar{\mathfrak q}}$, and $\bar\nu:\bE^{(\lambda)}_{L,\bar{\mathfrak q}}\xrightarrow{\sim}\bE^{(\lambda)}_{G,\bar{\mathfrak q}}$ is an isomorphism for every $\lambda$.
\end{corollary}
\begin{proof}
Base change $\Phi_0$ along $\C[\cc_L]\to\bS$, and then localize at $\bar{\mathfrak q}$. The Poisson centralizer $\cB_0$ becomes: $\{a\in\bar\HH_L\otimes_{\bS}\bE_G:\xi_{\bar z}a=\bar\theta_{0,z}a\}$ by flat base change, since it is a kernel. Under this, the $V$-isotypic part of $\Oc(X)$ becomes $\bE_L$.
By Proposition~\ref{prop:HL}(c), $J_L$ becomes the constant torus $T$, and the coaction becomes $f\mapsto\sum_\lambda e^\lambda\otimes f_\lambda$, for the $T$-weight decomposition of $\bE_L$.  A funtion $f$ has weight $\lambda$, if and only if $\xi_{\bar z}f=(\partial_\lambda\bar z)f$, for all $\bar z$, i.e.\ $f\in\bE_L^{(\lambda)}$. Similarly, the Poisson centralizer $\cB_0$ becomes $\bigoplus_\lambda e^\lambda\otimes\bE_G^{(\lambda)}$, and $\Phi_0$ becomes $\bigoplus_\lambda\bar\nu|_{\bE_L^{(\lambda)}}$. The conclusion follows.
\end{proof}

\subsection{The classical Miura maps}\label{sec:cltorsor}
We identify $\g^*\cong\g$ using the Killing form, then: $\ufr^\perp=\bfr$, $(\ufr^\circ)^\perp=\tfr\oplus\ufr_P\oplus\ub_L$. Under this, the character $\psio$ corresponds to $e_L\in\ufr_L$, which is regular nilpotent in $\lfr$; the character $\psi'$ corresponds to $e:=e_L+e_P$, where $e_P\in\ufr_P$, $e$ is regular nilpotent in $\g$. Then we are able to identify:
\[
X=G\times_{\Uo}(e_L+\tfr+\ufr_P+\ub_L),\qquad T^*(G/U)=G\times_U\bfr,\qquad
\TpsiUt:=\tfr^*\times_{\cc_G}T^*_{\psi'}(G/\bar U)=G\times\tfr^*,
\]
where the last identification is by Kostant $T^*_{\psi'}(G/\bar U)\cong G\times\cc_G$. We write $\tilde\g:=G\times_B\bfr\to\tfr^*$ for the Grothendieck--Springer resolution, so that $T^*(G/U)=G\times_U\bfr\to\tilde\g$ is a $T$-torsor. By Theorem~\ref{thm:W}(b), \ref{I1}, Theorem~\ref{thm:ET}:
\[
\bE_G=\Oc(\TpsiUt)_V,\qquad \bE_L=\bS\otimes_{\C[\cc_L]}\Oc(X)_V,\qquad \bE_T:=E_T(V)/\hbar=\Oc(T^*(G/U))_V .
\]

\begin{lemma}\label{lem:Zprime}
Denote the "base change" of $X$ over $\cc_L$ to $\tfr^*$ by  
$X_{\tfr}:=\tfr^*\times_{\cc_L}X$. Then we have the following isomorphism:
\[
G\times_{U_P}(e_L+\tfr+\ufr_P) \cong X_{\tfr}, \quad (g,e_L+y+u)_{U_P}\mapsto(y,(g,e_L+y+u)_{\Uo})
\]
where $y \in \tfr$ and $(g,e_L+y+u)_{\Uo} \in X$.
Taking $V$-isotypic part of the function ring, we get: $\Oc(X_{\tfr})_V=\bE_L$. Moreover, the map:
\[
m:X_{\tfr}= G\times_{U_P}(e_L+\tfr+\ufr_P)\to T^*(G/U),\qquad (g,\xi)_{U_P}\mapsto(g,\xi)_U
\]
is an $G$-equivariant morphism over $\tfr^*$ and over $\g^*$.
\end{lemma}
\begin{proof}
By Kostant's theorem for $L$, we see that $\bar U_L$ acts freely on $e_L+\tfr+\ub_L = e_L + \bar\bfr_L$ (by the adjoint action), with quotient equals $(e_L + \bar\bfr_L) /\bar{U}_L =\cc_L$. Its restriction to $e_L+\tfr\to\cc_L$ is given by : $y\mapsto\chi_L(y)$. Therefore, $(\bar u,e_L + y)\mapsto(y,\Ad(\bar u)(e_L+y))$ is an isomorphism $\bar U_L\times(e_L+\tfr)\xrightarrow{\sim}\tfr^*\times_{\cc_L}(e_L+\tfr+\ub_L)$. To see this \footnote{a more conceptual way to think about this is: By Kostant's theorem for $L$, $\chi_L:e_L+\bar\bfr_L\to\cc_L$ ($\bar\bfr_L=\tfr\oplus\ub_L$) is a trivial $\bar U_L$-torsor
for the adjoint action. Its pull-back along $\tfr^*\to\cc_L$, has the section: $y\mapsto(y,e_L+y)$, since
$\chi_L(e_L+y)=\chi_L(y)$. The isomorphism follows.
}, given $(y,x) \in \tfr^*\times_{\cc_L}(e_L+\tfr+\ub_L)$, which means $x\in e_L+\tfr+\ub_L$, $y\in \tfr^*$, with $\chi_L(x)=\chi_L(y) \in \cc_L$, we deduce that $x$ and $e_L+y$ lie in the same $\bar U_L$-orbit, and the conjugating element $\bar u \in \bar U_L$, sending $x \mapsto e_L + y$, is unique. Since $\Ad(\bar U_L)$ preserves $\ufr_P$, we have a $U_P$-equivariant isomorphism \footnote{Indeed $\mathring U$-equivariant. Here $\mathring U=U_P\rtimes\bar U_L$ acts on the left by: $\bar u'\cdot(\bar u,\xi)=(\bar u'\bar u,\xi)$, where $\bar u' \in \bar U_L$;
and $h\cdot(\bar u,\xi)=(\bar u,\Ad(\bar u^{-1}h\bar u)\xi)$ , where $h\in U_P$. Here $\Ad(U_P)$ preserves $e_L+\tfr+\ufr_P$, as $U_P$
acts trivially on $\pfr/\ufr_P$.}:
\[
\bar U_L \times(e_L + \tfr + \ufr_P) \xrightarrow{\sim} \tfr^* \times_{\cc_L} (e_L + \tfr + \ub_L + \ufr_P)
\]
Combining this with $\Uo=U_P\rtimes\bar U_L$, we deduce that $X_{\tfr}=\tfr^* \times_{\cc_L} X $ equals:
\[
 G\times_{U_P \rtimes \bar U_L} (e_L + \tfr + \ub_L + \ufr_P) \times_{\cc_L} \tfr^* \xrightarrow{\sim} G\times_{U_P \rtimes \bar U_L}( \bar U_L \times (e_L + \tfr + \ub_L + \ufr_P)) \cong  G \times_{U_P} (e_L + \tfr + \ufr_P)
\]
This is the desired isomorphism. The map $m$ is well defined, because $e_L+\tfr+\ufr_P\subset\bfr$, and $U_P\subset U$. The structure maps over $\tfr^*$ are give by: $(g,\xi)_{U_P} \mapsto \xi|_{\tfr} \in \tfr^*$ and $(g,\xi)_{U} \mapsto \xi|_{\tfr} \in \tfr^*$, clearly they give the same element in $\tfr^*$ via $m$; The structure maps over $\g^*$ are given by: $(g,\xi)_{U_P}\mapsto g\xi g^{-1} \in \g^*$ and $(g,\xi)_{U}\mapsto g\xi g^{-1} \in \g^*$, they also equal via $m$. The conclusion follows.
\end{proof}

After base change to $\tfr^*$, the natural inclusion: $Z_{\mathrm{Miura}} \hookrightarrow X$ in \S\ref{sec:clcounterparts}, becomes $j: \TpsiUt = \tfr^* \times_{\cc_L} Z_{\mathrm{Miura}} \hookrightarrow X_\tfr$. Now we have maps between geometric spaces, or torsors, over $\tfr^*$:
\[
\TpsiUt \xrightarrow{j} X_\tfr \xrightarrow{m} T^*(G/U)
\]
They induce pull-backs on the function rings:
\[
\Oc(T^*(G/U)) \xrightarrow{m^*} \Oc(X_\tfr) \xrightarrow{j^*} \Oc(\TpsiUt)
\]
These are precisely the Miura maps in the classical case, as will be proved in the following Proposition.

\begin{proposition}\label{prop:clNT}
Under the identification: $\bE_T=\Oc(T^*(G/U))_V$, and $\bE_L=\Oc(X_{\tfr})_V$, the reduction $\bar\nu':=\nu'_V\bmod\hbar$ is the pull-back $m^*$. Similarly, under $\bE_G=\Oc(\TpsiUt)_V$, the reduction $\bar\nu$ of $\tilde\nu$ is the pull-back $j^*$ along $j:\TpsiUt=\tfr^*\times_{\cc_L}Z_{\rm Miura}\to X_\tfr$. Their composition,  $\bar\nu_T:=\bar\nu\circ\bar\nu'$, is the pull-back via the composition $m\circ j$:
\[
m\circ j:\TpsiUt\to T^*(G/U),\quad (g,y)\mapsto (g,e+y)_U
\]
\end{proposition}

\begin{proof}
The second statement is \S\ref{sec:clcounterparts} base changed to $\bS$. For the first, use the model of
Proposition~\ref{prop:NT}(a): with $Y=V\otimes\mathbf M$, the relative Miura maps $\nu'_V$ is (Lemma~\ref{lem:nuprime}(c)):
\[
\nu_V': 
E_T(V)=(Y^{\ufr_P})^{\ufr_L}\longrightarrow \mathrm H^0\big(\ufr_P,\ \ub_L^{\psio}\backslash Y\big)=\Nn^T(V).
\]
Modulo $\hbar$, we know that: $\mathbf M/\hbar = \Oc(\ufr^\perp) =\Oc(\bfr)$, $Y/\hbar = V\otimes \mathbf M /\hbar = V\otimes \Oc(\bfr)$,
$Y^{U}/\hbar = (V\otimes \mathbf M)^\ufr /\hbar=\Oc(G\times_U\bfr)_V$. Taking
$\ub_L^{\psio}$-coinvariants of $Y$, which becomes  $\ub_L^{\psio} \backslash V\otimes \Oc(\bfr)$ after modulo $\hbar$, corresponds to the restriction from $\bfr$ to $\{\xi\in\bfr:\ \xi|_{\ub_L}=\psio\}=e_L+\tfr+\ufr_P$. Moreover, to deal with $\mathrm{H}^0(\ufr_P, -)$, we need to recall the action of
$x\in\ufr_P$ on $Y = V\otimes \mathbf M$. By definition, it is given by the left action (diagonal action) of $x$ \footnote{equivalently, left multiplication by $r(x)$, the right translation fields corresponds to $x$}. Since $\ufr_P \subset \ufr$, and $\mathbf M = U_\hbar(\g)/U_\hbar(\g)\ufr$, $x\cdot y = \hbar [x, y]$ holds for $y \in \mathbf{M}$. Therefore,  the action of $x$, $x\cdot =\hbar D_x$ on $Y$, with $D_x = x_V \otimes 1 + 1\otimes \mathrm{ad} (x)$ is the infinitesimal $U_P$-action \footnote{geometrically speaking, on $G\times \bfr$, the action of $x \in \ufr_P$ won't touch the fiber direction $\bfr$, because $\ufr_P \subset \ufr$, and $\langle \ufr, \bfr \rangle =0$. This implies the $\ufr_P$ action purely comes from its action on $G$, which is the same as the infinitesimal $U_P$-action}. Write $D = (D_x, x\in \ufr_P)$. Since $Y$ is $\hbar$-torsion free, we see $\mathrm H^0(\ufr_P,-)=\ker D$. So after reduction modulo $\hbar$, it reduces into taking the $U_P$-invariants:
\[
\Nn^T(V)/\hbar\ \hookrightarrow\ \Oc\big(G\times(e_L+\tfr+\ufr_P)\big)_V^{U_P}=\Oc(X_\tfr)_V=\bE_L ,
\]
It is an isomorphism, because both sides are graded free $\bS$-modules, of the same rank $\dim V$ (Proposition~\ref{prop:NT}(b)). 
Consider the action of $D_\hbar(G/U)/\hbar = \Oc(G\times \bfr)^U$ on $\Nn^T/\hbar = \Oc(G\times (e_L + \tfr + \ufr_P))^{U_P}$. It is easy to see that that action is given by the restriction of $U$-invariant functions from $G\times\bfr$ to $G\times(e_L+\tfr+\ufr_P)$, which
lands in $U_P$-invariants since $U_P\subset U$, and $e_L+\tfr+\ufr_P$ is $\Ad(U_P)$-stable. By definition, $\bar\nu'$ is given by multiplying with $1 \in  \Oc(G\times (e_L + \tfr + \ufr_P))^{U_P}$, thus, we deduce $\bar\nu'=m^*$.
For $L=G$ ($n_P=0$) this is \cite[\S7]{ginzburg2022differentialoperatorsgugelfandgraev}. The last statement follows
from $m(j(g,y))=(g,e_L+y+e_P)_U$.
\end{proof}

\begin{remark}
For the classical $\Tor^{\Oc(T^*G)}_{n_P}$, it becomes the Tor between the structure sheaves of:
\[
\mu_U^{-1}(0)=G\times\bfr, \quad \mathrm{and}\quad \mu_{\Uo}^{-1}(\psio)=G\times(e_L+\tfr+\ufr_P+\ub_L)
\]
These two subvarieties in $T^*G\cong G\times\g$ have intersection:  $\mu_U^{-1}(0) \cap \mu_{\Uo}^{-1}(\psio) = G\times(e_L+\tfr+\ufr_P)$, which has excess dimension $n_P$. The top Tor computes the function ring of the intersection:
\[
\Tor^{\Oc(T^*G)}_{n_P} (\Oc(G\times\bfr), \,\,\Oc(G\times(e_L+\tfr+\ufr_P+\ub_L)) =\Oc(G\times(e_L+\tfr+\ufr_P))\otimes\Lambda^{n_P}\ufr_P
\]
But this is strictly larger than $\Nn^T(V)/\hbar$. We can find the reason from the proof above. Indeed, the excess
directions are the $\ufr_P$-directions of the Koszul complex, given by $\hbar D_x, x\in \ufr_P$. Modulo $\hbar$ directly, these differentials $\hbar D_x$ go to zero. What we need is the
$\hbar$-linear part, $D=(D_x,x\in \ufr_P)$, which is exactly the Chevalley--Eilenberg differential of $U_P$.
\end{remark}

For $T\subset L\subset G$, we have three important commutative group schemes over $\tfr^*$. They act on the corresponding spaces $T^*(G/U)$, $X_\tfr$ and $\TpsiUt$ we studied above.
\begin{enumerate}
    \item[(T)] $J_T = T\times \tfr^*$, the constant group scheme. It acts on $T^*(G/U)$ via the $T\times \tfr^* \twoheadrightarrow T$, and $T$'s action on $T^*(G/U)$ is induced by the right $T$-action on $G/U$. $t \in T: t\cdot (g,\xi)_U\mapsto (gt^{-1}, t\xi t^{-1} = \Ad(t)\xi)_U$.
    \item[(L)] $J_{L,\tfr}:=\tfr^*\times_{\cc_L}J_L$, the base change of $J_L$ to $\tfr^*$. $J_{L,\tfr}$ acts on $X_{\tfr}$, by the base change of the $J_L$-action.
    \item[(G)] $J_{G,\tfr}:=\tfr^*\times_{\cc_G}J_G$, the base change of $J_G$ to $\tfr^*$. $J_{G,\tfr}$ acts on $\TpsiUt=G\times \tfr^*$ in the following way. For $y\in \tfr^*$, denote $\chi_G(y) \in \cc_G$, the image of $y$ under $\chi_G: \tfr^* \to \cc_G$; consider the image of $\chi_G(y)$ under the Kostant section $\kappa_G : \cc_G \to \g^*$, and take $z \in G$ centralize $\kappa_G \circ \chi_G (y)$. Then $(y,z)$ defines a point in $J_{G,\tfr}$; its action on $(g,y) \in \TpsiUt$ is given by $(g,y)\cdot z = (gz,y)$.
\end{enumerate}

For a commuting group scheme $H$ acting on $Y$ over $\tfr^*$, and a character $\chi:H\to\Gm$, (where $\Gm$ stands for the trivial group scheme over $\tfr^*$), we put
\[
\Oc(Y)^{(\chi)}:=\{f\in\Oc(Y):\ \mathrm{act}^*f=\chi\cdot\mathrm{pr}^*f\} \footnote{in other words, such $f \in \Oc(Y)$, satisfying $f(h\cdot y) = \chi (h)f(y)$ for $\forall\, h\in H,\, y\in Y$}.
\]
For $\eta \in \mathbb X^*(T)$, the corresponding $\eta: T\to \Gm$ induces a character of the group schemes $J_T, J_{L,\tfr}$, and $J_{G,\tfr}$, because their generic fibers are just $T$. We still denote it by $\eta$ for simplicity.

\begin{lemma}\label{lem:eigen}
\begin{enumerate}[label=(\alph*)]
\item $\bE_T^{(\eta)}=\Oc(T^*(G/U))_V^{(\eta)}$, for the $J_T$ action.
\item There is a homomorphism between group schemes $\rho_L:J_{L,\tfr}\to J_T$ over $\tfr^*$, which is an isomorphism over $\tfr^*_\beta$ (the complement of the hyperplanes $\check\beta=0$, $\beta\in\Phi_L$). Under $\rho_L$, we have $\bE_L^{(\eta)}=\Oc(X_{\tfr})_V^{(\eta\circ\rho_L)}$, for every $\eta$.
\item Similarly, there is a homomorphism $\rho_G:J_{G,\tfr}\to J_T$ (which is the case $L=G$ of part (b)) is an isomorphism over $\tfr^*_{rs}$, and $\bE_G^{(\eta)}=\Oc(\TpsiUt)_V^{(\eta\circ\rho_G)}$.
\end{enumerate}
\end{lemma}
\begin{proof}
(a) is Theorem~\ref{thm:ET}.  (b) For $y\in\tfr^*$, the element $x=e_L+y\in\bfr_L$ is regular in $\lfr$. We claim the centralizer in $L$ is contained in the Borel: $Z_L(e_L+y)\subset B_L$. Indeed, we write $x = x_s +  x_n$, by the Jordan-Chevalley decomposition. Then $Z_L(x)\subset Z_L(x_s)$, and $M := Z_L(x_s) $ is a connected Levi subgroup of $L$,  with $x_n$ regular nilpotent in $\mathfrak m = \mathrm{Lie} (M)$. Thus, $Z_L(x) = Z_L(x_s) \cap Z_L(x_n) = M \cap Z_L(x_n) = Z_M(x_n)$, and $Z_M(x_n)=Z(M)\cdot Z_M(x_n)^{\rm unip}$ lies in the unique Borel of $M$ containing $x_n$, which is $B_L\cap M$, and our claim follows.

By Kostant for $L$, we see $e_L+y=\bar u_y\cdot (\kappa_L\circ\chi_L(y))\cdot \bar u_y^{-1}$, for a unique $\bar u_y\in\bar U_L$. Therefore, $\mathrm{Ad}(\bar u_y)$ induces $Z_L(\kappa_L\circ \chi_L (y)) \xrightarrow{\sim} Z_L(e_L +y)$, so we have an isomorphism:
\[
J_{L,\tfr} =\{(y,g):g\in Z_L(\kappa_L\circ \chi_L (y))\}  \xrightarrow{\simeq}\{(y,g):g\in Z_L(e_L+y)\},\quad g \mapsto \bar u_y \cdot g\cdot \bar u_y^{-1}
\]
Now, we define $\rho_L(y,g):=([\bar u_y \cdot g\cdot \bar u_y^{-1}], y) \in T \times \tfr^*$, where $[-]$ denotes the image of the projection $B_L \twoheadrightarrow B_L/U_L = T$. Over $\tfr^*_\beta$, $e_L+y$ is regular semisimple, thus $Z_L(e_L+y)=u_yTu_y^{-1}$, with $e_L+y=u_y\cdot y\cdot u_y^{-1}$, and $u_y\in U_L$. Then $\rho_L$ becomes the canonical identification of the fibers of $J_L$ with $T$, over the regular semisimple locus, so $\rho_L$ is an isomorphism there. By Proposition~\ref{prop:HL}(c) and Corollary~\ref{cor:classical}, over $\tfr^*_\beta$, the conditions $\bar\theta_{\eta,z}f=0, \,\forall\,z\in\Zl$, says exactly that $f$ has weight $\eta$, under this identification of $J_{L,\tfr}|_{\tfr^*_\beta}\cong T \times \tfr^*_{\beta}$. Hence we get:  $\bE_{L}^{(\eta)}|_{\tfr^*_\beta}=\Oc(X_{\tfr,\beta})_V^{(\eta\circ\rho_L)}$. Both $\bE_L^{(\eta)}$ and $\Oc(X_\tfr)^{(\eta\circ\rho_L)}_V$ are saturated in the torsion-free $\bS$-module $\bE_L$, because they are the kernels of maps to torsion-free modules. Therefore, we have: $\bE_{L}^{(\eta)} = \bE_L \cap \bE_{L}^{(\eta)}|_{\tfr^*_{\beta}}$, and $\Oc(X_\tfr)^{(\eta\circ\rho_L)}_V = \Oc(X_\tfr)_V \cap\Oc(X_\tfr)^{(\eta\circ\rho_L)}_V |_{\tfr^*_\beta} $, the conclusion follows. (c) is (b) for $L=G$.
\end{proof}

Let $\tilde\g_\reg\subset\tilde\g$ be the preimage of $\g^*_\reg$ under $(g,\xi)_B\mapsto\Ad(g)\xi$. By Kostant, the Grothendieck--Springer map restricts to an isomorphism:
\[
\tilde\g_\reg\xrightarrow{\ \sim\ }\tfr^*\times_{\cc_G}\g^*_\reg,\qquad (g,\xi)_B\mapsto(\xi|_{\tfr},\Ad(g)\xi)
\]
It is proper, birational and quasi-finite over $\g^*_\reg$, and the target is smooth, because $\chi_G$ is smooth on $\g^*_\reg$, so Zariski's Main Theorem applies. We identify the two sides. Recall that the $G$-moment map of the Whittaker cotangent bundle gives $\mu^{\psi'}:  T_{\psi'}^*(G/\bar U) = G \times \cc_G \to \g^*_{\mathrm{reg}}$, which is a $J_G$-torsor. After base change it to $\tfr^*$, we get:
\[
\TpsiUt = G\times \tfr^* \to \tilde\g_\reg = \tfr^*\times_{\cc_G}\g^*_\reg, \quad (g,y)\mapsto(y,g\cdot\kappa_G\circ\chi_G(y)\cdot g^{-1})
\]
which is a $J_{G,\tfr}$-torsor. Using the homomorphism $\rho_G:J_{G,\tfr}\to J_T$, we put $\TpsiUt\times^{J_{G,\tfr}}J_T:=(\TpsiUt\times_{\tfr^*} J_T)/J_{G,\tfr}$. This is an $J_T$-torsor over $\tilde\g_\reg$, with $\Oc(\TpsiUt\times^{J_{G,\tfr}} J_T)=\Oc(\TpsiUt\times_{\tfr^*} J_T)^{J_{G,\tfr}}$.
We also denote $X_{\tfr, \reg}$, $T^*(G/U)_\reg$ to be the preimages of $\g^*_\reg \subset \g^*$ under their $G$-moment maps.

\begin{proposition}\label{prop:torsor}
\begin{enumerate}[label=(\alph*)]
\item There are homomorphisms $\rho_{G,L}:J_{G,\tfr}\to J_{L,\tfr}$, $\rho_G:J_{G,\tfr}\to J_T$, and the following isomorphisms of torsors over $\tilde\g_\reg$:
\[
X_{\tfr, \reg}\cong\TpsiUt\times^{J_{G,\tfr}}J_{L,\tfr},\qquad T^*(G/U)_\reg\cong\TpsiUt\times^{J_{G,\tfr}}J_T,
\]
under which $j:\TpsiUt\to X_\tfr$ and $m\circ j:\TpsiUt\to T^*(G/U)$ takes the form $p\mapsto(p,1)$. Moreover, we have: $\Oc(X_{\tfr})=\Oc(X_{\tfr, \reg})$, $\Oc(T^*(G/U))=\Oc(T^*(G/U)_\reg)$.
\item $m$ is $\rho_L$-equivariant: 
$m(k\cdot x)=\rho_L(k)\cdot m(x)$. Hence, $m_\reg(p,k)=(p,\rho_L(k))$, and $\rho_G=\rho_L\circ\rho_{G,L}$.
\item $\rho_{G,L}$ is an isomorphism over $\tfr^*_\alpha$, which is the complement of the hyperplanes $\check\alpha=0$, $\alpha\in\Phi\smallsetminus\Phi_L$.  $\rho_G$ is $W$-equivariant, with $W$ acting on $J_{G,\tfr}$ through $\tfr^*$, and $W$ acting on $J_T$ diagonally.
\end{enumerate}
\end{proposition}
\begin{proof}
(a) By Theorem~\ref{thm:gannon}(i),(iii), the $G$-equivariant scheme $X_\reg\to\g^*_\reg$ is recovered from its Kostant--Whittaker slice, $\mathcal S\cong J_L$, in the following manner: $X_\reg\cong T^*_{\psi'}(G/\bar U)\times^{J_G}\mathcal S$. Here $J_G$ acts on $\mathcal S$ commuting with $J_L$, hence factor through a homomorphism $J_G\times_{\cc_G}\cc_L\to J_L$ \cite[\S2]{Gannon_2025}. This is the formula \eqref{eq:ginzburg}. Base change along $\tfr^*\to\cc_L$ gives $X_{\tfr,\reg}\cong\TpsiUt\times^{J_{G,\tfr}} J_{L,\tfr}$, with $\rho_{G,L}$ the base change of that homomorphism. The natural inclusion, $Z_{\rm Miura}\hookrightarrow X$ ,becomes $p\mapsto (p,1)$, by Proposition~\ref{prop:classical}. The case $L=T$ \footnote{take $X=T^*(G/U)$, $\cc_T=\tfr^*$, $J_T=T\times\tfr^*$} gives the second isomorphism. $\Oc(X)=\Oc(X_\reg)$ is Theorem~\ref{thm:gannon}(ii), and base change along the flat map $\tfr^*\to\cc_L$ gives $\Oc(X_\tfr)=\Oc(X_{\tfr,\reg})$. The case $L=T$ gives the last equality.

(b) In the model of Lemma~\ref{lem:Zprime}, $z\in Z_L(e_L+y)\subset B_L$ acts by $(g,\xi)\mapsto(gz^{-1},\Ad(z)\xi = z\cdot \xi\cdot z^{-1})$. We decompose $z=t\cdot v$, with $ t=\rho_L(z)\in B_L/U_L= T$, $v\in U_L$. Within $G\times_U\bfr$, we have:
\[
(gv^{-1}t^{-1},\Ad(tv)\xi)_U=(gt^{-1}\cdot(tv^{-1}t^{-1}),\Ad(tv)\xi)_U=(gt^{-1},\Ad(t)\xi)_U .
\]
So if we denote the point $k=(y,z) \in J_{L,\tfr}$, and $x \in X_\tfr$, then $m(k\cdot x)=\rho_L(k)\cdot m(x)$. Under the isomorphism in (a), we have: $m(p,k)=\rho_L(k)\cdot m(j(p))=(p,\rho_L(k))$. Well-definedness on $(pa,\rho_{G,L}(a)^{-1}k)=(p,k)$, for $a\in J_{G,\tfr}$, and freeness of the $J_T$-action give $\rho_L\circ\rho_{G,L}=\rho_G$.

(c) Let $y\in\tfr^*_\alpha$, and put $x:=e_L+y$. In a weight basis of $\ufr_P$, ordered by height, $\mathrm{ad}(e_L)$ raises the
height, and $\mathrm{ad}(y)$ is diagonal, so $\mathrm{ad}(x)|_{\ufr_P}$ is triangular with diagonal entries $\alpha(y)$,
$\alpha\in\Phi(\ufr_P) = \Phi \setminus \Phi_L$. These are all non-zero, which means $\mathrm{ad}(x):\ufr_P\to\ufr_P$ is invertible.

\emph{Claim: the orbit map $U_P\to x+\ufr_P$, $h\mapsto\Ad(h)x$, is bijective.} As $\ufr_P$ is an ideal of $\pfr$,
$U_P$ acts trivially on $\pfr/\ufr_P$, because $[\ufr_P, \pfr] \subset \ufr_P$. So $\Ad(U_P)x\subset x+\ufr_P$. The stabilizer of $x$ in $U_P$ has Lie algebra:
$\ker\mathrm{ad}(x)|_{\ufr_P}=0$, hence is trivial, because $\mathrm{ad}(x)$ is invertible. Thus, the orbit has dimension $\dim\ufr_P$. It is
closed, and $x+\ufr_P$ is irreducible of the same dimension, so they must equal: $\Ad(U_P)x=x+\ufr_P$. Hence, there is
a unique $h_y\in U_P$, with $\Ad(h_y)(e_L+y)=e+y$, and $y\mapsto h_y$ is a morphism on $\tfr^*_\alpha$. The bijective
morphism: $U_P\times(e_L+\tfr^*_\alpha)\xrightarrow{\sim} e_L+\tfr^*_\alpha+\ufr_P$, between smooth varieties, is an isomorphism.

Next, $Z_G(x)\subset Z_G(x_s)$. Since $x\in\bfr_L$, we know $x_s=\Ad(u)y = uyu^{-1}$, for some $u\in U_L$. Note that $Z_G(y)$ is generated by $T$, and
the unipotent subgroups $U_\gamma$, with $\gamma(y)=0$. Those $U_\gamma$'s are contained in $L$, due to  $y\in\tfr^*_\alpha$. Therefore,
$Z_G(x)\subset uZ_G(y)u^{-1}\subset L$, and: $Z_G(e_L+y)=Z_L(e_L+y)$. We have:
\[
\rho_{G,L}:\ Z_G(e+y)\xrightarrow{\ \sim\ }Z_L(e_L+y),\qquad a\mapsto h_y^{-1}ah_y ,
\]
an isomorphism of group schemes over $\tfr^*_\alpha$. It is the map of (b): with
\[
j(g,y)=(g,e+y)_{U_P}=(gh_y,e_L+y)_{U_P}
\]
we have:
\[
j(ga,y)=(gh_y\cdot h_y^{-1}ah_y,\ e_L+y)_{U_P}
\]
For the $W$-equivariance, it suffices to check it over $\tfr_{rs}^*$. Over the regular semisimple locus, we see that $\rho_G(y,\cdot)$ equals the composition:
\[
Z_G(\kappa_G \circ \chi_G (y))\xrightarrow[\simeq]{\mathrm{Ad}(\bar u_y)} Z_G(e+y) = \mathrm{Ad}(u_y) T\xrightarrow{\sim} T
\]
If we replace $y$ by $wy$, the above composition will change by $\mathrm{Ad}(b)$, where $b=u_{wy}^{-1}\bar u_{wy}\bar u_y^{-1}u_y\in N_G(T)$, representing $w\in W$.
\end{proof}

\begin{lemma}[Eigenfunctions on induced torsors]\label{lem:torsor-eigen}
Let $\rho:J_{G,\tfr}\to H$ be a homomorphism of commutative group schemes over $\tfr^*$ (we use $\rho_G$ with $H=J_T$, and $\rho_{G,L}$ with $H=J_{L,\tfr}$), and let $\chi$ be a character of $H$. Restriction along $p\mapsto(p,1)$ gives an isomorphism: $\Oc(\TpsiUt\times^{J_{G,\tfr}}H)^{(\chi)}\xrightarrow{\sim}\Oc(\TpsiUt)^{(\chi\circ\rho)}$.
\end{lemma}
\begin{proof}
An eigenfunction $f$ with
$f(p,hh')=\chi(h')f(p,h)$ means $f(p,h)=\chi(h)f_0(p)$. The $J_{G,\tfr}$-invariance of $f$ under $(p,h)\cdot z=(pz,\rho(z)^{-1}h)$ implies $f_0(pz)=\chi(\rho(z))f_0(p)$.
\end{proof}

\begin{corollary}[Classical relative Ginzburg--Kazhdan]\label{cor:clGK}
For every $\eta\in\Lambda$:
\begin{enumerate}[label=(\alph*)]
\item $\bar\nu'_\eta:\bE_T^{(\eta)}\to\bE_L^{(\eta)}$ is an isomorphism;
\item $\bar\nu^{(\eta)}:\bE_L^{(\eta)}\to\bE_G^{(\eta)}$ is an isomorphism, i.e.\ $0\to\bE_L^{(\eta)}\xrightarrow{\bar\nu}\bE_G\xrightarrow{\bar\theta_\eta}\bigoplus_i\bE_G$ is exact. There is also an isomorphism  $\bar\nu_{T,\eta}:\bE_T^{(\eta)}\to\bE_G^{(\eta)}$;
\item $\bar\nu'$ becomes an isomorphism over $\tfr^*_\beta$. $\bar\nu$ becomes an isomorphism over $\tfr^*_\alpha$. In particular, generically all three terms are isomorphic: $\bE_{T,\bar K}\cong\bE_{L,\bar K}\cong\bE_{G,\bar K}$.
\end{enumerate}
\end{corollary}
\begin{proof}
(a) By Lemma~\ref{lem:eigen}, Proposition~\ref{prop:torsor} and Lemma~\ref{lem:torsor-eigen}, $m^*$ on eigenfunctions is
\[
\begin{aligned}
\Oc(T^*(G/U))^{(\eta)}&=\Oc(\TpsiUt\times^{J_{G,\tfr}}J_T)^{(\eta)}\xrightarrow{\sim}\Oc(\TpsiUt)^{(\eta\circ\rho_G)}\\
&=\Oc(\TpsiUt)^{(\eta\circ\rho_L\circ\rho_{G,L})}\xleftarrow{\sim}\Oc(\TpsiUt\times^{J_{G,\tfr}}J_{L,\tfr})^{(\eta\circ\rho_L)}=\Oc(X_{\tfr})^{(\eta\circ\rho_L)} .
\end{aligned}
\]
(b) Similarly, we have $j^*:\Oc(X_{\tfr})^{(\eta\circ\rho_L)}\xrightarrow{\sim}\Oc(\TpsiUt)^{(\eta\circ\rho_G)}$. (c) $\rho_L$ is an isomorphism over $\tfr^*_\beta$, $\rho_{G,L}$ is an isomorphism over $\tfr^*_\alpha$. $\rho_G = \rho_{L}\circ \rho_{G,L}$ is an isomorphism over $\tfr_{rs}^*$.
\end{proof}

\section{Generic structure, saturation}\label{sec:generic-sat}

\subsection{Two algebraic lemmas}

We shall repeatedly use the following two simple facts.

\begin{lemma}\label{lem:alg-fact}
Assume $S$ is a normal Notherian domain, and $\mathcal E$ is free over $S$, $\mathcal Q$ is torsion free over $S$. Let $f : \mathcal E \xrightarrow{} \mathcal Q$ a homomorphism between $S$-modules, and set $M := \ker (f) \subset \mathcal E$. Then $M$ is saturated inside $\mathcal E$, and is a reflexive $S$-module.
\end{lemma}

\begin{proof}
$M$ is saturated in $\mathcal E$ is equivalent to the quotient $\mathcal E /M$ is torsion free; the latter is a submodule inside $\mathcal Q$, which is torsion free. $M$ is reflexive is equivlant to  $M = \cap_{\pfr, \mathrm{ht} (\pfr)=1} M_{\pfr}$. Take $x \in \cap_{\pfr, \mathrm{ht}(\pfr)=1} M_\pfr$, since $M_\pfr \subset \mathcal E_\pfr$, and $\cap_{\pfr, \mathrm{ht}(\pfr)=1} \mathcal E_\pfr = \mathcal E$ becasue $\mathcal E$ is free over $S$, we deduce $x \in \mathcal E$. Consider $f(x) \in \mathcal Q$: by localizing the exact sequence $0 \to M \to \mathcal E \xrightarrow{f} \mathcal Q$ at $\pfr$, its still exact: $0 \to M_\pfr \to \mathcal E_\pfr \xrightarrow{f_\pfr} \mathcal Q_\pfr$. Thus $f_\pfr (x) = (f(x))_\pfr =0$ in $\mathcal Q_\pfr$. Since $\mathcal Q$ is torsion free, we have $\mathcal Q \hookrightarrow \mathcal Q_\pfr$, thus $f(x)=0$ in $\mathcal Q$. Therefore, we see $x \in M$. 
\end{proof}

\begin{lemma}\label{lem:reflexive}
Let $S$ be a Noetherian normal domain, $\mathcal Q$ a torsion-free $S$-module and $M\subset \mathcal Q$ a reflexive (e.g.\ free) submodule of finite rank. If $M_{\mathfrak p}=\mathcal Q_{\mathfrak p}$ for every prime $\mathfrak p$ of height one, then $M=\mathcal Q$.
\end{lemma}
\begin{proof}
$M\otimes K=\mathcal Q\otimes K$ and $\mathcal Q\hookrightarrow \mathcal Q\otimes K$. For $n\in \mathcal Q$ and every height-one $\mathfrak p$, $n\in M_{\mathfrak p}$, so $n\in\bigcap_{\mathrm{ht}(\mathfrak p)=1}M_{\mathfrak p}=M$, due to the reflexive property.
\end{proof}

\subsection{Generic structure}\label{sec:generic}

\begin{lemma}[Generic structure]\label{lem:generic}
After base change to $K$, all the algebras and modules in our considerations split into $\lambda$-eigenspaces for the relvant bimodule structure. In words, we have:
\begin{enumerate}[label=(\alph*)]
\item $\tE_{L,K}=\bigoplus_{\lambda\in\Lambda}\tE_{L,K}^{[\lambda]}$, $\tE_{G,K}=\bigoplus_{\lambda\in\Lambda}\tE_{G,K}^{[\lambda]}$
with $\dim_K\tE_{L,K}^{[\lambda]} = \dim_K\tE_{G,K}^{[\lambda]}=\dim V_\lambda$.  $\sR(z)$ acts on $\tE_{L,K}^{[\lambda]}$ by $\tau_\lambda(\hc_L z)$ for $z\in\Zl$; $\sR(z)$ acts on $\tE_{G,K}^{[\lambda]}$ by $\tau_\lambda(\hc z)$ for $z \in \Zg$.
\item $\tE_L^{(\lambda)}=\tE_L\cap\tE_{L,K}^{[\lambda]}$, and $\tE_G^{(\lambda)}=\tE_G\cap\tE_{G,K}^{[\lambda]}$, are saturated submodules of $\tE_L$ and $\tE_G$, respectively, hence torsion free and reflexive. $\tE_L/\tE_L^{(\lambda)}$ and $\tE_G/\tE_G^{(\lambda)}$ are torsion free, with the fibers at $\hbar=0$ embed into their classical counterparts: $\tE_L^{(\lambda)}/\hbar\hookrightarrow\bE_L^{(\lambda)}$, $\tE_G^{(\lambda)}/\hbar\hookrightarrow\bE_G^{(\lambda)}$.
\item The same holds at the fiber $\hbar=0$: $\bE_{L,\bar K}=\bigoplus_\lambda\bE^{[\lambda]}_{L,\bar K}$, and $\bE_{G,\bar K}=\bigoplus_\lambda\bE^{[\lambda]}_{G,\bar K}$.  For $\bar z \in \C[\cc_L] $ or $\C[\cc_G]$, $\bar\theta_{\lambda',z}$ acts on $\bE^{[\lambda]}_{L,\bar K}$ or $\bE^{[\lambda]}_{G,\bar K}$ by $\partial_{\lambda-\lambda'}\bar z$. Similarly, the $\lambda$-eigenspace can be described as: $\bE_L^{(\lambda)}=\bE_L\cap\bE^{[\lambda]}_{L,\bar K}$, $\bE_G^{(\lambda)}=\bE_G\cap\bE^{[\lambda]}_{G,\bar K}$.
\end{enumerate}
\end{lemma}

Statements (b) and (c) follow from (a) and its $\hbar=0$ analogue, because $\tE_L$, $\tE_G$, $\bE_L$ and $\bE_G$ are torsion free and, by Lemma~\ref{lem:casimir}, for $\lambda\neq\lambda'$ some $\tau_\lambda(\hc_Z z)-\tau_{\lambda'}(\hc_Z z)$ (resp.\ $\partial_{\lambda-\lambda'}\bar z$) is non-zero, so that the $\lambda$-eigenspace in $\tE_{L,K}$ and $\tE_{G,K}$ are exactly $\tE^{[\lambda]}_{L,K}$ and $\tE^{[\lambda]}_{L,K}$, respectively. Saturation is by Lemma~\ref{lem:alg-fact}. For (a) we give one proof for $\tE_G$ and two for $\tE_L$: via the relative Miura map (\S\ref{sec:genericRel}, using only \ref{I1}), and via \ref{I2} (\S\ref{sec:genericI}, which also gives the splitting off the $\beta$-walls used in Proof I). See \S\ref{sec:geo-eigen} for the geometry.

\subsubsection{The module $\tE_G$}\label{sec:genericE2}
For $\tE_G$, (a) is the generic splitting of \cite{bezrukavnikov2008equivariantsatake}. Under the identification of $\tE_G$ with the Kostant--Whittaker reduction of $U_\hbar(\g)\otimes V$, base changed to $\St$, it corresponds to the filtration of $V\otimes \mathbf{M}$ by universal Verma modules shifted by the weights of $V$. Here $\mathbf{M}$ is the universal Verma module for the Borel $\bfr_\nfr =\tfr\oplus\nfr$. The subquotient indexed by $\lambda$ contributes $\dim V_\lambda$ copies of $\St$ on which $\sL(z)$ acts by $\tau_\lambda(\hc z)$, and the filtration splits over $K$ because these characters are pairwise distinct (Lemma~\ref{lem:casimir}). The $\hbar=0$ statement follows in the same way. Alternatively, Lemma~\ref{lem:diag} below with $L=G$ is exactly this statement, and so is the argument of \S\ref{sec:genericRel} with $L=G$.

\subsubsection{The module $\tE_L$, via the relative Miura map}\label{sec:genericRel}

\begin{lemma}\label{lem:genericIII}
$\nu'_V:E_T(V)\to\tE_L$ and $\tilde\nu:\tE_L\to\tE_G$ are injective, and isomorphisms after localization at $(\hbar)$; likewise at $\hbar=0$ over $\bar K$.
\end{lemma}
\begin{proof}
All three modules are free of rank $\dim V$ (Theorems~\ref{thm:ET}, \ref{thm:W}(b), \ref{I1}). $\det\nu'_V$ and $\det\tilde\nu$ are homogeneous elements in $\St$, with non-zero reductions $\det\bar\nu'$, $\det\bar\nu \in \bar S$ (Corollary~\ref{cor:clGK}(c)). Hence neither determinant lies in $(\hbar)$.The statement over $\bar K$ is Corollary~\ref{cor:clGK}(c).
\end{proof}

\begin{proof}[Proof of Lemma~\ref{lem:generic}(a) for $\tE_L$]
By Lemma~\ref{lem:nuprime}(b), $E_T(V)=\bigoplus_\eta E_T^{(\eta)}$, with $\nu'_V(E_T^{(\eta)})\subset\tE_L^{(\eta)}$, and the characters $\tau_\eta\circ\hc_L$ of $\Zl$ are pairwisely distinct. By Lemma~\ref{lem:genericIII}, base change to $K$ gives:
\[
\tE_{L,K}=\bigoplus_\eta\tE^{[\eta]}_{L,K},\quad \tE^{[\eta]}_{L,K}:=\nu'_V(E_T^{(\eta)})_K
\]
On it $\sR(z)$, $z\in\Zg$, acts by $\tau_\eta(\hc z)$, and these are again distinct characters of $\Zg$.
Since $\tilde\nu_K$ is an isomorphism commuting with $\sR(\Zg)$, so it maps $\tE^{[\eta]}_{L,K}$ onto $tE^{[\eta]}_{G,K}$. Therefore, $\tE^{[\eta]}_{L,K}\cong\tE^{[\eta]}_{G,K}$, with the same dimension $\dim V_\eta$. Same at $\hbar=0$.
\end{proof}

\subsubsection{The module $\tE_L$, from \ref{I2}}\label{sec:genericI}

\begin{lemma}[Diagonalization off the $\beta$-walls]\label{lem:diag}
Let $E_T(V)=(V\otimes \mathbf{M})^{\ufr}=\bigoplus_\nu E_T^{(\nu)}$ be the decomposition into relative weight spaces (\S\ref{sec:verma}), and $\Phi:E_T(V)_\beta\xrightarrow{\sim}\tE_{L,\beta}$ the isomorphism of \cite[Theorem 5.8]{macerato2026equivariantlevirestriction}. Then for $z\in\Zl$ and $\xi\in E_T^{(\nu)}$,
\[
\sR(z)\Phi(\xi)=\tau_\nu(\hc_Lz)\,\Phi(\xi).
\]
Consequently $\tE_{L,\beta}=\bigoplus_\lambda\tE^{(\lambda)}_{L,\beta}$, with $\tE^{(\lambda)}_{L,\beta}=\Phi(E^{(\lambda)}_{T,\beta})$ free of rank $\dim V_\lambda$ over $\C[\afr^*_\beta]$. The same holds at $\hbar=0$ over $\{\check\beta\ne0\ \forall\beta\}$.
\end{lemma}
\begin{proof}
Let $\phi_\hbar:\mathbf M(\psi_L)_\beta\to\widehat\Gamma_{\psi_L}(\mathbf{M}\otimes\C[\afr^*_\beta])$ be the bimodule isomorphism of \cite[(5.9)]{macerato2026equivariantlevirestriction}, $w_L=\phi_\hbar(1)$. For $z\in\Zl$ we have $z\cdot1=1\cdot z$ in $\mathbf M(\psi_L)$, so $z\,w_L=w_L\cdot\hc_L(z)$. The intertwiner $f_\xi$ satisfies $f_\xi(x\cdot s)=f_\xi(x)\cdot\tau_\nu(s)$ for $s\in\St$. Hence $z\,f_\xi(w_L)=f_\xi(w_L)\cdot\tau_\nu(\hc_Lz)$; apply $(V\otimes\phi_\hbar)^{-1}$. The last claim follows from Lemma~\ref{lem:casimir} for $\Zl$ and from $\hc=\hc_L\circ\hc^L_G$.
\end{proof}

\begin{lemma}\label{lem:ZlZg}
$\tE_L^{(\lambda)}=\{e\in\tE_L:\ \sR(z)e=\tau_\lambda(\hc z)\,e\ \ \forall z\in\Zg\}$, and similarly for $\bE_L^{(\lambda)}$.
\end{lemma}
\begin{proof}
The inclusion $\subset$ is by Lemma~\ref{lem:relHC}(c). Both sides are saturated (Lemma~\ref{lem:alg-fact}) and agree over $K$: by Lemmas~\ref{lem:generic}(a), they both equal $\tE_{L,K}^{[\lambda]}$.
\end{proof}

\subsection{Saturation and reflexivity}\label{sec:saturation}
Recall that $\widetilde D_V\subset\mathcal{Y}_{L}$ and $\widetilde{\cB}_V\subset\mathcal{Y}_G$ are equalizers, i.e.\ kernels of homomorphisms from free $\St$-modules to torsion-free ones. By Lemma~\ref{lem:alg-fact}, we have the following properties of the equalizers $\widetilde D_V$ and $\widetilde{\cB}_V$:

\begin{lemma}\label{lem:sat}
\begin{enumerate}[label=(\alph*)]
\item In $\mathcal Y_{L,K}=\bigoplus_{\lambda}K[t^\lambda]\otimes_K\tE_{L,K}$, and $\mathcal Y_{G,K}=\bigoplus_{\lambda}K[t^\lambda]\otimes_K\tE_{G,K}$, we have:
\[
\widetilde D_V=\mathcal Y_L\cap\bigoplus_\lambda[t^\lambda]\otimes\tE^{[\lambda]}_{L,K},\qquad \widetilde{\cB}_V=\mathcal Y_G\cap\bigoplus_\lambda[t^\lambda]\otimes\tE^{[\lambda]}_{G,K};
\]
In particular $\widetilde D_V$ is also the $\Zg$-equalizer in $\mathcal{Y}_L$:
$\widetilde D_V=\mathcal Y_L^{\Zl}=\mathcal Y_L^{\Zg}$.
\item $\widetilde D_V$, $\widetilde{\cB}_V$ are finitely generated reflexive $\St$-modules.
\item If $\pfr$ is a height-one prime and not a $\beta$-wall, then $(\widetilde D_V)_{\mathfrak p}=\bigoplus_\lambda[t^\lambda]\otimes\tE^{(\lambda)}_{L,\mathfrak p}$, $(\widetilde{\cB}_V)_{\mathfrak p}=\bigoplus_\lambda[t^\lambda]\otimes\tE^{(\lambda)}_{G,\mathfrak p}$, and $\tilde\kappa_{\mathfrak p}=\bigoplus_\lambda\tilde\nu^{(\lambda)}_{\mathfrak p}$, with $\tilde\nu^{(\lambda)}:=\tilde\nu|_{\tE_L^{(\lambda)}} : \tE_L^{(\lambda)} \to \tE_G^{(\lambda)}$.
\end{enumerate}
\end{lemma}
\begin{proof}
Both equalizers are kernels of homomorphisms between free $\St$-modules: $\ker(\mathcal Y_L\to\mathcal Y_L^{\oplus r})$, and $\ker(\mathcal Y_G\to\mathcal Y_G^{\oplus r})$, hence saturated and reflexive over $\St$ (Lemma~\ref{lem:alg-fact}). Recall that a saturated submodule $M\subset\mathcal Y_L$ satisfies $M=\mathcal Y_L\cap M_K$, and the same holds for $\mathcal{Y}_G$. By Proposition~\ref{prop:HL}(b) and Lemma~\ref{lem:generic}(a), the generic fibers, $\widetilde D_{V,K}$, $\widetilde{\cB}_{V,K}$, are spanned by the $[t^\lambda]\otimes\tE^{[\lambda']}_{L,K}$, $[t^\lambda]\otimes\tE^{[\lambda']}_{G,K}$, with $\tau_\lambda\circ\hc_Z=\tau_{\lambda'}\circ\hc_Z$, i.e.\ $\lambda=\lambda'$ (Lemma~\ref{lem:casimir}). The equality in (a) follows. Moreover, the generic fibers of $\mathcal Y_L^{\Zl}$ and $\mathcal Y_L^{\Zg}$ coincide, thus $\mathcal Y_L^{\Zl} = \mathcal Y_L^{\Zg}$. Because only $\lambda\in\mathrm{wt}(V)$ occurs, so $\widetilde D_V,\widetilde{\cB}_V$ lie in finitely many $\St x_\eta\otimes\tE_H$. (c) follows from (a) and Proposition~\ref{prop:HL}(b); $\tilde\nu(\tE_L^{(\lambda)})\subset\tE_G^{(\lambda)}$ as $\tilde\nu$ commutes with $\sR(\Zg)$.
\end{proof}

\begin{corollary}\label{cor:reduce}
$\kappa$ is an isomorphism iff $\tilde\kappa_{\mathfrak p}$ is, for all $V$ and all height-one primes $\mathfrak p$ of $\St$.
\end{corollary}
\begin{proof}
$\St$ is faithfully flat over $\Zl$, and apply Lemma~\ref{lem:reflexive} to the image and the kernel. A homomorphism between finitely generated reflexive modules over a Noetherian normal domain that is an isomorphism at all height-one primes is an isomorphism.
\end{proof}

\section{Relative Ginzburg--Kazhdan isomorphism}\label{sec:relGK}
In this section we prove Theorem~\ref{thm:relmain}. The results of this section are also the starting point of Proof II. By Lemma~\ref{lem:relexplicit}, Theorem~\ref{thm:relmain} amounts to: $\nu'_\eta:E_T^{(\eta)}\to\tE_L^{(\eta)}$ is an isomorphism for all $\eta$. We deform Corollary~\ref{cor:clGK}(a), as in \cite[\S7]{ginzburg2022differentialoperatorsgugelfandgraev}. The following deformation Lemma is needed.

\begin{lemma}[{\cite[Lemma 7.4.5]{ginzburg2022differentialoperatorsgugelfandgraev}}]\label{lem:GK}
Let $0\to E'\xrightarrow{a}E\xrightarrow{b}E''$ be a sequence of morphisms of free $\mathbb Z$-graded $\St$-modules of finite rank with $b\circ a=0$. If the induced sequence $0\to E'|_{\hbar=0}\to E|_{\hbar=0}\to E''|_{\hbar=0}$ is exact, then the original sequence is exact.
\end{lemma}

\begin{theorem}[Relative Ginzburg--Kazhdan]\label{thm:relGK}
For every $\eta$ the sequence
\begin{equation}\label{eq:relseq}
0\longrightarrow E_T^{(\eta)}\xrightarrow{\ \nu'_\eta\ }\tE_L\xrightarrow{\ \theta_\eta\ }\bigoplus_{i=1}^n\tE_L(\deg z_i-2)\qquad(Z=\Zl)
\end{equation}
is exact, i.e.\ $\nu'_\eta:E_T^{(\eta)}\xrightarrow{\sim}\tE_L^{(\eta)}$.
\end{theorem}
\begin{proof}
All three terms are free (Theorem~\ref{thm:ET}, \ref{I1}), $\theta_\eta\nu'_\eta=0$ (Lemma~\ref{lem:nuprime}(b)), and $E_T^{(\eta)}$ is a summand of $E_T(V)$. Modulo $\hbar$, the sequence becomes: $0\to\bE_T^{(\eta)}\to\bE_L\to\bigoplus_i\bE_L$, which is exact by Corollary~\ref{cor:clGK}(a). Apply Lemma~\ref{lem:GK}.
\end{proof}

\begin{corollary}\label{cor:costalk}
For every $\eta$, with $(E,Z)=(\tE_L,\Zl)$, $(\tE_G,\Zg)$: 
\begin{enumerate}[label=(\alph*)]
\item  $E^{(\eta)}$ is free of finite rank, non-zero for finitely many $\eta$.
\item $\bE^{(\eta)}=E^{(\eta)}/\hbar E^{(\eta)}$.
\end{enumerate}
\end{corollary}
\begin{proof}
For $\tE_L$: $\tE_L^{(\eta)}\cong E_T^{(\eta)}$ is free and reduces to $\bE_T^{(\eta)}\cong\bE_L^{(\eta)}$. For $\tE_G$: the case $L=G$, i.e.\ \cite[Thm.~7.4.1]{ginzburg2022differentialoperatorsgugelfandgraev}.
\end{proof}

\begin{proof}[Proof of Theorem~\ref{thm:relmain}]
$\Phi^T_\hbar$ is a $G$-equivariant graded algebra map (Lemma~\ref{lem:kappaT}), with $\Phi^T_\hbar(i(x))=1\otimes i(x)$, $\Phi^T_\hbar(\mu_T(s))=s\otimes1$ (Proposition~\ref{prop:PhiT-strong}). It is bijective, by Lemma~\ref{lem:relexplicit} and Theorem~\ref{thm:relGK}. Specialization at $\hbar=1$ is exact on graded $\C[\hbar]$-modules.
\end{proof}

\begin{remark}\label{rem:relGKcases}
For $L=G$: $\Uo=\bar U$, $\mathbf M(\psio)=\cW$ (up to $w_0$), $\tE_L=\tE_G$, and $\nu'$ is the Miura map of \cite[\S6]{ginzburg2022differentialoperatorsgugelfandgraev}. Theorems~\ref{thm:relGK}, \ref{thm:relmain} become \cite[(7.4.4), Thm.~1.2.2]{ginzburg2022differentialoperatorsgugelfandgraev}. For $L=T$, $\nu'=\mathrm{id}$ and Theorem~\ref{thm:relmain} is Remark~\ref{rem:deltaT}.
\end{remark}

\section{Proof I}\label{sec:proofI}
By Corollary~\ref{cor:reduce} and Theorem~\ref{thm:deltaiso}, it suffices to show that $\tilde\kappa_{\mathfrak p}$ is an isomorphism for every height-one prime $\mathfrak p$: off the $\alpha$-walls (\S\ref{sec:A}) and at the $\alpha$-walls (\S\ref{sec:B}). This uses \ref{I1}, \ref{I2} and \S\S\ref{sec:notation}--\ref{sec:generic-sat} (with Lemma~\ref{lem:generic} in the form of \S\ref{sec:genericI}); not \S\ref{sec:relGK}.

\subsection{Triangularity of the Miura map}\label{sec:tri}
$\mathrm{Lie} (Z(L))=\zfr$ acts on $V\otimes \mathbf M(\psi_L)$ on the left and, through $\zfr\subset\Zl$, by $\sR$. For a weight of $Z(L)$, $\omega\in X^*(Z(L))\subset\zfr^*$, let $V\otimes \mathbf M(\psi_L)[\omega]$ be the subspace on which $z-\sR(z)=\hbar\omega(z)$, $\forall\,z\in\zfr$. Then $V\otimes \mathbf M(\psi_L)=\bigoplus_\omega V\otimes \mathbf M(\psi_L)[\omega]$, $E_L(V)=\bigoplus_\omega E_L(V)[\omega]$, $V=\bigoplus_\omega V[\omega]$. We order the $\omega$'s by:  $\omega'\ge\omega$, if $\omega'-\omega\in\sum_\alpha\mathbb Z_{\ge0}\,\alpha|_\zfr$.

\begin{lemma}\label{lem:tri}
Under $\Nn(V)\cong\bigoplus_\omega \Wh_L(V[\omega])$,
\[
\nu_V\big(E_L(V)[\omega]\big)\subset\bigoplus_{\omega'\ge\omega}\Wh_L(V[\omega']),
\]
with component in $\Wh_L(V[\omega])$ equal to $\nu_{0}:=\Wh(c_0)$, $c_0:(V\otimes \mathbf M(\psi_L))^{\ufr_P}\to\ub_P\backslash V\otimes \mathbf M(\psi_L)\cong V|_L\otimes\cW_L$ the map to the untwisted coinvariants.
\end{lemma}
\begin{proof}
We can write an element of $V\otimes \mathbf M(\psi_L)[\omega]$ as: $\sum_\gamma y_{-\gamma}\otimes x_{\omega+\gamma}$, with $y_{-\gamma}\in U_\hbar(\ub_P)_{-\gamma}$, and $x_{\omega'}\in V[\omega']\otimes\cW_L$. Its twisted coinvariant class:  $=\sum_\gamma\psi(y_{-\gamma})x_{\omega+\gamma}$; the untwisted one is simply $x_\omega$.
\end{proof}

\subsection{Off the $\alpha$-walls}\label{sec:A}
For $\mu\in\tfr^*$, let $\cW_L(\mu):=\cW_L\otimes_{\Zl,\hc_L}\C_\mu$, and $M(\psi_L,\mu):=U(\g)\otimes_{U(\pfr)}\cW_L(\mu)$, at $\hbar=1$ \cite[\S4]{macerato2026equivariantlevirestriction}. Again, $\tfr^*_\alpha \subset \tfr^*$ denotes the complement of the hyperplanes: $\check\alpha+n=0,\,n\in \mathbb Z$.

\begin{lemma}\label{lem:A2}
Let $Y$ be a $\g$-module with a finite filtration whose subquotients are modules $M(\psi_L,\mu)$, $\mu\in\tfr^*_\alpha$. Then $Y^{\ufr_P}\to\ub_P\backslash Y$ is an isomorphism. In our case, this applies to $Y$'s of the form: $Y=V\otimes M(\psi_L,\zeta)$, for $\zeta\in\tfr^*_\alpha$.
\end{lemma}
\begin{proof}
For $Y=M(\psi_L,\mu)$: it has no proper submodules of the form $M(\psi_L,\mu')$ \cite[Cor.~4.2]{macerato2026equivariantlevirestriction}. A $\ufr_P$-invariant vector $v\neq0$, $v \in \ub_P\cdot Y$, would generate a non-zero $\psi_L$-vector\footnote{the $U(\g)$ submodule generated by $v$ would contain a non-zero $\psi_L$-vector for $\ufr_L$}, of strictly lower $\zfr$-weight, contradicting \cite[Lemma 2.8]{macerato2026equivariantlevirestriction}. Thus, $Y^{\ufr_P}=\cW_L(\mu)=\ub_P\backslash Y$. 

In general, induct on the composition length: let $0 \to K \to Y \to Q \to 0$ with submodule $K \subset Y$ of smaller length. Note that subquotients of $V\otimes M(\psi_L,\zeta)$ are of the same form \cite[Remark 2.10]{macerato2026equivariantlevirestriction}: as $\zeta+\nu\in\tfr^*_\alpha$ for $\nu\in\Lambda$. So both $Z, Q$ are $\g$-modules of the form considered in this Lemma. $M(\psi_L,\mu)$ is free over $U(\ub_P)$, so $\mathrm H_1(\ub_P,-)$ vanishes on all such $Y$; therefore, taking $\bar\ufr_P$- coinvariants are exact. By \cite[Prop.~4.6]{macerato2026equivariantlevirestriction}, $M(\psi_L,\mu)\cong\Oc(U_P)\otimes\cW_L(\mu)$ as a $U_P$-module, so $\mathrm H^1(\ufr_P,-)$ vanishes; therefore, taking $\ufr_P$-invariants are exact. Apply the five lemma:
\[
\begin{tikzcd}
0 \arrow[r, ""] \arrow[d, "\simeq"'] & K^{\ufr_P} \arrow[r, ""] \arrow[d, "\simeq"'] & Y^{\ufr_P} \arrow[r, ""] \arrow[d, "f"'] & Q^{\ufr_P} \arrow[r, ""] \arrow[d, "\simeq"'] & 0 \arrow[d, "\simeq"] \\
0 \arrow[r, ""']                  & \bar\ufr_P \backslash K  \arrow[r, ""']                  & \bar\ufr_P \backslash Y \arrow[r, ""']                  &  \bar\ufr_P \backslash Q \arrow[r, ""']                  & 0
\end{tikzcd}
\]
we see $f$ is an isomorphism.
\end{proof}

\begin{proposition}\label{prop:A}
$\nu_V:E_L(V)_\alpha\to \Nn(V)_\alpha$ is an isomorphism. Hence, $\tilde\nu_\alpha: \tE_{L,\alpha}\to\tE_{G,\alpha}$ is an isomorphism, commuting with $\sR(\Zg)$. $\tilde\kappa_{\mathfrak p}$ is an isomorphism for every height-one $\mathfrak p$ that is not an $\alpha$-wall \footnote{including $\mathfrak p=(\hbar)$ and the $\beta$-walls}.
\end{proposition}
\begin{proof}
By \cite[Prop.~4.8]{macerato2026equivariantlevirestriction}, we have a homomorphism $\pr_V:E_L(V)_\alpha\to \Wh_L(V|_L)_\alpha$. It is induced by $\mathrm{id}_V\otimes\pr$, where $\pr:\mathbf M(\psi_L)\to\cW_L$ is the projection along $\ub_PU_\hbar(\ub_P)\otimes\cW_L$. Off the $\alpha$-walls, $\pr_V$ is an isomorphism. It also preserves the grading by the $\zfr$-weight $\omega$ of \S\ref{sec:tri}. 

Denote $T:=\nu_V\circ\pr_V^{-1}$. $T \in  \mathrm{End}_{\Zl_\alpha} (\Wh_L(V|_L)_\alpha)$, is an endomorphism of the free $\Zl_\alpha$-module $\Wh_L(V|_L)_\alpha=\bigoplus_\omega \Wh_L(V[\omega]|_L)_\alpha$. By Lemma~\ref{lem:tri}, $T$ is upper triangular, with the diagonal part $T_0=\nu_0\circ\pr_V^{-1}$, thus, $\det T=\det T_0$.  We are able to describe the behavior of $T_0$ at primes that are not $\alpha$-walls:

(1) \emph{$T_0\equiv\mathrm{id}$ modulo $\hbar$.} For $\xi=\sum_iv_i\otimes y_iw_i\in V\otimes \mathbf M(\psi_L)$, with $y_i\in U_\hbar(\ub_P)$. Recall that $\nu_0 = \Wh (c_0)$, and $c_0$  is the composition:
\[
(V \otimes \mathbf M(\psi_L))^{\ufr_P} \to \bar\ufr_P \backslash V\otimes \mathbf M(\psi_L) \xrightarrow{\sim} V|_L \otimes \cW_L
\]
with the expression:
$c_0(\xi)=\sum_iS(y_i)v_i\otimes w_i$. By the definition of  $\pr_V$, $(\mathrm{id}\otimes\pr)(\xi)=\sum_i\epsilon(y_i)v_i\otimes w_i$. Since $U_\hbar(\g)$ acts on $V$ through $\hbar$ times the action of $\g$, we see that $c_0(\xi)$ and $(\mathrm{id} \otimes \pr)(\xi)$ agree modulo $\hbar$. Since $V|_L\otimes\cW_L$ is $\hbar$-torsion free, we deduce that: $\nu_0-\pr_V=\hbar\cdot \Theta$, for a homomorphism $\Theta$. Therefore, $T_0=\mathrm{id}+\hbar\cdot \Theta\circ\pr_V^{-1}$.

(2) \emph{$T_0$ is invertible at every point $(y,a)\in\afr^*_\alpha$ with $a\neq0$.} Specialization at such a point commutes with taking $\ufr_P$-invariants, see \cite[Cor.~4.7]{macerato2026equivariantlevirestriction}. Specialization also commutes with $\Wh$. Note that the specialization of $c_0$ is exactly the isomorphism of Lemma~\ref{lem:A2} for $\zeta=y/a$.

Therefore, $\det T_0$ is a function on $\afr^*_\alpha$, after base change to $\St$; before base change, it is a function on $\Spec\Zl_\alpha$. By (1) and (2) above, $\det T_0$ doesn't have zeros, thus a unit; because $\det T = \det T_0$, we deduce that $T$ is an isomorphism. By definition $\nu_V = T \circ \pr_V$, we see $\nu_V$ itself is an isomorphism.

For the last claim, let $\mathfrak p$ not be an $\alpha$-wall. Then $(\mathrm{id}\otimes\tilde\nu)_{\mathfrak p}:\mathcal{Y}_{L,\mathfrak p}\to\mathcal{Y}_{G,\mathfrak p}$ is an isomorphism, commuting with $\sC$ and $\sR(\Zg)$. So it maps the $\Zg$-equalizer of $\mathcal{Y}_{L,\mathfrak p}$, which is $(\widetilde D_V)_{\mathfrak p}$ by Lemma~\ref{lem:sat}(a), onto $(\widetilde{\cB}_V)_{\mathfrak p}$.
\end{proof}

\subsection{At the $\alpha$-walls}\label{sec:B}
Now we describe the case at the $\alpha$-walls.
\begin{proposition}\label{prop:B}
For an $\alpha$-wall $\mathfrak p=(\check\alpha+n\hbar)$, $\tilde\nu^{(\lambda)}:\tE^{(\lambda)}_{L,\mathfrak p}\to\tE^{(\lambda)}_{G,\mathfrak p}$ is an isomorphism for all $\lambda$, hence so is $\tilde\kappa_{\mathfrak p}$.
\end{proposition}
\begin{proof}
Let $\mathfrak q:=(\check\alpha,\hbar)\supset\mathfrak p$, a prime of height two containing no $\beta$-wall, simply because $\check\beta\notin\C\check\alpha$ for $\beta\in\Phi_L$. Note also that $\bar{\mathfrak q}=(\check\alpha)\subset\bS$. It suffices to prove the claim over the regular local ring $(\St)_{\mathfrak q}$ of dimension two.

\emph{Freeness:} $\tE^{(\lambda)}_{L,\mathfrak q}$ and $\tE^{(\lambda)}_{G,\mathfrak q}$ are reflexive, by Lemma~\ref{lem:generic}(b). Therefore, over the two-dimensional regular local ring $(\St)_{\mathfrak q}$, they are free, of rank $\dim V_\lambda$.

\emph{Reduction:} by Lemma~\ref{lem:diag}, $\tE_{L,\mathfrak q}=\bigoplus_\lambda\tE^{(\lambda)}_{L,\mathfrak q}$. After modulo $\hbar$, we have $\bE_{L,\bar{\mathfrak q}}=\bigoplus_\lambda\tE^{(\lambda)}_{L,\mathfrak q}/\hbar$, with $\tE^{(\lambda)}_{L,\mathfrak q}/\hbar\subset\bE^{(\lambda)}_{L,\bar{\mathfrak q}}$. Since the sum $\sum_\lambda\bE^{(\lambda)}_{L,\bar{\mathfrak q}}$ is direct, equality must hold: $\tE^{(\lambda)}_{L,\mathfrak q}/\hbar=\bE^{(\lambda)}_{L,\bar{\mathfrak q}}$. For $\tE_G$, we have: $\tE^{(\lambda)}_{G,\mathfrak q}/\hbar\subset\bE^{(\lambda)}_{G,\bar{\mathfrak q}}$.

\emph{Conclusion:} The reduction of $\tilde\nu^{(\lambda)}_{\mathfrak q}$ modulo $\hbar$ is a map:
\[
\tilde\nu^{(\lambda)}_{\mathfrak q}\,\, \mathrm{mod} \,\, \hbar :  \,\bE^{(\lambda)}_{L,\bar{\mathfrak q}}\xrightarrow{ }\tE^{(\lambda)}_{G,\mathfrak q}/\hbar\hookrightarrow \bE^{(\lambda)}_{G,\bar{\mathfrak q}}
\]
Its composition with the inclusion, as above, is exactly the isomorphism $\bar\nu$ in the Corollary~\ref{cor:classical}. So it is bijective. By Nakayama's lemma, $\tilde\nu^{(\lambda)}_{\mathfrak q}$, a map between free modules of the same rank, over a local ring $(\St)_{\mathfrak q}$, with $\hbar$ in the maximal ideal $\mathfrak q = (\check{\alpha},\hbar)$, is an isomorphism. The last claim is Lemma~\ref{lem:sat}(c), because $\mathfrak p$ is not a $\beta$-wall.
\end{proof}

\begin{theorem}\label{thm:kappaI}
$\kappa:\cD^\natural\to \cB$ is an isomorphism of graded $G$-equivariant algebras.
\end{theorem}
\begin{proof}
By Corollary~\ref{cor:reduce} it suffices to check height-one primes. Those that are not $\alpha$-walls are covered by Proposition~\ref{prop:A}, the $\alpha$-walls by Proposition~\ref{prop:B}.
\end{proof}

\begin{proof}[First proof of Theorem~\ref{thm:main}]
$\Phi_\hbar=\kappa\circ\delta$ is an isomorphism (Theorems~\ref{thm:deltaiso}, \ref{thm:kappaI}) satisfying \eqref{eq:main-strong} (Proposition~\ref{prop:Phi-strong}). Both sides are flat over $\C[\hbar]$, which gives the statement at $\hbar=1$.
\end{proof}

\begin{remark}
For $L=T$, there is no $\beta$-walls, so $\widetilde D_V=\bigoplus_\lambda[t^\lambda]\otimes\tE_L^{(\lambda)}$; Propositions~\ref{prop:A}, \ref{prop:B} re-derive \cite{ginzburg2022differentialoperatorsgugelfandgraev} from its classical counterpart.
\end{remark}

\section{Proof II: the Iwahori filtration}\label{sec:proofII}

\subsection{Inputs}\label{sec:proofII-inputs}
We follow \cite[\S\S6--7]{ginzburg2022differentialoperatorsgugelfandgraev}, replacing the weight decomposition of $D_\hbar(T)$ by the Iwahori filtration of $\HH_L$. Besides \S\S\ref{sec:notation}--\ref{sec:generic-sat} (Lemma~\ref{lem:generic} in the form of \S\ref{sec:genericRel}) we use:
\begin{enumerate}[label=(P\arabic*)]
\item\label{P1} Theorem~\ref{thm:relGK} and Corollary~\ref{cor:costalk};
\item\label{P2} the deformation lemma (Lemma~\ref{lem:GK});
\item\label{P3} the geometric description of $\W$ and $\tE_G$ (Theorem~\ref{thm:Wgeo}): through the Iwahori filtration of $\HH_L$ (Proposition~\ref{prop:HL}), and $\tE_G=\mathrm H_A(\Gr_{\check G},\IC_V)$ only in \S\ref{sec:rankone};
\item\label{P4} Broer's theorem $\mathrm H^{>0}(T^*(G/B),\Oc(\eta))=0$ for dominant $\eta$ \cite{Broer1997}.
\end{enumerate}
It uses neither \ref{I2} nor the geometric statements of \S\ref{sec:geometry}, and Lemma~\ref{lem:generic} is used in the form of \S\ref{sec:genericRel}. Throughout, $V\in\Rep(G)$ is fixed, and $(E,Z)$ is $(\tE_L,\Zl)$ or $(\tE_G,\Zg)$, with the notation of \S\ref{sec:twisted}. 

\subsection{Leading coefficients and property $(\mathrm T)$}\label{sec:iwahori}
Let $\mathcal Y:=\HH_L\otimes_{\St}E$, filtered by $\mathcal Y_{\le\eta}:=F_{\le\eta}\HH_L\otimes_{\St}E$, as in Proposition~\ref{prop:HL}(a). Denote $\mathcal{Y}_{<\eta}$ the previous step, such that $\mathcal{Y}_{\leq \eta}/\mathcal{Y}_{<\eta} = \gr_\eta \mathcal{Y}$ is the $\eta$-th graded piece.

\subsubsection*{The leading coefficients}
\begin{lemma}\label{lem:leading}
The graded pieces are: 
$\gr_\eta\mathcal Y=x_\eta\otimes E$. For the induced filtration on the equalizer, we have a natural inclusion:
\[
\gr_\eta\big((\HH_L\otimes_{\St}E)^Z\big)\hookrightarrow x_\eta\otimes E^{(\eta)}
\]
\end{lemma}
\begin{proof}
The filtration and the decomposition into components are stable under $\sC(z)$ and $\sR(z)$. If an element: $b=x_\eta\otimes e+\sum_{\eta'<\eta}x_{\eta'}\otimes e'$ lies in the equalizer, then by Proposition~\ref{prop:HL}(a), its image in $\gr_\eta$ satisfies $x_\eta\otimes(\tau_\eta(\hc_Z z)e-\sR(z)e)=0$. In other words, $\tau_\eta(\hc_Z z)e=\sR(z)e$, so $e\in E^{(\eta)}$.
\end{proof}

As $\tilde\nu$ commutes with $\sR(\Zg)$,
\begin{equation}\label{eq:nu}
\tilde\nu\big(\tE_L^{(\eta)}\big)\subset\tE_G^{(\eta)},\qquad\gr_\eta\tilde\kappa=\mathrm{id}_{x_\eta}\otimes\tilde\nu^{(\eta)},\qquad \tilde\nu^{(\eta)}:=\tilde\nu|_{\tE_L^{(\eta)}} .
\end{equation}

\subsubsection*{The Koszul complex}
Since $\sC(z)$ and $\sR(z)$ both reduce to $\hc_Z(z)$, modulo $\hbar$, and $\mathcal{Y}$ is $\hbar$-torsion free, the operators $D_i:=\hbar^{-1}(\sC(z_i)\otimes1-1\otimes\sR(z_i))$ on $\mathcal{Y}$ are well defined, commute, are $\St$-linear and preserve the Iwahori filtration. For an $\St$-module $\mathcal Q$ with commuting operators $D_i$, we write $\mathrm H^j(\mathbb K^\bullet(\mathcal Q))$, or simply $\mathrm{H}^j(\mathcal Q)$, for the cohomology of the Koszul complex:
\[
\mathbb K^\bullet(\mathcal Q): \mathcal Q\xrightarrow{d_0}\mathcal Q\otimes\C^n\xrightarrow{d_1}\mathcal Q\otimes\Lambda^2\C^n\xrightarrow{d_2}\cdots
\]
This is nothing but the $\hbar$-renormalized Hochschild cohomology: $\mathrm H^j(\mathbb K^\bullet(\mathcal Q))=\mathrm{Ext}^j_{Z\otimes Z^{\op}}(Z,\mathcal Q)$.

Thus $\mathrm H^0(\mathcal{Y})=(\HH_L\otimes_{\St}E)^Z$, which is $\widetilde D_V$ for $(\tE_L,\Zl)$ and $\widetilde{\cB}_V$ for $(\tE_G,\Zg)$. On $\gr_\eta\mathcal{Y}=x_\eta\otimes E$, the $D_i$'s act through $\theta_{\eta,z_i} =\hbar^{-1}\big(\sR(z_i)-\tau_\eta(\hc_Z z_i)\big)$, so:
\[
\mathrm H^0(\gr_\eta\mathcal{Y})=x_\eta\otimes E^{(\eta)},\qquad \mathrm H^1(\gr_\eta\mathcal{Y})=\mathrm H^1(\theta_\eta;E).
\]
The same notation is used for $\bar{\mathcal{Y}}=\bar\HH_L\otimes_{\bS}\bE$ with the operators $\bar D_i$.

\subsubsection*{The property $(\mathrm T)$}
An $\St$-module has \emph{property $(\mathrm T)$} if no non-zero element is killed by an ideal of height $\ge2$;  i.e.\ it has no sections supported in codimension $\ge2$. $(\mathrm T)$ passes to submodules and extensions.

\begin{lemma}\label{lem:T}
If $E$ is free of finite rank and $E/E^{(\eta)}$ is reflexive, then $\mathrm H^1(\theta_\eta;E)$ has $(\mathrm T)$.
\end{lemma}
\begin{proof}
Let $d^0:E\to E^{\oplus n}$, $d^1$ be the Koszul differentials. Then $I:=\mathrm{Im}\,d^0\cong E/E^{(\eta)}$ is reflexive. Let $t\in\ker d^1$, $\mathfrak a \subset \St$ is an ideal with $\mathrm{ht}\,\mathfrak a\ge2$, such that $\mathfrak a\,t\subset I$. Then $t\in I_\pfr$, for all height-one $\pfr$, so $t\in I$ (Lemma~\ref{lem:reflexive}).
\end{proof}

\begin{remark}
Conversely, $(\mathrm T)$ for $\mathrm H^1(\theta_\eta;E)$ forces $E/E^{(\eta)}$ reflexive. Combining this with Corollary~\ref{cor:costalk}, that  $\bE/\bE^{(\eta)}$ is free, we see $E/E^{(\eta)}$ is indeed free. This is why \S\ref{sec:propT} proves freeness the freeness of $\tE_L/\tE_L^{(\eta)}$ directly.
\end{remark}

We shall use the following standard criterion for freeness of a quotient. Let $\mathfrak m_0:=(\hbar)+\tfr\St$ be the graded maximal ideal of $\St$ and $k(0):=\St/\mathfrak m_0$.

\begin{lemma}\label{lem:split}
Let $a:M\to F$ be a graded homomorphism of free graded $\St$-modules of finite rank. Then $a$ is a split injection (equivalently, $a$ is injective with $F/a(M)$ free) if and only if $a\otimes k(0):M\otimes k(0)\to F\otimes k(0)$ is injective.
\end{lemma}
\begin{proof}
If $a\otimes k(0)$ is injective, the images of a homogeneous basis of $M$ are linearly independent in $F\otimes k(0)$; extend them to a basis of $F\otimes k(0)$ and lift. By graded Nakayama's Lemma, the lifts form a basis of $F$, which contains $a(\text{basis of }M)$; so $a$ is split. The converse is clear.
\end{proof}

\subsection{The Miura map on twisted equalizers}\label{sec:nueta}
\begin{corollary}\label{cor:nubeta}
The Miura map
$\tilde\nu:\tE_L\to\tE_G$ is injective, and $\tilde\nu_\pfr$ is an isomorphism for $\pfr=(\hbar)$ and for every $\beta$-wall $\pfr=(\check\beta+n\hbar)$, where $\beta\in\Phi_L$. Thus, for such $\pfr$, $\mathrm{id}\otimes\tilde\nu_\pfr:\mathcal Y_{L,\pfr}\xrightarrow{\sim}\mathcal Y_{G,\pfr}$ is an isomorphism which preserves the Iwahori filtration, and commutes with $\sC$ and $\sR(\Zg)$. It maps $(\widetilde D_V)_\pfr$ onto $(\widetilde{\cB}_V)_\pfr$, and maps $\tE^{(\eta)}_{L,\pfr}$ onto $\tE^{(\eta)}_{G,\pfr}$.
\end{corollary}
\begin{proof}
By Corollary~\ref{cor:clGK}(c), $\det\bar\nu\in\bS$ is a unit on $\tfr^*_\alpha$, so $\det\bar\nu=c\prod_{\alpha\in\Phi\smallsetminus\Phi_L}\check\alpha^{m_\alpha}$ with $c\in\C^\times$. The homogeneous element $\det\tilde\nu\in\St$ reduces to $\det\bar\nu$ modulo $\hbar$. If $\check\beta+n\hbar$ divided $\det\tilde\nu$, then $\check\beta$ would divide $\det\bar\nu$, which is impossible since $\check\beta\notin\C\check\alpha$ for $\beta\in\Phi_L$, $\alpha\notin\Phi_L$. So $\det\tilde\nu$ is a unit at $(\hbar)$ and at the $\beta$-walls, and $\tilde\nu$ is injective. The last assertions follow from Lemma~\ref{lem:sat}(a) (the $\Zg$-equalizer in $\mathcal{Y}_L$ is $\widetilde D_V$) and \eqref{eq:nu}.
\end{proof}

\begin{theorem}\label{thm:seq}
For every $\eta$, $0\to\tE_L^{(\eta)}\xrightarrow{\tilde\nu}\tE_G\xrightarrow{\theta_\eta}\bigoplus_{i}\tE_G(\deg z_i-2)$ is exact, i.e.\ $\tilde\nu^{(\eta)}:\tE_L^{(\eta)}\xrightarrow{\sim}\tE_G^{(\eta)}$.
\label{eq:seq}
\end{theorem}
\begin{proof}
The terms are free (Corollary~\ref{cor:costalk}(a), Theorem~\ref{thm:W}(b)), $\theta_\eta\tilde\nu=0$ on $\tE_L^{(\eta)}$ by \eqref{eq:nu}, and modulo $\hbar$ the sequence is that of Corollary~\ref{cor:clGK}(b) (Corollary~\ref{cor:costalk}(b)). Apply Lemma~\ref{lem:GK}.
\end{proof}

\subsection{Freeness of $\tE_L/\tE_L^{(\eta)}$}\label{sec:propT}
By Lemma~\ref{lem:split} and Corollary~\ref{cor:costalk}(b), $E^{(\eta)}$ is a direct summand of $E$, or equivalently, $E/E^{(\eta)}$ is free, if and only if
\begin{equation}\label{eq:ast}
\bE^{(\eta)}\otimes_{\bS}\C_0\longrightarrow\bE\otimes_{\bS}\C_0,\qquad \C_0:=\bS/\tfr\bS=k(0),
\end{equation}
is injective, because $E^{(\eta)}\otimes_{\St}k(0)=(E^{(\eta)}/\hbar)\otimes_{\bS}\C_0=\bE^{(\eta)}\otimes_{\bS}\C_0$.

\subsubsection*{Broer's vanishing}
Here is the place for us to invoke Broer's vanishing theorem \cite{Broer1997}. Let $\pi: \tilde{\mathcal{N}} = T^*(G/B) \to \mathcal{N} \subset \g^*$ be the Springer resolution of the nilponent cone. Let $\Oc(\eta)$ be an nef line bundle on $G/B$, for a dominant character $\eta$, and we still denote the pull-back of that to $T^*(G/B)$ by $\Oc(\eta)$. Then, $\mathrm{H}^{>0}(\tilde{\mathcal{N}}, \Oc(\eta)) =0$. It can be seen as follows. Since $\mathcal{N}$ is affine, $\mathrm{H}^i (\tilde{\mathcal{N}}, \Oc(\eta)) = \Gamma (\mathcal{N}, R^i\pi_* \Oc(\eta))$. Note that $\tilde{\mathcal{N}}$ is
a cotangent bundle, $K_{\tilde{\mathcal{N}}} = \Oc_{\tilde{\mathcal{N}}}$. Moreover, $\Oc(\eta)$ is $\pi$-nef, $\mathcal{N}$ has rational singularity \footnote{to see this, first because $\omega_{\tilde{\mathcal{N}}} = \Oc_{\tilde{\mathcal{N}}}$, and $R^{>0} \pi_* \omega_{\tilde{\mathcal{N}}} = R^{>0} \pi_*\Oc_{\tilde{\mathcal{N}}} =0$ due to the fact $\pi$ is generically finite, rationality reduces to showing $\pi_* \Oc_{\tilde{\mathcal{N}}} = \Oc_{\mathcal{N}}$, and that is equivalent to the normality of $\mathcal{N}$. Let $(f_1, \cdots, f_r)$ be the invariant polynomials generating $S(\g)^G$, since $\mathcal{N}$ is the zero fiber of $\g^* \to \g^*/\!\!/G = \cc_G $, has dimension $\dim \g^* -r$, cutting out by exactly $r$ equations. Thus, $f_1 = \cdots =f_r=0$ cut out $\mathcal{N} $ is Cohen-Macaulay, giving $\mathrm{(S2)}$. Finally, the Kostant slice intersects $\mathcal{N}$ transversally at $e \in \mathcal{N}^{\mathrm{reg}}$, which implies $df_1, \cdots, df_r$ are linearly independent over  $\mathcal{N}^{\mathrm{reg}}$; since the complement of $\mathcal{N}^{\mathrm{reg}} \subset \mathcal{N}$ has codimension 2, this gives $\mathrm{(R1)}$. Normality of $\mathcal{N}$ follows}, so $ R^i\pi_{*} \Oc (\eta)=
R^i\pi_{*}(K_{\tilde{\mathcal{N}}} \otimes \Oc(\eta))=0$, for $i>0$, by Kawamata-Viehweg vanishing.

We have the following corollary of Broer's vanishing, which has already appeared in \cite[Proposition 3.2.3]{ginzburg2014differentialoperatorsguaffine}

\begin{lemma}\label{lem:broer}
Let $\tilde\g=G\times_B\bfr\to\tfr^*$ be the Grothendieck--Springer resolution (\S\ref{sec:cltorsor}) \footnote{ the line bundle $\Oc(\eta)$ on $\tilde\g$ is pulled back from $G/B$. An alternative description of $\Gamma(\tilde\g, \Oc(\eta))$ is via the function ring of $T^*(G/U)$.
Note that $T^*(G/U)=G\times_U\bfr\to\tilde\g$ is a $T$-torsor, so the $\eta$-component of the function ring of $T^*(G/U)$ singles out line bundle $\Oc(\eta)$ on $\tilde\g$. Therefore $\Oc(T^*(G/U))^{(\eta)}=\Gamma(\tilde\g,\Oc(\eta))$}, and let $\tilde{\mathcal N}=G\times_B\ufr$ be its fiber over $0$. Then for dominant $\eta$, we have:
\[
\mathrm H^{>0}(\tilde\g,\Oc(\eta))=0\qquad\text{and}\qquad \Gamma(\tilde\g,\Oc(\eta))\otimes_{\bS}\C_0\xrightarrow{\ \sim\ }\Gamma(\tilde{\mathcal N},\Oc(\eta)).
\]
\end{lemma}
\begin{proof}
The proof in \cite{ginzburg2014differentialoperatorsguaffine} goes as follows. Denote by the same letter $q: \tilde\g \to G/B$, $ \tilde{\mathcal{N}} \to G/B$, the projections. Consider the inclusion of vector bundles over $G/B$, $\tilde{\mathcal{N}} \hookrightarrow \tilde\g$, with the quotient trivial bundle $G/B\times \tfr^*$. It provides a $\mathbb Z_{\geq 0}$-filtration on $q_*\Oc_{\tilde\g}$, as a sheaf of $\bS \otimes \Oc_{G/B}$-module,  with associated graded $q_* \Oc_{\tilde{\mathcal{N}}} \otimes \bS$. Applying Broer's theorem, $\mathrm{H}^{>0}(\tilde\g, \Oc(\eta)) =0$, and $\Gamma(\tilde\g, \Oc(\eta))$ has a filtration with associated graded equals $\Gamma(\tilde{\mathcal{N}}, \Oc(\eta))\otimes \bS$. The claims follow.
\end{proof}

\begin{proof}[Alternative]
We can also cut out the fiber of $\tilde\g \to \tfr^*$ over $0 \in \tfr^*$ in a more explicit way.
Let $y_1,\dots,y_r$ be coordinates on $\tfr^*$, and for $k=0,1,\cdots, r$, we denote $\tilde\g_k\subset\tilde\g$ the fiber over $\{y_1=\dots=y_k=0\} \subset \tfr^*$. So $\tilde\g_0=\tilde\g$, and $\tilde\g_r=\tilde{\mathcal N}$. Since $\tilde\g\to\tfr^*$ is smooth, each $\tilde\g_k$ is smooth, and $y_k$ is a non-zero-divisor on $\tilde\g_{k-1}$. This gives us an exact sequence:
\[
0\to\Oc(\eta)|_{\tilde\g_{k-1}}\xrightarrow{y_k}\Oc(\eta)|_{\tilde\g_{k-1}}\to\Oc(\eta)|_{\tilde\g_k}\to0
\]
All cohomology groups are finitely generated graded modules over $\Oc(\g^*)$, and the gradings are bounded below. This is because $\tilde\g_k\to\g^*$ is proper and $\Gm$-equivariant, where the $\Gm$-action comes from scaling the fiber direction of $\tilde\g$, and the grading is induced by that. 

By descending induction on $k$, starting from Broer's theorem for $k=r$. If $\mathrm H^{>0}(\tilde\g_k)=0$, the long exact sequence gives: $\mathrm H^i(\tilde\g_{k-1})=y_k\mathrm H^i(\tilde\g_{k-1})$, for $i>0$. Thus, by graded Nakayama's Lemma, $\mathrm H^i(\tilde\g_{k-1})=0$; for $i=0$, we get an isomorphism: $\mathrm H^0(\tilde\g_{k-1})/y_k\xrightarrow{\sim}\mathrm H^0(\tilde\g_k)$. Composing these isomorphisms for $k=1,\dots,r$, we see:
\[
\Gamma(\tilde\g, \Oc(\eta))\otimes_{\bS} \C_0 =
\Gamma(\tilde\g, \Oc(\eta))/(y_1, \cdots, y_r) \xrightarrow{\sim} \Gamma(\tilde{\mathcal{N}}, \Oc(\eta))
\]\end{proof}

For non-dominant characters, we use Weyl reflection to cover them. The desired $\St$-semilinear $W$ action on $\tE_G$ is given by the following simple Lemma.

\begin{lemma}[Weyl reflection]\label{lem:Weyl}
The Weyl group $W$ acts on $\tE_G=\St\otimes_{\Zg,\sL}E_G(V)$, by $\St$-semilinear \footnote{it means for $w \in W$ becoming an $\Zg$-linear automorphism of the module $E$, $w \mapsto\varphi_w$, satisfy $\varphi_w (s\cdot e) = w(s)\cdot \varphi_w(e)$, for $s\in \St$. This is why $\varphi_w$ maps $E^{(\eta)}$ to $E^{(w\eta)}$} graded automorphisms. It is simply given by $W$ action on $\St$ , which fixes $\hc(\Zg) \subset \St$, in the normalization of Remark~\ref{rem:nor}. The $W$-action commutes with $\sR(\Zg)$, preserves $\mathfrak m_0\tE_G$, and satisfy: $w(\tE_G^{(\eta)})=\tE_G^{(w\eta)}$. The same holds on the classical level.
\end{lemma}
\begin{proof}
(a) First note that $w\tau_\eta w^{-1} = \tau_{w\eta}$, so $w \tau_\eta = \tau_{w\eta} w$; also note that for $z \in \Zg$, $\hc(z)$ is $W$-invariant. Take $e \in \tE_G^{(\eta)}$, we have:
\[
\sR(z)(we)=w(\sR(z)e)=w(\tau_\eta(\hc z)e)=\tau_{w\eta}(w\,\hc z)\,we=\tau_{w\eta}(\hc z)\,we
\]
From this we see $we \in \tE_G^{(w\eta)}$, thus $w(\tE_G^{(\eta)}) \subset \tE_G^{(w\eta)}$. Applying $w^{-1}$ to $\tE_G^{(w\eta)}$, gives $w^{-1} (\tE_G^{(w\eta)}) \subset \tE_G^{(\eta)}$. Therefore, both $w, w^{-1}$ are bijective, and we have $w(\tE_G^{(\eta)}) = \tE_G^{(w\eta)}$. 

Modulo $\hbar$, $W$ acts on $\bE_G = \Oc(\TpsiUt)_V=\Oc(G\times\tfr^*)_V$ through its action on $\tfr^*$. Since $w(\tE_G^{(\eta)}) = \tE_G^{(w\eta)}$, we have $w\bE_G^{(\eta)}=\bE_G^{(w\eta)}$ as well. By 
Lemma~\ref{lem:eigen}(c), $\bE_G^{(\eta)}=\Oc(\TpsiUt)^{(\eta\circ\rho_G)}_V$, and $\rho_G$ is $W$-equivariant by Proposition~\ref{prop:torsor}(c), so we have: $w\bE_G^{(\eta)}=\Oc(\TpsiUt)_V^{(w\eta\circ\rho_G)}$.
\end{proof}

\begin{proposition}\label{prop:summand}
For every $\eta$, $\tE_G^{(\eta)}$ is a direct summand of $\tE_G$, and $\tE_L^{(\eta)}$ is a direct summand of $\tE_L$. Thus, $\tE_G/\tE_G^{(\eta)} $, and  $\tE_L/\tE_L^{(\eta)} $ are free modules over $\St$.
\end{proposition}
\begin{proof}
\emph{Step 1: $\tE_G^{(\eta)}$ for $\eta$ dominant}. By \eqref{eq:ast}, we must show that $\bE_G^{(\eta)}\otimes\C_0\to\bE_G\otimes\C_0$ is injective. By Corollary~\ref{cor:clGK}(b), $\bar\nu_{T,\eta}:\bE_T^{(\eta)}\xrightarrow{\sim}\bE_G^{(\eta)}$ is an isomorphism. Moreover, by Proposition~\ref{prop:clNT}, it is the restriction of $\bar\nu_T=(m\circ j)^*:\bE_T\to\bE_G$. So it suffices to show that the composition:
\[
\bar\nu_{T,\eta} \otimes \C_0: 
\bE_T^{(\eta)}\otimes\C_0=\Gamma(\tilde\g,\Oc(\eta))_V\otimes_{\bS}\C_0\longrightarrow\bE_G\otimes\C_0=\Oc(G\times\{0\})_V=\Oc(G)_V
\]
is injective. By Lemma~\ref{lem:broer}, the source equals $\Gamma(\tilde{\mathcal N},\Oc(\eta))_V$. Furthermore, it's easy to see that, $\bar\nu_{T,\eta} \otimes \C_0$ is just the pull-back of sections along: $\iota: G\to\tilde{\mathcal N}$, $g\mapsto(g,e)$. This is exactly the fiber of $m\circ j$ over $0\in\tfr^*$. Note that the image of $\iota$ is the $G$-orbit of $(1,e)$, which is open dense in the irreducible variety $\tilde{\mathcal N}$. This can be seen, by $B\cdot e$ is open dense in $\ufr$, or by $\pi:\tilde{\mathcal{N}} \to \mathcal{N}, (g,e)\mapsto g\cdot e$ is birational, and $G\cdot e = \mathcal{N}^{\mathrm{reg}} \subset \mathcal{N}$ is open dense. A section of a line bundle on $\tilde{\mathcal N}$, vanishing on a dense open subset, equals $0$ itself. Finally, note that $\Oc(\eta)$ pulled back to $G$ is trivial, which gives $\Oc(G)$, so $\bar\nu_{T,\eta} \otimes \C_0$ is injective.

\emph{Step 2: all $\eta$.} Given $\eta$, choose $w\in W$ such that $w\eta$ is dominant. By Step 1 $\tE_G^{(w\eta)}$ is a direct summand of $\tE_G$. By Lemma~\ref{lem:Weyl}, $w^{-1}$ is a semilinear automorphism of $\tE_G$, preserving $\mathfrak m_0\tE_G$, and carrying $\tE_G^{(w\eta)}$ to $\tE_G^{(\eta)}$. It induces a bijection $\tE_G\otimes k(0)\to\tE_G\otimes k(0)$, carrying the image of $\tE_G^{(w\eta)}\otimes k(0)$ onto that of $\tE_G^{(\eta)}\otimes k(0)$. By Lemma~\ref{lem:split}, $\tE_G^{(\eta)}$ is a direct summand of $\tE_G$ as well.

\emph{Step 3: $\tE_L$.} Let $r:\tE_G\to\tE_G^{(\eta)}$ be a retraction of the natural inclusion. By Theorem~\ref{thm:seq}, $\tilde\nu^{(\eta)}:\tE_L^{(\eta)}\to\tE_G^{(\eta)}$ is an isomorphism, so $(\tilde\nu^{(\eta)})^{-1}\circ r\circ\tilde\nu:\tE_L\to\tE_L^{(\eta)}$ is a retraction of the natural inclusion $\tE_L^{(\eta)}\subset\tE_L$. Thus, $\tE_L^{(\eta)}$ is a direct summand of $\tE_L$.
\end{proof}

Combining Proposition~\ref{prop:summand} with Lemma~\ref{lem:T}, we get:

\begin{corollary}\label{cor:T}
$\mathrm H^1(\theta_\eta;E)$ has property $(\mathrm T)$ , for $E=\tE_L,\tE_G$ and all $\eta$.
\end{corollary}

\subsection{Localize to rank one}\label{sec:rankone}
In this subsection, we use Theorem~\ref{thm:Wgeo}: 
\[
\tE_G=\mathrm H_A(\Gr_{\check G},\IC_V), \quad \sR(z)=c_z\cup-,\quad \HH_L=\mathrm H^A_{BM}(\Gr_{\check L})
\]
This is the only place where the geometry of $\Gr_{\check G}$ is used. The walls $\check\gamma+n\hbar$, $\gamma\in\Phi$, are the characters of $A$ on the tangent spaces of $A$-stable curves in $\Gr_{\check G}$. Similarly, those with $\gamma\in\Phi_L$ are the ones for $\Gr_{\check L}$. For $\gamma\in\Phi$, define subtorus $A_\gamma:=(\ker\check\gamma)^0\subset\check T$. Let $\check G_\gamma = Z_{\check{G}}(A_\gamma)$ be its centralizer, dual to the Levi subgroup $G_\gamma\subset G$ with roots $\pm\gamma$. Then we have:
\[
(\Gr_{\check G})^{A_\gamma}=\Gr_{\check G_\gamma} , \quad (\Gr_{\check L})^{A_\beta}=\Gr_{\check G_\beta}\,\,\,\mathrm{for}\,\, \beta\in\Phi_L.
\]
The following two Lemmas on equivariant localization is well known; we include them here for completeness.

\begin{lemma}\label{lem:loc}
Let $\pfr=(\check\gamma+n\hbar)$, $\gamma\in\Phi$. The inclusion $i_\gamma:\Gr_{\check G_\gamma}\hookrightarrow\Gr_{\check G}$. Then $i_{\gamma*}:\mathrm H_A(\Gr_{\check G_\gamma},i_\gamma^!\IC_V)_\pfr\to(\tE_G)_\pfr$ is an isomorphism. For $\gamma=\beta\in\Phi_L$, similarly, $\mathrm H^A_{BM}(\Gr_{\check G_\beta})_\pfr\xrightarrow{\sim}(\HH_L)_\pfr$ is an isomorphism. The same holds at $\hbar=0$ with $\pfr=(\check\gamma)$.
\end{lemma}
\begin{proof}
By the equivariant localization, for a subtorus $A'\subset A$, the map $\mathrm H_A(\mathcal G^{A'},i^!\mathcal F)_\pfr\to\mathrm H_A(\mathcal G,\mathcal F)_\pfr$ is an isomorphism, if $V(\pfr)\not\subset\mathrm{Lie}(A_x)$ for all $x\notin\mathcal G^{A'}$, where $x$ is in the support of $\mathcal F$. Take $A'=A_\gamma$: $\mathrm{Lie}(A_\gamma)\subset V(\check\gamma+n\hbar)$, so $V(\pfr)\subset\mathrm{Lie}(A_x)$ implies: $A_\gamma\subset A_x$, i.e.\ $x\in\mathcal G^{A_\gamma}$.
\end{proof}

\begin{lemma}\label{lem:res}
Let $\gamma\in\Phi$ and $\pfr=(\check\gamma+n\hbar)$. There is an isomorphism of graded $(\St)_\pfr$-modules:
\[
r_\pfr:\ (\tE_G)_\pfr\xrightarrow{\ \sim\ }\bigoplus_W\Hom_{G_\gamma}(W,V)\otimes\mathrm H_A(\Gr_{\check G_\gamma},\IC_W)_\pfr ,
\]
where the sum is over irreducible $G_\gamma$-modules $W$.
$r_\pfr$ intertwines $c_z\cup-$ with $c_{z'}\cup-$ for $z \in \Zg$, where $z':=\hc^{G_\gamma}_G(z)$. The same holds at $\hbar=0$.
\end{lemma}
\begin{proof}
Let $S^+\xrightarrow{i_+}\Gr_{\check G}$ be the attracting set of a cocharacter of $A_\gamma$ with fixed locus $\Gr_{\check G_\gamma}$, $\pi_+: S^+ \to Gr_{\check G_\gamma} $ the contraction, so that $i_\gamma=i_+i_0$. Hyperbolic restriction $(\pi_+)_*i_+^! = \mathrm{Res}^G_{G_\gamma}$ gives: 
gives $(\pi_+)_*i_+^!\IC_V=\bigoplus_W\Hom_{G_\gamma}(W,V)\otimes\IC_W$ \cite[\S\S 3.3]{bezrukavnikov2008equivariantsatake}. The composition $(i_+)_*\circ (i_0)_*=i_{\gamma*}$:
\[
\mathrm H_A(\Gr_{\check G_\gamma},i_\gamma^!\IC_V) \xrightarrow{\ (i_0)_*\ } \mathrm H_A(S^+,i_+^!\IC_V)\xrightarrow{\ (i_+)_*\ }
\mathrm H_A(\Gr_{\check G},\IC_V)
\]
is an isomorphism at $\pfr$, by Lemma~\ref{lem:loc}. Moreover, $(i_0)_{*,\pfr}$ is also an isomorphism, by the same localization criterion, applied to the $A$-stable variety $S^+$, as points of $S^+\smallsetminus\Gr_{\check G_\gamma}$ are not $A_\gamma$-fixed. Hence, $(i_+)_{*,\pfr}$ is an isomorphism, and $r_\pfr:=(\pi_+)_*\circ (i_+)_{*,\pfr}^{-1}$, with $\mathrm H_A(S^+,i_+^!\IC_V)=\mathrm H_A(\Gr_{\check G_\gamma},(\pi_+)_*i_+^!\IC_V)$. All maps are $\mathrm H_{\check G(\mathcal O)\rtimes\Gm}(pt)$-linear, and $r_\pfr$ is compatible with $\mathrm H_{\check G(\mathcal O)}(\mathrm{pt})\to\mathrm H_{\check G_\gamma(\mathcal O)}(\mathrm{pt})$, which translates to $\hc_G^{G_\gamma}: \Zg \to Z_\hbar(\g_\gamma)$.
\end{proof}

\begin{theorem}[Rank one]\label{thm:rank1}
Let $G$ have semisimple rank one, $V$ irreducible, $E=\mathrm H_A(\Gr_{\check G},\IC_V)$. Then for every $\eta$, $E^{(\eta)}$ is free of rank $\leq 1$, and $E/E^{(\eta)}$ is free over $\St$. The same holds at $\hbar=0$.
\end{theorem}
\begin{proof}
Let's assume $\IC_V$'s support is the Schubert variety $\Gr_n\subset\Gr_{PGL_2}$ of dimension $n$, and $V=V_n$. The $A$-fixed points are $t^i$, $i\in P_n=\{n,n-2,\dots,-n\}$. $\Zg$ is generated over $\C[\hbar]$, and the central variables coming from $Z(G)$, by the Casimir $z$. Put:
\[
d:=\hbar^{-1}(c_z-\hc(z))\in\mathrm H_A(\Gr), \quad a_i:=d|_{t^i}=\hbar^{-1}(\tau_i(\hc z)-\hc z)
\]
$a_i$'s are pairwise distinct by Lemma~\ref{lem:casimir}. By \cite[\S5.1]{bezrukavnikov2008equivariantsatake}, $\Gr_n$ is rationally smooth, so $E=\mathrm H_A(\Gr_n)$, up to shift, is cyclic over $\St[d]$, generated by the fundamental class. Comparing ranks and using Lemma~\ref{lem:generic}, we conclude:
\[
E\cong\St[d]/\prod_{i\in P_n}(d-a_i)
\]
Let $\eta\in P_n$, and assume $(d-a_\eta)e=0$, for some $e\in\St[d]$ of degree $\le n$, then we deduce:
\[
(d-a_\eta)e=c\prod_{i\in P_n}(d-a_i), \quad e=c\,g_\eta, \quad g_\eta:=\prod_{i \in P_n, i\neq\eta}(d-a_i)
\]
Hence, $E^{(\eta)}=\St \cdot g_\eta \cong \St$, for $\eta\in P_n$; and $E^{(\eta)}=0$ otherwise. Since $g_\eta$ is monic of degree $n$ in $d$, it is a member of an $\St$-basis of $E$, so $E/E^{(\eta)}$ is free. The argument at $\hbar=0$ is the same.
\end{proof}

\begin{theorem}\label{thm:rank1surj}
Let $G=L$ have semisimple rank one, $V$ irreducible, and $E=\mathrm H_A(\Gr_{\check G},\IC_V)$. Then $\mathrm H^0(\mathcal{Y}_{\le\eta})\to E^{(\eta)}$ is surjective for every $\eta$. The same holds at $\hbar=0$.
\end{theorem}
\begin{proof}
As in Theorem~\ref{thm:rank1}, assume the support of $\IC_V$ is $\Gr_n=\overline{I_n}$, in one of the two components of $\Gr_{PGL_2}$, say $\mathcal{C}$. On $\mathcal{C}$, Iwahori orbits: $I_0<I_1<\cdots$ are totally ordered by closure, with $\dim I_j=j$. Again, we have:
\[
P_n=\{0,\dots,n\}, \quad \mathrm H_A(\mathcal C)=\St[d], \quad E=\St[d]/\prod_{i\le n}(d-a_i)
\]
Let $\{x_k^*\}\subset\mathrm H_A(\mathcal C)$ be the basis dual to $x_k=[\overline{I_k}]$. Then $x_j^*$ has degree $2j$, vanishes at $t^i$ for $i<j$, so:
\[
x_j^*=c_j\prod_{i<j}(d-a_i), \quad c_j\in\C^\times
\]
For $b\in E$, the following element lies in the equalizer:
\[
\tilde\delta(b):=\sum_kx_k\otimes(x_k^*\cup b) \in \mathrm H^0(\mathcal{Y})
\]
because $-\cap c_z$ is adjoint to $c_z\cup-$. For $\eta\le n$, we put $b_\eta:=\prod_{\eta<i\le n}(d-a_i)$. Then we have: $x_k^*b_\eta=0$ for $k>\eta$, and $x_\eta^*b_\eta=c_\eta\cdot g_\eta$. The leading coefficient map on $\tilde\delta(b_\eta)$ reads:
\[
\mathrm{H}^0(\mathcal{Y}_{\leq \eta}) \to  E^{(\eta)},\quad \tilde\delta(b_\eta) \mapsto c_\eta\cdot g_\eta
\]
the latter is a generator of $E^{(\eta)}$. For $\eta\notin P_n$, $E^{(\eta)}=0$.
\end{proof}

\begin{lemma}[Surjectivity in rank one]\label{lem:locsurj}
For $E=\tE_L,\tE_G$, all height-one prime $\pfr=(f)$ of $\St$, and all $\eta$, the leading coefficient map, localized at $\pfr$: $\mathrm H^0(\mathcal Y_{\le\eta})_\pfr\to E^{(\eta)}_\pfr$ is surjective.
\end{lemma}
\begin{proof}
\emph{Case 1: $f$ not a $\beta$-wall}.
By Proposition~\ref{prop:HL}(b), $F_{\le\eta}(\HH_L)_\pfr=\bigoplus_{\lambda\le\eta}(\St)_\pfr[t^\lambda]$, with $\sC(z)[t^\lambda]=\tau_\lambda(\hc_Lz)[t^\lambda]$, so:
$\mathcal Y_\pfr=\bigoplus_\lambda[t^\lambda]\otimes E_\pfr$, compatibly with the $D_i$ and the filtration. Thus, $\mathrm H^0(\mathcal Y_{\le\eta})_\pfr=\bigoplus_{\lambda\le\eta}[t^\lambda]\otimes E_\pfr^{(\lambda)}$, with $x_\eta\in\C^\times[t^\eta]+F_{<\eta}$. This covers the $\alpha$-walls and $(\hbar)$, for both $\tE_L$ and $\tE_G$.

\emph{Case 2: $f$ is a $\beta$-wall, $E=\tE_G$}.
By Lemma~\ref{lem:loc}, $(\HH_L)_\pfr\cong\mathrm H^A_{BM}(\Gr_{\check G_\beta})_\pfr$, compatibly with the Iwahori strata.  $x_\eta$ and $x_\eta^\beta$ differ by units and lower terms, where the units come from Euler classes whose factors are walls $\check\gamma'+n'\hbar$ with $\gamma'\neq\pm\beta$. By Lemma~\ref{lem:res}, $E_\pfr\cong\bigoplus_W\Hom_{G_\beta}(W,V)\otimes\mathrm H_A(\Gr_{\check G_\beta},\IC_W)_\pfr$, compatibly with the $Z$-actions. By Lemma~\ref{lem:generic}, $\mathrm H^0$ and $E^{(\eta)}$ are unchanged, if $Z=\Zg$ is replaced by $Z_\hbar(\g_\beta)$. Apply Theorem~\ref{thm:rank1surj} to $G_\beta$, the conclusion follows.

\emph{Case 3: $f$ is a $\beta$-wall, $E=\tE_L$}
By Corollary~\ref{cor:nubeta}, we have a filtered isomorphism:
\[
\mathrm{id}\otimes\tilde\nu_\pfr:\mathcal{Y}_{L,\pfr}\xrightarrow{\sim}\mathcal{Y}_{G,\pfr},\quad \mathrm H^0(\mathcal{Y}_{L,\le\eta})_\pfr \xrightarrow{\sim} \mathrm H^0(\mathcal{Y}_{G,\le\eta})_\pfr
\]
Because both are the $\Zg$-equalizers, byLemma~\ref{lem:sat}(a). It's also compatible with the leading coefficient maps by \eqref{eq:nu}. So the claim for $\tE_L$ follows from the claim for $\tE_G$.
\end{proof}

\subsection{The $\mathrm{Ext}^1$ argument}

\begin{theorem}[Surjectivity]\label{thm:surj}
For $(E,Z)=(\tE_L,\Zl)$ and $(\tE_G,\Zg)$, and for every $\eta$, the leading coefficient map: $\mathrm H^0(\mathcal Y_{\le\eta})\to E^{(\eta)}$, is surjective. Equivalently, we have:
\[
\gr_\eta\big((\HH_L\otimes_{\St}E)^Z\big)=x_\eta\otimes E^{(\eta)} .
\]
\end{theorem}
\begin{proof}
We use induction on $\eta$ along the order; we also induct, at the same time, that $\mathrm H^1(\mathcal Y_{\le\eta})$ has property $(\mathrm T)$. Assume this for $\mathcal{Y}_{<\eta}$. The short exact sequence: $0\to\mathcal Y_{<\eta}\to\mathcal Y_{\le\eta}\to x_\eta\otimes E\to0$, gives:
\[
\mathrm H^0(\mathcal Y_{\le\eta})\xrightarrow{\ \phi_\eta\ }E^{(\eta)}\xrightarrow{\ \partial_\eta\ }\mathrm H^1(\mathcal Y_{<\eta})\longrightarrow\mathrm H^1(\mathcal Y_{\le\eta})\longrightarrow\mathrm H^1(\theta_\eta;E).
\]
$\mathrm{Im}\,\partial_\eta$ is finitely generated, and vanishes at all height-one primes, by Lemma~\ref{lem:locsurj}. Therefore, it is killed by an ideal of height $\ge2$. By $(\mathrm T)$ for $\mathrm{H}^1(\mathcal{Y}_{<\eta})$, it follows $\partial_\eta=0$. Then $\mathrm H^1(\mathcal Y_{\le\eta})$ is an extension of a submodule of $\mathrm H^1(\theta_\eta;E)$, which has property  $\mathrm{(T)}$ by Corollary~\ref{cor:T},  by $\mathrm H^1(\mathcal Y_{<\eta})$. Therefore it also has property $(\mathrm T)$.
\end{proof}

Combining Theorem~\ref{thm:surj}, Lemma~\ref{lem:leading} and \eqref{eq:nu}, we obtain the following corollary:

\begin{corollary}\label{cor:grD}
For all $\eta$, we have:
$\gr_\eta\widetilde D_V=x_\eta\otimes\tE_L^{(\eta)}$, and $\gr_\eta\widetilde{\cB}_V=x_\eta\otimes\tE_G^{(\eta)}$. Under these identifications, $\gr_\eta\tilde\kappa=\mathrm{id}\otimes\tilde\nu^{(\eta)}$.
\end{corollary}

\subsection{Conclusion of Proof II}\label{sec:conclII}
\begin{proof}[Second proof of Theorem~\ref{thm:main}]
Fix $V\in\Rep(G)$. By Corollary~\ref{cor:grD} and Theorem~\ref{thm:seq}, we see:
\[
\gr_\eta\tilde\kappa=\mathrm{id}\otimes\tilde\nu^{(\eta)}:x_\eta\otimes\tE_L^{(\eta)}\xrightarrow{\sim} x_\eta\otimes\tE_G^{(\eta)}
\]
is an isomorphism for every $\eta$. The filtrations on $\widetilde D_V$ and $\widetilde{\cB}_V$ are exhaustive and finite, because $\tE_L^{(\eta)}\neq0$, $\tE_G^{(\eta)}\neq0$, only for finitely many $\eta$, and each $F_{\le\eta}$ contains finitely many strata. Therefore, $\tilde\kappa$ is an isomorphism. By faithful flatness of $\St$ over $\Zl$, so is $\kappa$. Together with Theorem~\ref{thm:deltaiso}, $\Phi_\hbar=\kappa\circ\delta:\cD\to \cB$ is an isomorphism. Both sides are flat over $\C[\hbar]$, which gives the statement at $\hbar=1$.
\end{proof}

\begin{remark}[$L=T$]
For $L=T$ there are no $\beta$-walls,
then $\HH_T=\bigoplus_\eta\St x_\eta$ is split, $\tilde\delta$ is the weight decomposition, and Theorem~\ref{thm:seq} is \cite[(7.4.4)]{ginzburg2022differentialoperatorsgugelfandgraev}. In general, the relative Miura bimodule $\Nn^T$ for a general $L$ interpolates, and
$\tilde\nu\circ\nu'$ is the Miura map of \cite{ginzburg2022differentialoperatorsgugelfandgraev}, with $\tilde\nu$, $\nu'$ being isomorphisms off the $\alpha$-walls, resp.\ off the $\beta$-walls.
\end{remark}

\section{The coaction map}\label{sec:coaction}
We construct the coaction map $\delta:\cD\to\cD^\natural$ with \ref{d1}--\ref{d3}, and prove that it is an isomorphism. Throughout $Z:=\Zl$, and everything is graded by the Kazhdan grading of \S\ref{sec:asymptotic}. To avoid quantum reduction in stages, we need to sheafify the first step of the reduction, then take global sections. We begin with the sheaf $\cD_{G/U_P}$ on $G/U_P$, denote $p: G/U_P \to G/P$ the projection, also a $L$-torsor. Denote $\mathcal A=p_*\mathcal D_{G/U_P}$. 
An outline of the construction is:
\begin{equation}\label{eq:delta-diagram}
\begin{tikzcd}[column sep=large,row sep=large]
\mathcal A \arrow[r,"\mathrm{act}^*","\sim"'] \arrow[d,"\varkappa_\mu"'] & \mathcal A^\natural\subset D_\hbar(L)\otimes_{U_\hbar(\lfr)}\mathcal A \arrow[d,"\varkappa_l"] & \\
\varkappa_\mu(\mathcal A) \arrow[r,"\sim"] \arrow[d,"\Gamma"'] & \mathcal M^{L}\subset\mathcal M:=\varkappa_l(D_\hbar(L))\otimes_{U_\hbar(\lfr)}\mathcal A \arrow[r,"\varkappa_r"] \arrow[d,"\Gamma"] & \W\otimes_Z\varkappa_\mu(\mathcal A) \arrow[d,"\Gamma"] \\
\cD \arrow[r,"\sim"] \arrow[rr,bend right=16,"\delta"'] & \Gamma(G/P,\mathcal M^L) \arrow[r] & \W\otimes_Z\cD
\end{tikzcd}
\end{equation}
It will be done in three steps (\S\ref{sec:step1}):

\emph{Step 1}: rewrites $\mathcal A$ as an equalizer.

\emph{Step 2}: reduction along the left-translation copy $l$.

\emph{Step 3}: reduction along the right-translation copy $r$.

\subsection{Algebras involved}\label{sec:alg}
\subsubsection*{Harish-Chandra bimodules, Kostant--Whittaker reduction}\label{sec:HC-bimod}
A Harish-Chandra $U_\hbar(\lfr)$-bimodule is a $U_\hbar(\lfr)$-bimodule $M$, with an algebraic $L$-action, whose differential satisfies: $\hbar (x\cdot m)=xm-mx$. They form an abelian category $\mathrm{HC}:=\mathrm{HC}(U_\hbar(\lfr))$. We will use the right and left reductions:
\begin{equation}\label{eq:kappa-lr}
\varkappa_r(M):=\big(M/M\,\ufr_L^{\psi_L}\big)^{U_L},\qquad
\varkappa_l(M):=\big(\ufr_L^{-\psi_L}\backslash M\big)^{U_L} := \big (M/\ufr_L^{-\psi_L} M)^{U_L},
\end{equation}
where $M\ufr_L^{\psi_L}$ is spanned by: $m(x-\psi_L(x))$ , and $\ufr_L^{-\psi_L} M$ is spanned by: $(x+\psi_L(x))m$. Both are $Z$-bimodules. We say $A \in \mathrm{HC}$ is an algebra object, if $A$ is an algebra with $U_\hbar(\lfr)\to A$, whose adjoint action integrates to an $L$-action. In this case, we have:
\[
\varkappa_r(A)=\End_A(A/A\ufr_L^{\psi_L})^{\op}, \qquad 
\varkappa_l(A)=\End_{A^{\op}}(\ufr_L^{-\psi_L}\backslash A)
\]
are the reductions of \S\ref{sec:qhr}.

\begin{theorem}[{\cite[Lemma 4]{bezrukavnikov2008equivariantsatake}}]\label{thm:BF}
The functor 
$\varkappa_r:\mathrm{HC}(U_\hbar(\lfr))\to Z\text{-bimod}$ is exact and monoidal. $\varkappa_r(U_\hbar(\lfr))=Z$, and
\[
\varkappa_r(M_1\otimes_{U_\hbar(\lfr)}M_2)\ \cong\ \varkappa_r(M_1)\otimes_Z\varkappa_r(M_2),
\]
If $M_1$ and $M_2$ are algebra objects, the above isomorphism is compatible with the outer actions of $\varkappa_r(M_1)$ (from the left), $\varkappa_r(M_2)$ (from the right). The same holds for $\varkappa_l$, with left and right exchanged.
\end{theorem}

\subsubsection*{The algebra $\W$}
With $r,l:U_\hbar(\lfr)\to D_\hbar(L)$ as in \S\ref{sec:moment}, $D_\hbar(L)$ is an algebra object of $\mathrm{HC}(U_\hbar(\lfr))$, in two ways: $(l,l)$ and $(r,r)$. After doing one reduction by $l$, $\varkappa_l(D_\hbar(L)) \in \mathrm{HC}$ is still an algebra object, for $(r,r)$. The reason is simple: $l$ and $r$ commute, so the copy $r$ survives under the reduction $\varkappa_l$. 

We will use the following description on $\W$, for constructing the coaction map.

\begin{lemma}\label{lem:W-sides}
There is a graded algebra isomorphism, identity on $r(U_\hbar(\lfr))$,
\begin{equation}\label{eq:W-def}
\varkappa_r\big(\varkappa_l(D_\hbar(L))\big)=\big(l(\ufr_L)^{-\psi_L}\backslash D_\hbar(L)/D_\hbar(L)\,r(\ufr_L)^{\psi_L}\big)^{U_L\times U_L}\ \xrightarrow{\ \sim\ }\ \W ;
\end{equation}
so it intertwines $\sC(z)w=r(z)w$ and $\sP(z)w=w\,r(z)$. We identify the two sides.
\end{lemma}

\begin{proof}
We use formal adjoints as in the proof of Lemma~\ref{lem:dagger}. $S$ is the antipode of $U_\hbar(\lfr)$, $S(x)=-x$.

\emph{Step 1: $L$.} As $L$ is reductive, take $\omega$ a bi-invariant volume form on $L$. Then the fields $\partial^r_x$, $\partial^l_x$ have $\mathrm{div}_\omega =0$. The formal adjoint $t:=t_\omega$ satisfies:
\[
t(f)=f,\qquad t\circ r=r\circ S,\qquad t\circ l=l\circ S,
\]
and commutes with the $L\times L$-action. We have:
\[
t\big((l(x)+\psi_L(x))\,d\big)=-t(d)\big(l(x)-\psi_L(x)\big),\quad t: l(\ufr_L)^{-\psi_L}D_\hbar(L)\xrightarrow{\sim} D_\hbar(L)\,l(\ufr_L)^{\psi_L}
\]
Taking $U_L$-invariants, and as $t$ reverses the products $[a][b]=[ab]$ on both sides, we have:
\[
t:\ \varkappa_l(D_\hbar(L))\xrightarrow{\ \sim\ }\mathcal D_{\psi_L},\qquad \mathcal D_c:=\big(D_\hbar(L)/D_\hbar(L)\,l(\ufr_L)^{c}\big)^{U_L}=D_\hbar(U_L\backslash L,c),
\]
is an anti-isomorphism with $t(r(x))=-r(x)$.

\emph{Step 2: $Y_U:=U_L\backslash L$.} Viewed as twisted differential operators on $Y_U$, $\mathcal D_c$ acts on $\Oc_c:=\{F\in\Oc(L):\ (l(x)-c(x))F=0,\ x\in\ufr_L\}$. Note that $U_L$ acts trivially on $\det(\lfr/\ufr_L)$, so $Y_U$ has a right $L$-invariant volume form $\omega_Y$, and $\omega=\pi^*\omega_Y\wedge\nu$, with $\nu$ left $U_L$-invariant, along the fibers of $\pi:L\to Y_U$. The formal adjoint $t_U:=t_{\omega_Y}$ is an anti-isomorphism: $\mathcal D_c\to\mathcal D_{-c}$, because the product of $F\in\Oc_c$ and $H\in\Oc_{-c}$ is a function on $Y_U$. On the classes $[P]$ of operators $P$, commuting with $l(\ufr_L)$, integration against $\nu$, over the fiber $U_L$, gives: $t_U[P]=[tP]$. The fields $r(x)$ commute with $l(\ufr_L)$, so $t_U(r(x))=-r(x)$.

\emph{Conclusion.} The composite of the two anti-isomorphisms:
\[
\vartheta:=t_U\circ t:\ \varkappa_l(D_\hbar(L))\xrightarrow{\ \sim\ }\mathcal D_{-\psi_L}
\]
is an algebra isomorphism, with $\vartheta\circ r=r$ on $U_\hbar(\lfr)$. We have:
\[
\vartheta: \varkappa_l(D_\hbar(L))\,r(\ufr_L)^{\psi_L} \xrightarrow{\sim} \mathcal D_{-\psi_L}\,r(\ufr_L)^{\psi_L},\quad\varkappa_r(\varkappa_l(D_\hbar(L)))\xrightarrow{\sim}\varkappa_r(\mathcal D_{-\psi_L})
\]
Finally $\varkappa_r(\mathcal D_{-\psi_L})=\W$. To see this, $\mathcal D_{-\psi_L}$ is the reduction of $D_\hbar(L)$ along $l$, for its $(l,l)$-structure, which is exact by Theorem~\ref{thm:BF}, with $-\psi_L$ in place of $\psi_L$. Apply $\kappa_l$ to:
\[
D_\hbar(L)\otimes\ufr_L\to D_\hbar(L)\to D_\hbar(L)/D_\hbar(L)\,r(\ufr_L)^{\psi_L}\to0,\qquad d\otimes x\mapsto d\,(r(x)-\psi_L(x)) \in D_\hbar(L)
\]
a sequence of $(l,l)$-Harish-Chandra bimodules, as $l$ and $r$ commute, it gives:
\[
\mathcal D_{-\psi_L}\big/\mathcal D_{-\psi_L}\,r(\ufr_L)^{\psi_L}=\Big(D_\hbar(L)\big/D_\hbar(L)\big(l(\ufr_L)^{-\psi_L}+r(\ufr_L)^{\psi_L}\big)\Big)^{U_L}
\]
Now take the remaining $U_L$-invariants. As $\vartheta$ fixes $r(z)$, it intertwines $\sC$ and $\sP$.
\end{proof}

\subsubsection*{The equalizer algebra}
Recall that $\cD=D_\hbar(G/U,\psi_L)$ has two $Z$-structures, $\sL(z)d=\mu(z)d$ and $\sR(z)d=d\mu(z)$, where $\mu:Z\to\cD$ is induced by right translations (\S\ref{sec:structures}). Take the equalizer:
\[
\W\otimes_Z\cD:=\W\otimes\cD\big/\big(wz\otimes d-w\otimes\mu(z)d\big),
\]
\begin{equation}\label{eq:Dnat}
\cD^\natural:=\Big\{u=\sum_iw_i\otimes d_i\in\W\otimes_Z\cD:\ \sum_i\sC(z)w_i\otimes d_i=\sum_iw_i\otimes d_i\mu(z)\ \ \forall z\in Z\Big\}.
\end{equation}

\begin{lemma}\label{lem:natural-algebra}
\begin{enumerate}[label=(\alph*)]
\item For $u=\sum_iw_i\otimes d_i\in\cD^\natural$, the inner action: $u\cdot(w'\otimes d'):=\sum_iw'w_i\otimes d_id'$, is a well defined endomorphism of $\W\otimes_Z \cD$. The inner action commutes with the outer actions:
\[
 w: w'\otimes d'\mapsto w w'\otimes d',\quad w\in \W ,\quad \mathrm{and}\quad d: w'\otimes d'\mapsto w'\otimes d'd, \quad d\in\cD
\]
\item Evaluation at $1\otimes1$, identifies the ring of endomorphisms of $\W\otimes_Z\cD$ commuting with the outer actions, with $\cD^\natural$:
\[
\mathrm{ev}_{1\otimes 1}: \End_{\W,\cD}(\W\otimes_Z\cD) \xrightarrow{\sim}\cD^\natural
\]
Hence, $\cD^\natural$ is an associative unital algebra, with unit $1\otimes1$, and product: $u\cdot u'=\sum_{i,j}w'_jw_i\otimes d_id'_j$, for $u'=\sum_jw'_j\otimes d'_j$.

\item $G$ acts on $\cD^\natural$ by algebra automorphisms, through its action on $\cD$. Moreover, $z\mapsto1\otimes\mu(z)$, $x\mapsto1\otimes i(x)$ are algebra homomorphisms $Z\to\cD^\natural$, $U_\hbar(\g)\to\cD^\natural$.
\end{enumerate}
\end{lemma}
\begin{proof}
(a) The map: $w'\otimes d'\mapsto\sum_iw'w_i\otimes d_id'$ respects the relation: $w'z\otimes d'=w'\otimes\mu(z)d'$, precisely because $u \in \cD^\natural$.  (b) Such an endomorphism, $f\in \End_{\W,\cD}(\W\otimes_Z\cD)$, satisfies $f(w'\otimes d')=w'\cdot f(1\otimes1)\cdot d'$. Then $u:=f(1\otimes1)$ must satisfy equation in \eqref{eq:Dnat}, because $f(z\otimes1)=f(1\otimes\mu(z))$. (c) Because $\mu(z)$, $i(y)$ commute with $\mu(Z)$.
\end{proof}

\subsection{The sheaf $\mathcal A$}\label{sec:A-sheaf}
Let $p:G/U_P\to G/P$, $q:G/U\to G/P$ be the projections; $L=P/U_P$ acts on $G/U_P$ on the right, $gU_P\cdot h=ghU_P$, and $p$ is an $L$-torsor. Let:
\[
\mathcal A:=p_*\mathcal D_{G/U_P},\qquad h\cdot a:=R_h\,a\,R_h^{-1}\quad(h\in L),
\]
a sheaf of algebras on $G/P$. The $L$-action on $G/U_P$ translating the fibers of $L$-torsor $p$, and $\lfr$ can be viewed as vertical vector fields. It gives an algebraic $L$-action on $\mathcal{A}$ by algebra automorphism, and vertical vector fields gives $\mu: U_\hbar(\lfr) \to \mathcal{A}$. It is a quantum moment map for the Hamiltonian $L$-action:
\[
\hbar\,(x\cdot a)=[\mu(x),a],\quad h\cdot\mu(x)=\mu(\Ad(h)x), \qquad \mathrm{for}\,\, a\in \mathcal{A},\,\, x \in \lfr
\]
Moreover, $G$ acts on $G/U_P$ on the left. So $G$ acts on $\mathcal{A}$ through left translation, commuting with the $L$-action. Viewing $\g$ as left translation fields, gives quantum moment map for Hamiltonian $G$-actiion:
\[
i: U_\hbar(\g)\to\Gamma(G/P,\mathcal A)=D_\hbar(G/U_P)
\]
They commute, $\mu(Z)$ and $i(U_\hbar(\g))$ are $L$-invariant, and $\mu(\ufr_L^{\psi_L})$ is homogeneous for the Kazhdan grading.

\begin{lemma}\label{lem:local-triviality}
\begin{enumerate}[label=(\alph*)]
\item $G/P$ has an cover by affine opens $W$, with $L$-equivariant isomorphisms: $p^{-1}(W)\cong W\times L$. Over such $W$, $\mathcal A|_W\cong\mathcal D_W\otimes D_\hbar(L)$, as sheaves of algebras with $L$-action, and $\mu=1\otimes r$.

\item Every constructions here, applied to $\mathcal A|_W$, is $\mathcal D_W\otimes(\text{the same construction for }D_\hbar(L))$.
\item $\varkappa_\mu(\mathcal A):=(\mathcal A/\mathcal A\mu(\ufr_L)^{\psi_L})^{U_L}\cong q_*\mathcal D^{\psi_L}_{G/U}$, where $\mathcal D^{\psi_L}_{G/U}$ is the sheaf of $\psi_L$-twisted differential operators on $G/U$. We have $\Gamma(G/P,\varkappa_\mu(\mathcal A))=\cD$.
\end{enumerate}
\end{lemma}
\begin{proof}
(a) $G\to G/P$ has sections over translates of the big cell, so does $p:G/U_P \to G/P$. The $L$-action there is right translation on the fibers. Differential operators on a product, $W\times L$, are just the tensor product $\cD_W \otimes D_\hbar(L)$. It's clear that the right translation field on the second factor is $1\otimes r$, thus $\mu = 1\otimes r$. (b) follows from (a). 

(c) Over $W$, $\varkappa_\mu(\mathcal A)|_W=\mathcal D_W\otimes\big(D_\hbar(L)/D_\hbar(L)r(\ufr_L)^{\psi_L}\big)^{U_L}$. Note that the second factor is $D_\hbar(L/U_L,\psi_L)=\Gamma(L/U_L,\mathcal D^{\psi_L}_{L/U_L})$, which is the local description of $q_*\mathcal D^{\psi_L}_{G/U}$ over $W$, because the fiber of $q : G/U \to G/P$ is $P/U \cong L/U_L$. 
\end{proof}

Therefore, every assertion below, local on $G/P$, reduces to the case $\mathcal A=D_\hbar(L)$, $\mu=r$, which is the setting of Theorem~\ref{thm:BF}. In particular $\mathcal A$ is locally free over $U_\hbar(\lfr)$ via $\mu$, as $D_\hbar(L)=\Oc(L)\otimes U_\hbar(\lfr)$ is free over $U_
\hbar(\lfr)$ via $r$. We shall use this without further comment.

\subsubsection*{Step 1: $\mathcal A$ as an equalizer}\label{sec:step1}
Form the sheaf $D_\hbar(L)\otimes_{U_\hbar(\lfr)}\mathcal A$ on $G/P$, the tensor product over the right $U$-structure $r$ of $D_\hbar(L)$ and the left structure $\mu$ of $\mathcal A$, i.e.\, the equalizer of: 
\[
\cdot r(x) \otimes 1 = 1\otimes \mu(x) \cdot\, \Rightarrow
P\cdot \,r(x)\otimes a=P\otimes\mu(x)\cdot a ,\quad P\in D_\hbar(L),\,\, a \in \mathcal{A},\,\,x\in U_\hbar(\lfr)
\]
We can look at this sheaf in a different way: as $D_\hbar(L)=\Oc(L)\otimes U_\hbar(\lfr)$, we write: $D_\hbar(L)\otimes_{U_\hbar(\lfr)}\mathcal A = \Oc(L)\otimes \mathcal{A}$. The latter's sections are regular functions $F:L\to\mathcal A$. The well-defined operations on it are: left multiplication by $D_\hbar(L)$, and right multiplication by $\mathcal A$. In term of functions, the outer action by $D_\hbar(L)$:
\begin{equation}\label{eq:ops}(r(x)\cdot\otimes1)F=\hbar\,\partial^r_xF+\mu(x)F,\qquad
   (\cdot l(x)\otimes 1) F = F \,l(x)=l(x)F-\hbar\,\partial^l_xF 
\end{equation}
\begin{equation*}
(l(x)\cdot \otimes1)F(g)=\hbar\,\partial^l_xF(g)-\mu(\mathrm{Ad}(g^{-1})x)F(g)
\end{equation*}
\footnote{the first formula follows from:$r(x)f=fr(x)+\hbar\partial^r_xf$; the third formula follows from: $l(x)|_g = -r(g^{-1}xg)|_g = -r(\mathrm{Ad}(g^{-1})x)|_g$, more concretely, it is: 
$l(x)=-\sum_jc^j_x\cdot\,r(x_j)$, with $\sum_jc^j_x(g)\cdot x_j=\mathrm{Ad}(g^{-1})x = g^{-1}xg$} and the right multiplication by $\mathcal A$:
\begin{equation*}
    (1\otimes\cdot\mu(x))F=F\mu(x)
\end{equation*}
where $\mu(x)F$ and $F\mu(x)$ are pointwise products. Define the equalizer, with respect to the same copy $r$ and $\mu$, from the other sides:
\begin{equation}\label{eq:Aflat}
\mathcal A^\natural:=\{m\in D_\hbar(L)\otimes_{U_\hbar(\lfr)}\mathcal A:\ (r(x)\otimes1)m=(1\otimes\cdot\mu(x))m\ \ \forall x\in\lfr\}
\end{equation}
Alternatively, if we view $m$ above as a regular function $F: L \to \mathcal{A}$, using \eqref{eq:ops}
, we the equalizer condition in \eqref{eq:Aflat} becomes:
\[
\hbar\, \partial_x^r F +\mu(x)F = F\mu (x) \Rightarrow \hbar\, \partial_x^r F = -[\mu(x),F] = -\hbar(x\cdot F)
\]
Therefore we get an equivalent description:
\[
\mathcal{A}^\natural = \{F:L\to\mathcal{A}:\,\, \partial_x^r F = -x\cdot F\,\,\,\forall\, x\in \lfr \}
\]
The equalizer sheaf $\mathcal{A}^\natural$ is a sheaf of algebras, under the \emph{inner} product: $(d\otimes a)(d'\otimes a')=d'd\otimes aa'$, as in Lemma~\ref{lem:natural-algebra}. In function description, this product is just hte pointwise product $(F, F')\mapsto F\cdot F'$.

\begin{proposition}\label{prop:step1}
\begin{enumerate}[label=(\alph*)]
\item The action map:
\[
\mathrm{act}^*:\mathcal A\to\mathcal A^\natural,\quad a\mapsto F_a,\quad F_a(g):=g^{-1}\cdot a
\]
induces an isomorphism between sheaves of algebras. The inverse of $\mathrm{act}^*$ is given by evaluation at identity $e \in L$: $F\mapsto F(e)$.
\item $\mathcal A^\natural$ is stable under the left and the right action of $l(x)$, $x \in \lfr$, on the first factor $D_\hbar(L)$. It is an algebra object in $\mathrm{HC}(U_\hbar(\lfr))$, for the actions $(l(x)\cdot \otimes 1, \cdot\, l(x)\otimes 1)$, which we will simply refer to as outer $(l,l)$-structure on $\mathcal{A}^\natural$. The corresponding algebraic $L$-action is given by left translation of functions: $(h\cdot F)(g) = F(h^{-1}\cdot g)$, for $h\in L$. Under the action map $\mathrm{act}^*$, we have:
\begin{equation}\label{eq:side-swap}
(l(x)\cdot \otimes 1) F_a :=  l(x)\,F_a=-F_{a\mu(x)},\qquad (\cdot\,l(x) \otimes 1)F_a :=  F_a\,l(x)=-F_{\mu(x)a},\qquad h\cdot F_a=F_{h\cdot a}.
\end{equation}
Thus, the outer $(l,l)$-structure of $\mathcal A^\natural$ corresponds to multiplication by $\mu$ (left and right, $(\mu \cdot , \cdot\,\mu)$), on $\mathcal A$, but with left and right exchanged.
\item The element $l(x)\otimes1$ lies in $\mathcal A^\natural$, corresponding to $-\mu(x)\in\mathcal A$. The elements $1\otimes\mu(z)$, $z\in Z$, and $1\otimes i(y)$, $y\in U_\hbar(\g)$, lie in $\mathcal A^\natural$, and correspond to $\mu(z)$, $i(y)$ in $\mathcal{A}$.
In terms of functions, we have:
\[
l(x)\otimes1=F_{-\mu(x)},\quad 1\otimes\mu(z)=F_{\mu(z)},\quad 1\otimes i(y)=F_{i(y)}
\]
\end{enumerate}
\end{proposition}
\begin{proof}
(a) For $F_a(g)=g^{-1}\cdot a$, we have:
\[
\partial^r_xF_a(g)=\frac{d}{dt}\big|_{0}(ge^{tx})^{-1}\cdot a=\frac{d}{dt}\big|_0e^{-tx}\cdot(g^{-1}\cdot a)=-x\cdot F_a(g)
\]
as required, so $F_a \in \mathcal{A}^\natural$. Conversely, for $F\in\mathcal A^\natural$, we define $G(g):=g\cdot F(g)$; then we have:
\[
\partial^r_xG(g)=g\cdot\big(x\cdot F(g)+\partial^r_xF(g)\big)=0, \quad \forall\,x\in \lfr
\]
Therefore, $G$ is constant on the connected group $L$, and $F(g) = g^{-1}F(e)$ has the desired form. Thus, $\mathrm{act}^*$ is bijective, with inverse: $F\mapsto F(e)$. It is multiplicative. To see this, on sections of the form: $\sum f_i\otimes u_i$ with $f_i\in\Oc(L)$, the product $(d\otimes a)(d'\otimes a')=d'd\otimes aa'$ in $D_\hbar(L)\otimes_{U_\hbar(\lfr)} \mathcal{A}$,
is the pointwise product of functions $L\to\mathcal A$ , because $\Oc(L)$ is commutative. Lastly, $F_{aa'}=F_aF_{a'}$ pointwise.

(b) Left and right multiplication by $l$ on the first factor are well defined on $D_\hbar(L)\otimes_U\mathcal A$: $l(x)\cdot \otimes 1$ and $\cdot\,l(x)\otimes 1$ commute with right multiplication by $r$ on $D_
\hbar(L)$, $\cdot r(x')\otimes1$. Moreover, they also commute with the operators $r(x')\cdot\otimes1$, and $1\otimes\cdot\mu(x')$, hence preserve $\mathcal A^\natural$. Thus, the outer $(l,l) = (l(x)\cdot \otimes 1, \cdot\, l(x)\otimes 1)$-structure descents to $\mathcal{A}^\natural$.
Left translation of functions is the integrated form of $\hbar^{-1}\mathrm{ad}(l(x))$. For the formulas, by \eqref{eq:ops} and the computation in (a), we have:
\[
(l(x)\cdot\otimes1)F_a(g)=\hbar\,\partial^l_xF_a(g)-\mu(g^{-1}xg)F_a(g)
\]
\[
\partial^l_xF_a(g)=\tfrac{d}{dt}\big|_0\,g^{-1}e^{-tx}\cdot a=-g^{-1}\cdot(x\cdot a)=-\hbar^{-1}\big[\mu(g^{-1}xg),F_a(g)\big],
\]
Therefore, we have:
\[
(l(x)\cdot \otimes1)F_a(g)=F_a(g)\,\mu(g^{-1}xg)=g^{-1}\cdot(a\mu(x))=F_{a\mu(x)}(g)
\]
For right multiplication, $f\,l(x)=l(x)f-\hbar\partial^l_xf$ gives:
\[
(\cdot \,l(x)\otimes1) F_a=(l(x)\cdot\otimes1)F_a-\hbar\partial^l_xF_a=F_{a\mu(x)}+F_{[\mu(x),a]}=F_{\mu(x)a}
\]
Finally we deduce that: $F_{u\cdot a}(g)=g^{-1}u\cdot a=F_a(u^{-1}g)$. Thus, for the outer $(l,l)$ structure,  $l(x)F-F\,l(x)=\hbar\,\partial^l_xF$ is $\hbar$ times the derivative of $h\cdot F$. This means the integrated form of $\hbar^{-1}\mathrm{ad}(l(x))$ is exactly the left translation action of $L$ on functions. 

(c) Viewed as a function, $l(x)\otimes1=-\sum_jc^j_x\otimes\mu(x_j)$ becomes: $g\mapsto-\mu(\Ad(g^{-1})x)=-g^{-1}\cdot\mu(x)$, the last is just $F_{-\mu(x)}(g)$. Since $\mu(z)$, $i(y)$ are $L$-invariant, $F_{\mu(z)}=1\otimes\mu(z)$ and $F_{i(y)}=1\otimes i(y)$. The last claim is (b).
\end{proof}

\subsubsection*{Step 2: reduction along $l$}\label{sec:step2}
We have shown, in Step 1, an isomorphism between algebra objects in $\mathrm{HC}(U_\hbar(\lfr))$:
\begin{equation}
    \mathrm{act}^*: \mathcal{A} \xrightarrow{\sim} \mathcal{A}^\natural \subset D_\hbar(L)\otimes_{U_\hbar(\lfr)}\mathcal{A},
\end{equation}
By \eqref{eq:side-swap}, left (resp.\ right) multiplication by $\mu(x)$ on $\mathcal A$ corresponds to right (resp.\ left) multiplication by $-l(x)$ on the first factor of $\mathcal A^\natural$. Now we first apply the Kostant--Whittaker reduction using left multiplication by $l$ on $\mathcal{A}^\natural$, which corresponds to right multiplication by $\mu$ on $\mathcal{A}$. Let:
\[
\mathcal M:=\varkappa_l(D_\hbar(L))\otimes_{U_\hbar(\lfr)}\mathcal A
\]
the tensor product is over: (1) the right $r$  on $\varkappa_l(D_\hbar(L))$, which is $\cdot r(x)$ ($r$ survives after $\varkappa_l$, as $l$ and $r$ commute);  (2) the left $\mu$ on $\mathcal{A}$, which is $\mu(x)\cdot$.  It is an object in $\mathrm{HC}(U_\hbar(\lfr))$, for: (1) left $r$ on $\varkappa_l (D_\hbar(L))$, which is $r(x)\cdot \otimes 1$;
(2) right $\mu$ on $\mathcal{A}$, which is $1\otimes \cdot \mu(x)$; (3) the algebraic $L$ action, $L$ acting diagonally, by right translations on $\varkappa_l (D_\hbar(L))$, and by the given action $\mathcal{A}$. In formula, we have:
\[
r(x)\cdot m-m\cdot \mu(x) := (r(x)\cdot \otimes1)m - (1\otimes\cdot \mu(x))m = \hbar (x\cdot m)
\]
Consider the  bimodule center of $\mathcal{M}$:
\[
\mathcal M^L:=\{m\in\mathcal M:\ r(x)\cdot m=m\cdot\mu(x)\ \ \forall x\in\lfr\}=\Hom_{U_\hbar(\lfr)\text{-bimod}}(U_\hbar(\lfr),\mathcal M)
\]
Again, this is a sheaf of algebras, under the inner action (Lemma~\ref{lem:natural-algebra}): $(d\otimes a)(d'\otimes a')=d'd\otimes aa'$. $M^L$ is isomorphic to the ring of endomorphisms of $M$, commuting with the outer actions of $\varkappa_l(D_\hbar(L))$ and $\mathcal A$, i.e.\,$\mathcal{M}^L = \mathrm{End}_{\varkappa_l (D_\hbar (L)), \mathcal{A}} (\mathcal{M})$.

\begin{proposition}\label{prop:step2}
There are isomorphisms of sheaves of algebras:
\[
\varkappa_\mu(\mathcal A)\ \xrightarrow[\ \mathrm{act}^*\ ]{\sim}\ \varkappa_l(\mathcal A^\natural)\ \xrightarrow{\ \sim\ }\ \mathcal M^L,\qquad \mu(z)\mapsto1\otimes\mu(z),\quad i(y)\mapsto1\otimes i(y),
\]
compatible with the $G$-actions. Taking global sections over $G/P$, we get $\cD\cong\Gamma(G/P,\mathcal M^L)$.
\end{proposition}
\begin{proof}
By \eqref{eq:side-swap}, we see: $(l(x)+\psi_L(x))F_a=-F_{a(\mu(x)-\psi_L(x))}$, and the $U_L\subset L$-actions agree. Thus, $\mathrm{act}^*$ carries the left ideal $\mathcal A\mu(\ufr_L)^{\psi_L}$ onto the right ideal $l(\ufr_L)^{-\psi_L}\mathcal A^\natural=\mathcal A^\natural\cdot\mathrm{act}^*\mu(\ufr_L)^{\psi_L}$, and $\varkappa_\mu(\mathcal A)$ onto $\varkappa_l(\mathcal A^\natural)$, as algebras. Next, as a equalizer, $\mathcal A^\natural$ is the intersection of the kernels of: $m\mapsto r(x_k)\cdot m-m\cdot\mu(x_k)$, which are morphisms in $\mathrm{HC}$ for the outer $(l,l)$-structure. Since $\varkappa_l$ is exact, and $\mathcal A$ is flat over $U_\hbar(\lfr)$, taking $\varkappa_l$ commutes with taking $\ker(m\mapsto r(x_k)\cdot m-m\cdot\mu(x_k))$, thus:
\[
\varkappa_l(\mathcal A^\natural)=\ker\Big(\varkappa_l(D_\hbar(L))\otimes_{U_\hbar(\lfr)}\mathcal A\xrightarrow{(r(x_k)\cdot\otimes 1 - 1\otimes\cdot \mu(x_k))_{k}}\textstyle\bigoplus_k(\cdots)\Big)=\mathcal M^L,
\]
The product on $\varkappa_l (\mathcal{A}^\natural)$ is induced from $\mathcal{A}^\natural$; the product on $\mathcal{M}^L$ is the inner action. Both are given by $(d\otimes a)\cdot (d'\otimes a') = d'd\otimes aa'$ on elements. Therefore, the isomorphism is multiplicative.
Conclude with Lemma~\ref{lem:local-triviality}(c) and Proposition~\ref{prop:step1}(c).
\end{proof}

\subsubsection*{Step 3: reduction along $r$}\label{sec:step3}
By Theorem~\ref{thm:BF} and \eqref{eq:W-def},
\begin{equation}\label{eq:kappaM}
\varkappa_r(\mathcal M)=\varkappa_r\varkappa_l(D_\hbar(L))\otimes_Z\varkappa_\mu(\mathcal A)=\W\otimes_Z\varkappa_\mu(\mathcal A),
\end{equation}
The tensor product is over: (1) the right $Z$-structure of $\W$, which is right multiplication by $r(z)$, i.e.\ $\sP(z)$; (2) the left $Z$-structure of $\varkappa_\mu(\mathcal A)$ , left multiplication by $\mu(z)$, i.e.\ $\sL(z)$. Note that $\varkappa_r(\mathcal A)=(\mathcal A/\mathcal A\mu(\ufr_L)^{\psi_L})^{U_L}=\varkappa_\mu(\mathcal A)$ is the same reduction as in Step 2. Taking global sections, using $\W$ is free over $Z$ for $\sP$,  we see:
\[
\Gamma(G/P,\varkappa_r(\mathcal M))=\W\otimes_Z\cD
\]
with left $r$ structure on $1^{\mathrm{st}}$ factor goes to $\sC$, right $\mu$ on $2^{\mathrm{nd}}$ factor goes to $\sR$:
\[
r(z)\cdot\otimes 1 \mapsto \sC(z)\otimes1,\qquad 1\otimes \cdot \mu(z) \mapsto \ 1\otimes\sR(z)
\]

\begin{definition}\label{def:delta}
The coaction map $\delta$ is the composition:
\[
\cD\ \xrightarrow{\ \sim\ }\ \Gamma(G/P,\mathcal M^L)\ \hookrightarrow\ \Gamma(G/P,\mathcal M)\ \longrightarrow\ \Gamma(G/P,\varkappa_r(\mathcal M))=\W\otimes_Z\cD ,
\]
Concretely speaking, $\delta(a)$ is the image of $\mathrm{act}^*(\tilde a)$ in $\W\otimes_Z\cD$, for any local lift $\tilde a$ of $a$.
\end{definition}

\begin{proposition}\label{prop:step3}
$\delta$ is a $G$-equivariant homomorphism of graded algebras:
\[
\delta: \cD\xrightarrow{\sim}\cD^\natural,\quad \delta(\mu(z))=1\otimes\mu(z),\quad \delta(i(y))=1\otimes i(y)
\]
for all $z\in Z$ and $y \in U_\hbar(\lfr)$. This gives \ref{d1}.
\end{proposition}
\begin{proof}
\emph{Equalizer.} For $m\in\mathcal M^L$, $r(z)\cdot m=m\cdot\mu(z)$, which becomes \eqref{eq:Dnat}.

\emph{Multiplicativity.} Denote the inner action,  of $m\in\mathcal M^L$ on $\mathcal M$, by $\varphi_m$. Then $\varphi_m$ commutes with the outer actions, so $\varphi_m$ is a morphism in $\mathrm{HC}$. By naturality of \eqref{eq:kappaM}, $\varkappa_r(\varphi_m)$ commutes with the outer actions of $\W$ and $\cD$. Hence, by Lemma~\ref{lem:natural-algebra}(b), it is the inner action of $\varkappa_r(\varphi_m)(1\otimes1)=\delta(m)$. Therefore:
\[
\varphi_{\delta(mm')}=\varkappa_r(\varphi_m\circ\varphi_{m'})=\varphi_{\delta(m)}\circ\varphi_{\delta(m')}=\varphi_{\delta(m)\delta(m')} .
\]

\emph{Special elements}. By Proposition~\ref{prop:step2}, $\mu(z)$ and $i(y)$ correspond to $1\otimes\mu(z)$, $1\otimes i(y)\in M^{L}$. Their images in $\W\otimes_Z\cD$ are: $1\otimes\mu(z)$ and $1\otimes i(y)$. The $G$-action on $\mathcal A$ by left translations commutes with the $L$-action, with $\mu$ and with both reductions. Thus every map in Definition~\ref{def:delta} is $G$-equivariant. Gradings are preserved throughout.
\end{proof}

\subsubsection*{The classical limit}\label{sec:classical-limit}
\begin{proof}[Proof of \ref{d3}]
All objects in Definition~\ref{def:delta} are flat over $\C[\hbar]$, and the constructions commute with reduction modulo $\hbar$. First, we have: $\mathcal A/\hbar=p_*\Oc_{T^*(G/U_P)}$ over $G/P$, with its Hamiltonian $L$-action, and moment map $\bar\mu$. Since $D_\hbar(L)/\hbar=\Oc(T^*L)$, we know the equalizer reduces to:
\[
\mathcal{A}^\natural /\hbar =\{F:L\to\Oc(T^*(G/U_P)):\ \partial^r_xF=-x\cdot F\}=\mathrm{act}^*(\Oc(T^*(G/U_P)))
\]
after modulo $\hbar$, where $\mathrm{act}^*$ is the pullback along the action map: $\mathrm{act}: L\times T^*(G/U_P)\to T^*(G/U_P)$. Moreover, the two Kostant--Whittaker reductions reduce to the classical Hamiltonian reductions:
\[
T^*L/\!\!/_{\psi_L\times\psi_L}(U_L\times U_L)=J_L,\qquad  T^*(G/U_P)/\!\!/_{\psi_L}U_L=X
\]
via Theorem~\ref{thm:W}(a), \ref{I1}. 

The reduction of $\mathrm{act}^*$ along $U_L\times U_L$ acting on $T^*L$, and $U_L$ acting on $T^*(G/U_P)$ is, by definition, the pullback along the action map $J_L\times_{\cc_L}X\to X$, of the canonical $J_L$-action on the Kostant--Whittaker reduction of a Hamiltonian $L$-space, as in \cite{Gannon_2025}. Hence $\delta$ mod $\hbar$ is the classical coaction map: $\bar\delta: \Oc(X) \xrightarrow{\sim} \Oc(J_L\times_{\cc_L} X)^{J_L}$
\end{proof}

\subsection{The counit identity}\label{sec:counit-proof}
In this subsection, we deal with \ref{d2}. We take a counit $\varepsilon: \W \to Z$, and prove the composition:
\[
\cD \xrightarrow{\delta} \cD^\natural =(\W \otimes_Z \cD)^Z \xrightarrow{\varepsilon \otimes 1} \cD
\]
is the identity. We first need to define the map $\varepsilon \otimes 1$ from $\W \otimes_Z \cD$ to $\cD$. 

\begin{definition}\label{def:counit}
A \emph{counit} of $\W$ is a graded right ideal $K\subset\W$, such that $\W=Z\oplus K$ \footnote{here $Z \subset \W$ is the image of $Z$ under $r = \sP: Z \to \W$, the right $Z$-structure map} as graded $\C[\hbar]$-modules. Then, 
$\varepsilon:\W\to Z$ is the projection along $K$. We say such $\varepsilon$ is \emph{classical}, if $\bar\varepsilon:= \varepsilon$ mod $\hbar$ is given by the restriction to the unit section: $u: \cc_L\to J_L$, i.e.\, $\bar\varepsilon = u^* : \Oc(J_L) \to \Oc(\cc_L)$.
\end{definition}

\begin{lemma}\label{lem:counit-props}
Let $\varepsilon: \W = Z\oplus K \to Z$ be a counit of $\W$. Then we have the following:
\begin{enumerate}[label=(\arabic*)]
\item $\varepsilon|_Z=\mathrm{id}$ and $\varepsilon(\sP(z)w)=\varepsilon(w)z$ for $z\in Z$, $w\in\W$;
\item $\varepsilon(ww')=\varepsilon\big(\varepsilon(w)\,w'\big)$ for all $w,w'\in\W$;
\item $\varepsilon\otimes1:\W\otimes_Z\cD\to\cD$, $w\otimes d\mapsto\mu(\varepsilon(w))\,d$, is well defined. Its restriction to $\cD^\natural$ is a unital algebra homomorphism $\varepsilon\otimes 1|_{\cD^\natural}:  \cD^\natural\to\cD$.
\end{enumerate}
\end{lemma}
\begin{proof}
(1): For $w \in \W$, write $w = \varepsilon(w)+ k$, with $\varepsilon(w) \in Z$, $k\in K$. Then $\sP(z) w = \varepsilon(w)z + kz $, and note that $kz \in K$, because $K \subset \W$ is a right ideal. Thus, $\varepsilon(\sP(z) w) =\varepsilon(w)z$.

(2): Still write $w = \varepsilon(w) +k$ as in (1), then $ww' = \varepsilon(w)w' + kw'$. $K$ is a right ideal, so $kw' \in K$, and $\varepsilon(ww') = \varepsilon (\varepsilon(w)w')$.

(3): \emph{Well-defined}:
Inside $\W \otimes_Z \cD$, we have $wz \otimes d = w \otimes zd $. Thus, we need to show they have the same image under $\varepsilon \otimes 1$ in $\cD$. Since $\varepsilon(wz) \otimes d = \varepsilon(\sP(z) w)\otimes d = \varepsilon(w) z \otimes d$ by (1), and $z\in Z$ acts on $\cD$ from the left via $\mu$, thus it equals $\varepsilon(w)\otimes \mu(z)d$, as desired. So both have image $\mu(\varepsilon(w))\mu (z)d \in \cD$. 

\emph{Unital}: $\varepsilon(1)=1$, thus $(\varepsilon\otimes 1) (1\otimes1) = \varepsilon(1) \cdot1 =1 \in \cD$.

\emph{Multiplicative}: For $u, u' \in \cD^\natural$, we write $u = \sum_i w_i \otimes d_i$, and $u' = \sum_{j} w_j' \otimes d_j'$. Thus, $u\cdot u' = \sum_{i,j} w_j' w_i \otimes d_i d_j'$. Put $z_j' = \varepsilon(w_j') \in Z$, apply (2) to $w_j' w_i$, we get: $\varepsilon(w_j' w_i) = \varepsilon(z_j' w_i)$. So applying $\varepsilon\otimes1$ to $u\cdot u'$, we get:
\[
\varepsilon(u\cdot u') = \sum_{i,j} \mu(\varepsilon(z_j'w_i)) d_id_j'
\]
Using the equalizer condition on $u$, for $z_j' \in Z$, we have: $\sum_i z_j' w_i \otimes d_i = \sum_i w_i \otimes d_i z_j'$. Apply $\varepsilon \otimes 1$ to that, gives: $\sum_i \mu (\varepsilon(z_j' w_i))d_i = \sum_i \mu (\varepsilon(w_i))d_i z_j'$. Thus,
\[
\sum_{i,j} \mu(\varepsilon(z_j'w_i)) d_id_j' = \sum_{i,j} \mu(\varepsilon(w_i))d_i z_j'd_j' = \sum_{i,j} \mu (\varepsilon(w_i)) d_i \cdot \mu (\varepsilon(w_j')) d_j'
\]
the last expression is just $(\varepsilon\otimes 1)(u)\cdot (\varepsilon\otimes 1)(u')$.
\end{proof}

\begin{proposition}\label{prop:counit-exists}
$\W$ admits a classical counit.
\end{proposition}
\begin{proof}
By \cite[Thm.~8.1.2, \S8.2]{ginzburg2018nilheckealgebraswhittaker}, $\W_\hbar\cong eH(\tfr_{\rm aff},\widetilde W)e$, acts on $S_\hbar=\C[\tfr^*_{\rm aff}]$. The map $w\mapsto w\cdot1$ is $Z$-linear for one of the two structures, restricts to the identity on $Z$. Its kernel $K$ is an  right ideal, with $\W_\hbar=Z\oplus K$ \cite[Lemma~8.2.1]{ginzburg2018nilheckealgebraswhittaker}. The classical condition is \cite[(8.2.3)]{ginzburg2018nilheckealgebraswhittaker}.
\end{proof}
We will use this classical counit $\varepsilon$. Put
\[
\Theta_\varepsilon:=(\varepsilon\otimes1)\circ\delta:\ \cD\longrightarrow\cD .
\]
Our next task is to show $\Theta_\varepsilon$ is identity.

\begin{lemma}\label{lem:Theta}
$\Theta_\varepsilon$ is a $G$-equivariant unital homomorphism of graded $\C[\hbar]$-algebras, of degree $0$. It fixes $\mu(Z)$ and $i(U_\hbar(\g))$ pointwise, and $\Theta_\varepsilon\equiv\mathrm{id}$ modulo $\hbar$.
\end{lemma}
\begin{proof}
$\delta$ is an algebra homomorphism, by Proposition~\ref{prop:step3}, and so is $\varepsilon\otimes1$ on $\cD^\natural$, by Lemma~\ref{lem:counit-props}(3). Both $\delta, \varepsilon\otimes 1$ 
are graded of degree $0$, and $G$-equivariant. For $z\in Z$, we have:
\[
\Theta_\varepsilon(\mu(z))=(\varepsilon\otimes1)(1\otimes\mu(z))=\mu(\varepsilon(1))\mu(z)=\mu(z)
\]
Similarly, $\Theta_\varepsilon(i(y))=i(y)$. Modulo $\hbar$, $\delta$ is the coaction of the $J_L$-action on $X$, and $\bar\varepsilon$ is restriction to the unit section $u$. Thus, $\bar\Theta_\varepsilon=(u^*\otimes1)\circ\mathrm{act}^*=\mathrm{id}$, by the unit axiom of a group action.
\end{proof}

\begin{remark}[\emph{The grading}]\label{rem:grading} 
The degrees below are Kazhdan degrees (\S\ref{sec:asymptotic}). Modulo $\hbar$, the grading of $\Oc(X)$, $X=G\times_U(\psi_L+\ufr^\perp)$, comes from the $\Gm$-action:
\[
t\cdot(g,\xi)_U=\big(g\lambda_N(t)^{-1},\ t^2\Ad(\lambda_N(t))\,\xi\big)_U;\qquad t\in \Gm, \quad (g,\xi)_U \in G\times_U (\psi_L+\ufr^\perp)
\]
which commutes with $G$ and is compatible with the $J_L$-action. As $\mu_X(g,\xi)_U=\Ad(g)\xi$, $\mu_X(t\cdot x)=t^2\mu_X(x)$, and the dilation does not preserve Kostant slice $\kappa_G$. We identify $\g^*\cong\g$, and take $\kappa_G(\cc_G)=e+\g^f :=e + Z_{\g}(f) $, for a principal $\mathfrak{sl}_2$-triple $(e,h,f)$, where $h=d\gamma(1)$ for the  cocharacter $\gamma := 2\rho^\vee$ \footnote{the $2\rho^\vee$ of the Borel subgroup containing $e$}. Since the $G$-action \footnote{the left translation of $G$ on $X$: $h\in G$ acts by: $h\cdot (g,\xi)_U \mapsto (h\cdot g, \xi)_U$} commutes with the $\Gm$-action, we can twist the above $\Gm$-action as:
\[
t\ast (g,\xi)_U:=\gamma(t)^{-1}\cdot(t\cdot (g,\xi)_U) = \big(\gamma(t)^{-1}g\lambda_N(t)^{-1},\ t^2\Ad(\lambda_N(t))\,\xi\big)_U
\]
This $\Gm$ $*$-action satisfies: $\mu_X(t\ast x)=t^2\Ad(\gamma(t))^{-1}\mu_X(x)$. As $\Ad(\gamma(t))e=t^2e$, and $\g^f$ is $\Ad(\gamma(t))$-stable, we see $e+\g^f$ is stable under this twisted action $y\mapsto t^2\Ad(\gamma(t))^{-1}y$. Therefore, $\mathcal S=\mu_X^{-1}(e+\g^f)$ of Theorem~\ref{thm:gannon}(iii) is $\ast$-stable, and $\iota^*: \Oc(X)\to\Oc(\mathcal S)$ is graded for $\ast$. 
To summarize, the following diagram
\begin{equation}\label{eq:grading-diagram}
\begin{tikzcd}[column sep=large,row sep=large]
\mathcal S\arrow[r,hook, "\iota"]\arrow[d,"\pi_L"'] & X\arrow[r,"\mu_X"]\arrow[d,"\pi_L"] & \g\arrow[d,"\chi_G"'] \\
\cc_L\arrow[r,equal]\arrow[u,bend left=50,"\kappa_L^X"] & \cc_L\arrow[r,"\rho"] & \cc_G\arrow[u,bend right=50,"\kappa_G"']
\end{tikzcd}
\qquad\quad
\begin{aligned}
&\mathcal S:=\mu_X^{-1}(\kappa_G(\cc_G)),\\
&\pi_L\kappa_L^X=\mathrm{id},\quad \chi_G\kappa_G=\mathrm{id},\\
&\mu_X\kappa_L^X=\kappa_G\rho,
\end{aligned}
\end{equation}
commutes, and all its maps are $\Gm$-equivariant for
\[
\begin{array}{ll}
\mathcal{S} \subset X: & t\ast(g,\xi)_U=\big(\lambda_N(t)\,g\,\lambda_N(t)^{-1},\ t^2\Ad(\lambda_N(t))\,\xi\big)_U,\\[2pt]
\g: & t\ast y=t^2\Ad(\lambda_N(t))\,y,\\[2pt]
\cc_L,\ \cc_G: & \text{induced by the dilation }t^2,\ \ \deg\bar z_i=2d_i
\end{array}
\]
On $G$-invariant elements, such as ($D$, $\pi_L^*\C[\cc_L]$, $\xi_{\bar z}$) below, the factor $\gamma(t)^{-1}$ acts trivially. Thus, on them, $\Gm\ast$-action agrees with $\Gm\cdot$-action, so their $\ast$-degrees are just their Kazhdan degrees. By \eqref{eq:deg-c}, we have:
\[
\deg\bar z_i=2d_i\ge2,\qquad \deg\xi_{\bar z}=\deg\bar z-2,\qquad \Theta_\varepsilon=\mathrm{id}+\hbar^k\Psi\ \Rightarrow\ \deg\Psi=-2k .
\]
\end{remark}

\begin{lemma}[Rigidity]\label{lem:rigidity}
Let $D$ be a $G$-invariant derivation of $\Oc(X)$, homogeneous of negative degree, such that: $D(\mu_X^*\Sym(\g))=0$, and $D(\pi_L^*\C[\cc_L])=0$. Then $D=0$.
\end{lemma}
\begin{proof}
We need to use Theorem~\ref{thm:gannon}(i)--(iii), listed below:

(i) Kostant--Whittaker descent $\kappa_G^*:\mathrm{QCoh}(\g^*_\reg)^G\simeq\Oc(J_G)\text{-comod}$;

(ii) $\Oc(X)=\Oc(X_\reg)$;

(iii) $\mathcal S=X\times_{\g^*}\kappa_G(\cc_G)$ is a trivial $J_L$-torsor over $\cc_L$.

Recall that: $\mathrm{Lie}(J_L/\cc_L)=T^*\cc_L$, with sections $d\bar z\leftrightarrow\xi_{\bar z}$, the Hamiltonian vector fields $\pi_L^*\bar z$. Also recall that the map between group schemes:  $\rho^*J_G\to J_L$, is an isomorphism over the open locus $\cc_L^\circ\subset\cc_L$ of $\g$-regular semisimple classes.

Since $D$ is $\Sym(\g)$-linear and $G$-equivariant, it is an endomorphism of the $G$-equivariant quasi-coherent sheaf $\Oc(X)$ on $\g^*$. By (ii), $D$ is determined by the regular part $\Oc(X_{\reg})\to \g^*_\reg$. By (i), pulling back $D$ via $\iota^*$ it corresponds to a $J_G$-equivariant, $\C[\cc_L]$-linear derivation, $D_{\mathcal S}$,  of $\Oc(\mathcal S)$:
\begin{equation*}
\begin{tikzcd}[column sep=large,row sep=large]
\C[\cc_L]\arrow[r,"\pi_L^*"]\arrow[d,"="'] & \Oc(X_{\reg}) \arrow[r,"D"] \arrow[d,"\iota^*"'] & \Oc(X_{\reg})\arrow[d,"\iota^*"']\\
\C[\cc_L]\arrow[r,"\pi_L^*"] & \Oc(\mathcal{S}) \arrow[r, "D_\mathcal{S}"] & \Oc(\mathcal{S})
\end{tikzcd}    
\end{equation*}
Since $D$ vanishes on $\pi_L^*\C [\cc_L]$, with the commutative diagram above, we have $D_\mathcal{S}(\pi_L^* \C[\cc_L]) =0$. In other words, $D_\mathcal{S}$ can be viewed as a vertical vector field on the smooth $\cc_L$-scheme $\mathcal S$. Combining with the grading by $\Gm\ast$-action, as in Remark~\ref{rem:grading}, $\deg D_\mathcal{S} = \deg D <0$. 
By (iii), the fundamental vector fields, $\xi_{\bar z_1},\dots,\xi_{\bar z_r}$, for homogeneous generators $\bar z_i \in \C[\cc_L]$, gives a frame of $T_{\mathcal S/\cc_L} = \mathcal{S}\times_{\cc_L} \mathrm{Lie}(J_L/\cc_L)$:
\[
D_{\mathcal S}=\sum_if_i\,\xi_{\bar z_i},\quad f_i \in \Oc(\mathcal{S}) , \quad \deg f_i=\deg D_\mathcal{S}-2d_i+2\le\deg D_\mathcal{S}<0 .
\]
Over $\cc_L^\circ$, $J_G$-equivariance is $J_L$-invariance, and the $\xi_{\bar z_i}$ are already $J_L$-invariant, because $J_L$ is commutative. Thus, $f_i|_{\cc_L^\circ}$ are $J_L$-invariant, so we can write: $f_i=\pi_L^*(g_i)$, with $g_i\in\C[\cc_L^\circ]$. Since $\pi_L: \mathcal{S}\to \cc_L$ is faithfully flat, and $f_i$ is regular on $\mathcal S$, we deduce $g_i$ is regular on $\cc_L$ \footnote{for a faithfully flat map of domains $A\to B$, we have $A=B\cap\mathrm{Frac}(A)$. Take $A = \C[\cc_L]$, $B = \Oc(\mathcal{S})$.}. 
Now, $g_i$ is homogeneous of negative degree in $\C[\cc_L]$, but $\C[\cc_L]$ is non-negatively graded, with $\C$ in degree $0$, we see $g_i=0$, $\forall i$. So $D_{\mathcal S}=0$, and $D=0$.
\end{proof}

\begin{proposition}\label{prop:counit-id}
$\Theta_\varepsilon := (\varepsilon\otimes1)\circ\delta=\mathrm{id}_\cD$. This is \ref{d2}.
\end{proposition}
\begin{proof}
We show by induction on $k\ge1$, that $\Theta_\varepsilon\equiv\mathrm{id}$ modulo $\hbar^k$. The case $k=1$ is Lemma~\ref{lem:Theta}. Assume $\Theta_\varepsilon\equiv\mathrm{id}$ mod $\hbar^k$. Since $\cD$ is $\hbar$-torsion free, $\Theta_\varepsilon=\mathrm{id}+\hbar^k\Psi$ for a unique $\C[\hbar]$-linear $\Psi:\cD\to\cD$, homogeneous of degree $-2k$, because $\deg \hbar =2$. $\Psi$ is $G$-equivariant, because $\Theta_\varepsilon$ is. Also, $\Psi$ vanishes on $\mu(Z)$ and $i(U_\hbar(\g))$. Multiplicativity of $\Theta_\varepsilon$ gives:
\[
\Psi(dd')=\Psi(d)d'+d\Psi(d')+\hbar^k\Psi(d)\Psi(d'),
\]
Thus, the reduction $\bar\Psi$ is a derivation of $\cD/\hbar=\Oc(X)$. $\bar\Psi$ is $G$-invariant, of degree $-2k<0$, vanishing on $\mu_G^*\Sym(\g)$ (the reduction of $i(U_\hbar(\g))$) and on $\pi_L^*\C[\cc_L]$ (the reduction of $\mu(Z)$). By Lemma~\ref{lem:rigidity}, $\bar\Psi=0$, i.e.\ 
$\Theta_\varepsilon\equiv\mathrm{id}$ mod $\hbar^{k+1}$.
By induction,  $\Theta_\varepsilon-\mathrm{id} \in \bigcap_k\hbar^k\cD =0$ \footnote{$\bigcap_k\hbar^k\cD =0$, because $\cD$ is graded with $\deg\hbar=2$, and its graded pieces are $\hbar$-adically separated. More concretely, each $V$-isotypic component of $\cD$ is a finitely generated graded module over $Z$, by \ref{I1}}. Hence, we see $\Theta_\varepsilon=\mathrm{id}$, and $\delta$ is injective.
\end{proof}

\subsubsection*{Bijectivity}

\begin{theorem}\label{thm:deltaiso}
The coaction map
$\delta:\cD\to\cD^\natural$ is an isomorphism, and so is $\tilde\delta:\tE_L\to\widetilde D_V$, for every $V\in\Rep(G)$. The same holds for the fiber over $\hbar=0$, $\bar\delta:\bE_L\to\{a\in\bar\HH_L\otimes_{\bS}\bE_L:\ \xi_{\bar z}a=\bar\theta_{0,z}a\ \forall z\}$ is an isomorphism.
\end{theorem}
\begin{proof}
By \ref{d2}, we have: $\widetilde D_V=\tilde\delta(\tE_L)\oplus C$, with $C=\ker(\varepsilon\otimes1)|_{\widetilde D_V}$. By Lemmas~\ref{lem:sat}(a), \ref{lem:generic}(a), $\rk\widetilde D_V=\sum_\lambda\dim V_\lambda=\rk\tE_L$, so $C$ is torsion, hence $C=0$, because $\widetilde D_V$ is torsion free. Faithful flatness gives the claim for $\delta$. At $\hbar=0$, we use \ref{d3}, $(\bar\varepsilon\otimes1)\bar\delta=\mathrm{id}$ and Lemma~\ref{lem:generic}(c), the proof is the same.
\end{proof}

\section{The Weyl group action}\label{sec:weyl}
We use the normalization of Remark~\ref{rem:nor}: $\St=\mathrm H_A(pt)$ with the linear $W$-action, and $\hc_L$, $\hc^L_G$ are restriction maps. Modulo $\hbar$, we write algebra automorphisms as pull-backs along automorphisms of varieties, denoted by the same letter. Throughout this section, $\W$ is viewed through its geometric description (Theorem~\ref{thm:Wgeo}(a)).

\subsection{Weyl action on $\W_{L,\hbar}$}
We denote:
\[
\Omega_L:=\{w\in W:\ w\Delta_L=\Delta_L\},\qquad N_W(W_L)=W_L\rtimes\Omega_L,\qquad \Omega_L\cong N_{\check G}(\check L)/\check L .
\]
Note that if $w\Phi_L=\Phi_L$, there is a unique $u\in W_L$, such that $uw\Phi_L^+=\Phi_L^+$. For $w\in N_W(W_L)$, we choose $n_w\in N_{\check G}(\check T)$ representing $w$. Since $w\Phi_L=\Phi_L$, $n_w$ will normalize $\check L$, and $n_w$ acts on the pair $(\check L(\mathcal O)\rtimes\Gm,\Gr_{\check L})$, by conjugation and left translation. The following Lemma is simple to see.

\begin{lemma}\label{lem:Wact}
The elements in $N_W(W_L)$ act on $\W_{L,\hbar}$, as algebra automorphism, with:
\begin{enumerate}[label=(\alph*)]
\item Write $\sigma_w:=(n_w)_*$. $\sigma_w$ is a graded algebra automorphism of $\W_{L,\hbar}=\mathrm H^{\check L(\mathcal O)\rtimes\Gm}_{BM}(\Gr_{\check L})$ (Theorem~\ref{thm:Wgeo}(a)), independent of $n_w$. Moreover, $w\mapsto\sigma_w$ defines an action of $N_W(W_L)$, trivial on $W_L$. Thus, it gives an action of $\Omega_L=N_W(W_L)/W_L$.
\item $n_w$ acts on $\Zl=\mathrm H_{\check L(\mathcal O)\rtimes\Gm}(pt)=\St^{W_L}$ by $w$. We have:
\[
\sigma_w\circ\sP(z)=\sP(wz)\circ\sigma_w,\qquad \sigma_w\circ\sC(z)=\sC(wz)\circ\sigma_w,\qquad \sigma_w(z)=wz,\qquad \forall z\in\Zl
\]
\item $w\circ\hc^L_G=\hc^L_G$.
\item Modulo $\hbar$, $\bar\sigma_w$ becomes an automorphism of the group scheme $J_L$, which covers the action $w:\cc_L\to\cc_L$. $n_w$ acts on $\bar\HH_L=\Oc(\tfr^*\times_{\cc_L}J_L)$, by $w\times\bar\sigma_w$. Under the identification in Proposition~\ref{prop:HL}(c), this is:
\[
\bar\HH_L|_{\check\beta\neq0}=\Oc(T\times\tfr^*_{L\text{-}rs}),\qquad n_w: (t,y)\mapsto(wt,wy)
\]
\end{enumerate}
\end{lemma}
\begin{proof}
(a) Convolution is natural for automorphisms of $(\check L(\mathcal O),\Gr_{\check L})$, and the connected group $\check L\subset\check L(\mathcal O)$ acts trivially on equivariant homology. Different choices of $n_w$ differ by $\check T$, and $n_w\in\check L$ for $w\in W_L$. (b) Naturality of equivariant parameters and characteristic classes, see Theorem~\ref{thm:Wgeo}(a). $n_w$ acts on $\mathrm H_A(\pt)$ by $w$, preserving $\St^{W_L}$. (c) $\hc^L_G$ is the restriction $\mathrm H_{\check G(\mathcal O)\rtimes\Gm}(\pt)\to\mathrm H_{\check L(\mathcal O)\rtimes\Gm}(\pt)$, and $n_w\in\check G$ acts trivially on $\mathrm H_{\check G(\mathcal O)\rtimes\Gm}(\pt)$. (d) By localization, $n_w[t^\lambda]=[t^{w\lambda}]$ in $\HH_L$, and $[t^\lambda]\leftrightarrow e^\lambda$.
\end{proof}

For $L=T$, we have $\Omega_T=W$, $\W_{T,\hbar}=D_\hbar(T)$, and $\sigma_w(e^\eta s)=e^{w\eta}\,w(s)$.

\subsection{Weyl action on $D_\hbar(G/U,\psi_L)$}

\begin{proposition}\label{prop:weyl}
For $w\in N_W(W_L)$, $\sigma_w\otimes\mathrm{id}$ is a graded $G$-equivariant algebra automorphism of $\cB = (\W\otimes_{\Zg} D^\psi)^{\Zg}$, fixing $1\otimes i^\psi(x)$. We pull this action back via $\Phi_\hbar: \cD \xrightarrow{\sim} \cB$, gives:
\[
\sigma^{\cD}_w:=\Phi_\hbar^{-1}\circ(\sigma_w\otimes\mathrm{id})\circ\Phi_\hbar
\]
It is an action of $N_W(W_L)$ on $\cD$, trivial on $W_L$. $\sigma_w^{\cD}$'s are graded $G$-equivariant algebra automorphisms of $\cD$, with:
\[
\sigma^{\cD}_w(i(x))=i(x),\qquad \sigma^{\cD}_w(\mu(z))=\mu(wz);\qquad x\in U_\hbar(\g),\ z\in\Zl.
\]
This is Theorem~\ref{thm:weyl-intro}(a).
\end{proposition}
\begin{proof}
By Lemma~\ref{lem:Wact}(b),(c), $\sigma_w$ commutes with $\sP\circ\hc^L_G$ and $\sC\circ\hc^L_G$. Thus, $\sigma_w\otimes\mathrm{id}$ preserves the tensor relation over $\Zg$, and the equalizer condition \eqref{eq:red}. Moreover, it is multiplicative for: $(w\otimes d)(w'\otimes d')=w'w\otimes dd'$. By \eqref{eq:main-strong}, we have:
\[
\sigma^\cD_w(i(x))=\Phi_\hbar^{-1}(1\otimes i^\psi(x))=i(x),\quad \sigma^\cD_w(\mu(z))=\Phi_\hbar^{-1}(\sigma_w(z)\otimes1)=\mu(wz)
\]
\end{proof}

\begin{definition}\label{def:GG}
For $L=T$, $w \in W$,  we denote $\mathrm{GK}_w:=\sigma^{D_\hbar(G/U)}_w$. This is the Gelfand--Graev action of \cite{ginzburg2022differentialoperatorsgugelfandgraev}. It is defined there in the same way. $\mathrm{GK}_w$ is $\St$-semilinear: $\mathrm{GK}_w(\mu_T(s))=\mu_T(ws)$.
\end{definition}

\begin{proposition}[\emph{Classical limit}]\label{prop:weyl-classical}
Modulo $\hbar$, $\sigma^\cD_w$ is a $G$-equivariant Poisson automorphism, $\bar\sigma_w^* \in \mathrm{Aut} (\Oc(X)) = \mathrm{Aut}(\Oc(X_\reg))$.
The following diagram commutes:
\begin{equation}\label{eq:weyl-classical}
\begin{tikzcd}[column sep=large,row sep=large]
J_L\times_{\cc_L}Z_{\rm Miura}\arrow[r,equal]\arrow[d,"\bar\sigma_w\times w_Z"'] & J_L\times_{\cc_G}T^*_\psi(G/N)\arrow[r,"a"]\arrow[d,"\bar\sigma_w\times\mathrm{id}"] & X_\reg\arrow[r,"{(\mu_X,\pi_L)}"]\arrow[d,"\bar\sigma^X_w"] & \g^*_\reg\times_{\cc_G}\cc_L\arrow[d,"\mathrm{id}\times w"]\\
J_L\times_{\cc_L}Z_{\rm Miura}\arrow[r,equal] & J_L\times_{\cc_G}T^*_\psi(G/N)\arrow[r,"a"] & X_\reg\arrow[r,"{(\mu_X,\pi_L)}"] & \g^*_\reg\times_{\cc_G}\cc_L
\end{tikzcd}
\end{equation}
Here $\bar\sigma_w$ is the automorphism of $J_L$, which covers $w:\cc_L\to\cc_L$, as in Lemma~\ref{lem:Wact}(d); $w_Z(g,c)=(g,wc)$, under $Z_{\rm Miura}\cong G\times\cc_L$, and the action map $a$: $(j,x)\mapsto j\cdot x$, is the quotient by $J_G$, i.e.\ $X_\reg\cong T^*_\psi(G/N)\times^{J_G}J_L$. Hence, $\bar\sigma^X_w$ is induced by $\mathrm{id}\times\bar\sigma_w$.
\end{proposition}
\begin{proof}
First, $\Phi_0=a^*$, by Proposition~\ref{prop:classical}, and $\sigma_w\otimes\mathrm{id}$ becomes $(\bar\sigma_w\times\mathrm{id})^*$ on $\MM_0=\Oc(J_L\times_{\cc_G}T^*_\psi(G/N))$: this is the middle square. The left square is the identification $Z_{\rm Miura}=\cc_L\times_{\cc_G}T^*_\psi(G/N)$, as $\bar\sigma_w$ covers $w$, and $w$ is the identity on $\cc_G$. The right square is $\sigma^\cD_w(i(x))=i(x)$, $\sigma^\cD_w(\mu(z))=\mu(wz)$, by Proposition~\ref{prop:weyl}.
\end{proof}

\begin{lemma}\label{lem:phi-equiv}
Let $w\in N_W(W_L)$ act on $J_{L,\tfr}=\tfr^*\times_{\cc_L}J_L$, by $w\times\bar\sigma_w$; and let $w$ act on $J_T=T\times\tfr^*$ diagonally. Then $\rho_L:J_{L,\tfr}\to J_T$ of Lemma~\ref{lem:eigen}(b) is $N_W(W_L)$-equivariant.
\end{lemma}
\begin{proof}
Both $\rho_L\circ w$ and $w\circ\rho_L$ are morphisms $J_{L,\tfr}\to J_T$, covering the base $w:\tfr^*\to\tfr^*$. Since $J_{L,\tfr}$ is flat over $\tfr^*$, it suffices to compare $\rho_L\circ w$ and $w\circ\rho_L$ over $\tfr^*_\beta$. There, $\rho_L$ is the identification of Proposition~\ref{prop:HL}(c), and both are $(t,y)\mapsto(wt,wy)$, by Lemma~\ref{lem:Wact}(d).
\end{proof}

\subsection{Comparison with the Gelfand--Graev action}

\begin{theorem}\label{thm:weyl-GG}
Let $w\in N_W(W_L)$ act on $D_\hbar(T)$ by $\sigma_w$ for $L=T$. Then $w\otimes\sigma^\cD_w$ is a well-defined automorphism of $\cB^T$, and
\[
\Phi^T_\hbar\circ\mathrm{GK}_w=(w\otimes\sigma^\cD_w)\circ\Phi^T_\hbar .
\]
This is Theorem~\ref{thm:weyl-intro}(c).
\end{theorem}
\begin{proof}
\emph{Well-defined}. Note that $w$ preserves $\hc_L(\Zl)=\St^{W_L}$, and acts there as on $\Zl$, by Lemma~\ref{lem:Wact}(b), and being semilinear, $\sigma^\cD_w(\mu(z))=\mu(wz)$. Therefore, $w\otimes\sigma^\cD_w$ respects the relations of $\cB^T$ and the product.

\emph{Reduction to $\hbar=0$}. We define:
\[
\rho_w:=(\Phi^T_\hbar)^{-1}(w\otimes\sigma^\cD_w)\Phi^T_\hbar,\qquad \Xi_w:=\mathrm{GK}_w^{-1}\circ\rho_w
\]
Then $\Xi_w$ is a graded $G$-equivariant algebra automorphism of $D_\hbar(G/U)$, of degree $0$. It fixes $i(U_\hbar(\g))$, by Propositions~\ref{prop:PhiT-strong}, \ref{prop:weyl}. It also fixes $\mu_T(\St)$, by Proposition~\ref{prop:PhiT-strong}:
\[
\rho_w(\mu_T(s))=(\Phi^T_\hbar)^{-1}(ws\otimes1)=\mu_T(ws)=\mathrm{GK}_w(\mu_T(s)).
\]
If we show: $\Xi_w\equiv\mathrm{id}$ modulo $\hbar$, then we can apply the proof of Proposition~\ref{prop:counit-id}, with Lemma~\ref{lem:rigidity} for $L=T$ \footnote{ In that case $X=T^*(G/U)$, $\cc_T=\tfr^*$}. It then follows $\Xi_w=\mathrm{id}$.

\emph{The torsor computation}. All fiber products below are over $\tfr^*$. Denote $Y:=J_T\times J_{L,\tfr}\times\TpsiUt$, and define:
\[
\begin{gathered}
a_L:J_{L,\tfr}\times\TpsiUt\to X_\tfr,\ (k,p)\mapsto k\cdot j(p),\qquad b:J_T\times X_\tfr \to T^*(G/U),\ (h,z)\mapsto h\cdot m(z),\\
a_T:=b\circ(\mathrm{id}\times j):J_T\times\TpsiUt\to T^*(G/U),\qquad \varphi:Y\to J_T\times\TpsiUt,\ (h,k,p)\mapsto(h\,\rho_L(k),p).
\end{gathered}
\]
Then $\Phi_0$, base changed to $\tfr^*$, is $a_L^*$ by Proposition~\ref{prop:classical}; $\Phi^T_0=b^*$ by Proposition~\ref{prop:clNT} and Remark~\ref{rem:deltaT};  $a_T$ is the map $a$ of Proposition~\ref{prop:weyl-classical} for $L=T$, whose Miura map is $m\circ j$. By Proposition~\ref{prop:torsor}(b), $h\cdot m(k\cdot j(p))=h\rho_L(k)\cdot m(j(p))$, in other words:
\[
c:=b\circ(\mathrm{id}\times a_L)=a_T\circ\varphi:\ Y\to T^*(G/U).
\]
Let $w$ acts on $J_T$ diagonally, on $J_{L,\tfr}$ by $w\times\bar\sigma_w$, on $\TpsiUt$ through $\tfr^*$, and on $X_{\tfr,\reg}=\tfr^*\times_{\cc_L}X_\reg$ by $\bar\sigma_{X,\reg}:=w\times\bar\sigma^X_w$. We write $w$ for the induced actions on products, so that: $w=w\times\bar\sigma_{X,\reg}$ on $J_T\times X_\tfr$. Then we have the following commutative diagram:
\begin{equation}\label{eq:torsor-diagram}
\begin{tikzcd}[column sep=normal,row sep=large]
\Oc(T^*(G/U))\arrow[r,"b^*"]\arrow[d,"\bar\rho_w"']\arrow[dr,phantom,"\scriptstyle(1)"] & \Oc(J_T\times X_{\tfr})\arrow[r,"(\mathrm{id}\times a_L)^*"]\arrow[d,"w^*"]\arrow[dr,phantom,"\scriptstyle(2)"] &[1.2em] \Oc(Y)\arrow[d,"w^*"] & \Oc(J_T\times\TpsiUt)\arrow[l,"\varphi^*"']\arrow[d,"w^*"]\arrow[dl,phantom,"\scriptstyle(3)"] & \Oc(T^*(G/U))\arrow[l,"a_T^*"']\arrow[d,"\overline{\mathrm{GK}}_w"]\arrow[dl,phantom,"\scriptstyle(4)"]\\
\Oc(T^*(G/U))\arrow[r,"b^*"'] & \Oc(J_T\times X_{\tfr})\arrow[r,"(\mathrm{id}\times a_L)^*"'] &[1.2em] \Oc(Y) & \Oc(J_T\times\TpsiUt)\arrow[l,"\varphi^*"] & \Oc(T^*(G/U))\arrow[l,"a_T^*"]
\end{tikzcd}
\end{equation}
The commutativity of (1) is the definition of $\rho_w$ modulo $\hbar$: because $\Phi^T_0=b^*$, and $w\otimes\sigma^\cD_w\equiv(w\times\bar\sigma_{X,\reg})^*$. (2) is the middle square of \eqref{eq:weyl-classical}, base changed to $\tfr^*$. (3) is Lemma~\ref{lem:phi-equiv}. (4) is \eqref{eq:weyl-classical} for $L=T$. In each row both composites $\Oc(T^*(G/U))\to\Oc(Y)$ are $c^*$, therefore,
\[
c^*\,\bar\rho_w=w^*c^*=c^*\,\overline{\mathrm{GK}}_w .
\]
The image of $c$ is $T^*(G/U)_\reg$, by Proposition~\ref{prop:torsor}(a), and $\Oc(T^*(G/U))=\Oc(T^*(G/U)_\reg)$. Thus, $c^*$ is injective, and we have: $\bar\rho_w=\overline{\mathrm{GK}}_w$, as desired.
\end{proof}

\begin{remark}\label{rem:weyl-WL}
For $w\in W_L$, $\sigma^\cD_w=\mathrm{id}$, and Theorem~\ref{thm:weyl-GG} becomes: $\Phi^T_\hbar\circ\mathrm{GK}_w=(w\otimes\mathrm{id})\circ\Phi^T_\hbar$. This means: the Gelfand--Graev action of $W_L$, is coming from the action of $W_L$ on the factor $D_\hbar(T)$ in $\cB^T$, which fixes $\hc_L(\Zl)=\St^{W_L}$. The quotient, $\Omega_L =N_W (W_L)/W_L$, will act on both factors, $D_\hbar(T)$ and $\cD$.
\end{remark}

\section{Geometric interpretation}\label{sec:geometry}
In this last section, we explain the geometric intuition behind the constructions. Nothing here is used elsewhere. That is, we didn't use the costalk descriptions in previous sections.

\subsection*{Costalk restriction}\label{sec:geo-costalk}
Denote the regular preverse sheaf: $\IC_\reg=\bigoplus_V \IC_V\otimes V^*$ on $\Gr_{\check G}$, and the embedding $\rho:\Gr_{\check L}\hookrightarrow\Gr_{\check G}$.

\begin{theorem}[\cite{macerato2026equivariantlevirestriction}]\label{thm:G}
There is a $G$-equivariant isomorphism of graded $\C[\hbar]$-algebras:
\[
\cD\xrightarrow{\sim}\mathrm H_{\check L(\mathcal O)\rtimes\Gm}(\Gr_{\check L},\rho^!\IC_\reg)
\]
with the following properties. $\sL(z)$ is multiplication by the equivariant parameter $z$, and $\sR(z)=c_z\cup-$ is the characterist class.  After moduling $\hbar$, the $J_L$-action, induced by $\Oc(J_L)=\mathrm H_{BM}^{\check L(\mathcal O)}(\Gr_{\check L})$, is the canonical action on $X=T^*(G/U_P)/\!\!/_{\psi_L}U_L$. In particular $\tE_L\cong \mathrm H_A(\Gr_{\check L},\rho^!\IC_V)$, $\sR(z)=c_z\cup-$.
\end{theorem}

Therefore, Theorem~\ref{thm:main} can be viewed as the quantization of \eqref{eq:ginzburg}, for $\check H=\check L$, the case of Levi subgroup:
\[
\Oc(J_L)\rightsquigarrow\W_{L,\hbar},\qquad \Oc(T^*_\psi(G/N))\rightsquigarrow D^\psi,\qquad (-)^{J_G}\rightsquigarrow(-)^{\Zg},
\]
and modulo $\hbar$ it is Gannon's theorem.

\subsection*{The coaction}\label{sec:geo-coaction}
$\W_{L,\hbar}$ is a convolution algebra, acting on $\mathrm H_{\check L(\mathcal O)\rtimes\Gm}(\Gr_{\check{L}}, -)$ of $\check L(\mathcal O)$-equivariant complexes on $\Gr_{\check L}$. Then, $\delta$ is this action on $\rho^!\IC_\reg$, written as a coaction. Denote the cohomology by $\mathbf H:=\mathrm H_{\check L(\mathcal O)\rtimes\Gm}(\Gr_{\check L})$, then $\mathbf H$ is dual to $\W$ over $Z$. We take dual bases $\{w_j\} \subset \W$, $\{w_j^*\} \subset \mathbf H$, then the coaction $\delta$, the counit $\varepsilon$, are given by:
\[
\delta(c)=\sum_jw_j\otimes(w_j^*\cup c),\qquad \varepsilon=a_*:\mathrm H^{\check L(\mathcal O)\rtimes\Gm}_{BM}(\Gr_{\check L})\to\mathrm H^{\check L(\mathcal O)\rtimes\Gm}_{BM}(\pt)=Z 
\]
Again, we see $\delta$ lands in the equalizer, because $-\cap c_z$ is adjoint to $c_z\cup-=\sR(z)$. \ref{d2} holds, simply due to: $\sum_j\varepsilon(w_j)w_j^*=1$. Multiplicativity is the duality between convolution and coproduct. \ref{d3} follows from the classical limit of Theorem~\ref{thm:G}.

\subsection*{Eigenspaces are costalks}\label{sec:geo-eigen}
Let $\mathcal F$ be $\rho^!\IC_V$ on $\Gr_{\check L}$, or $\mathcal F = \IC_V$ on $\Gr_{\check G}$. Denote the embedding $i_\eta:\{t^\eta\}\hookrightarrow\Gr$.  Note that we have: $i_\eta^!\rho^!\IC_V=i_\eta^!\IC_V$. To be simple, we denote $H \in \{L,G\}$.
\begin{itemize}
\item \emph{Generic structure:} $\tE_{H,K}=\bigoplus_\eta i_{\eta*}\mathrm H_A(i_\eta^!\mathcal F)_K$, with $c_z\cup-=c_z|_{t^\eta}=\tau_\eta(\hc_Zz)$, and rank $\dim V_\eta$. This corresponds to Lemma~\ref{lem:generic}(a).
\item \emph{Eigenspace $=$ costalk:} $\tE_H^{(\eta)}=i_{\eta*}\mathrm H_A(i_\eta^!\mathcal F)$. Corollary~\ref{cor:costalk} reflects parity vanishing.
\item \emph{Miura map $=$ push-forward:} $\tilde\nu\leftrightarrow\rho_*:\mathrm H_A(\Gr_{\check L},\rho^!\IC_V)\to\mathrm H_A(\Gr_{\check G},\IC_V)$. It is an isomorphism, after inverting the normal weights, i.e.\ the $\alpha$-walls (Proposition~\ref{prop:A}, Corollary~\ref{cor:nubeta}). Equalizer conditions are exactly what cut out costalks (Theorem~\ref{thm:seq}).
\end{itemize}

\subsection*{Costalks along $\Gr_{\check L}$}\label{sec:geo-GK}
We give the analogue of \cite[Thm.~1.4.1]{ginzburg2022differentialoperatorsgugelfandgraev}, for $\check L\subset\check G$ in place of $\check T\subset\check G$. Let $\mathcal F:=\IC_V$, $\Gr_{\check L}=\bigsqcup_\lambda\Gr^\lambda_{\check L}$, where $\lambda\in\pi_1(\check L)$. Denote $\rho_\lambda:\Gr^\lambda_{\check L}\hookrightarrow\Gr_{\check G}$, and $Y_\lambda:=\Gr^\lambda_{\check L}\cap\operatorname{supp}(\mathcal F)$, a finite union of $\check L(\mathcal O)$-orbits.

\begin{theorem}\label{thm:geo-GK}
The adjunction $\rho_{\lambda*}\rho_\lambda^!\mathcal F\to\mathcal F$ induces an isomorphism:
\[
\Theta_\lambda:\ \mathrm H_A(\Gr^\lambda_{\check L},\rho_\lambda^!\mathcal F)\xrightarrow{\ \sim\ }\Hom_{\mathrm H_A(\Gr_{\check G})}\big(\mathrm H_A(Y_\lambda),\,\mathrm H_A(\Gr_{\check G},\mathcal F)\big),
\]
where $\Theta_\lambda(x)(h)=\rho_{\lambda*}(h\cup x)$. For $L=T$: $Y_\lambda=\{t^\lambda\}$, $\mathrm H_A(Y_\lambda)=\mathrm H_A(\Gr_{\check G})/\mathcal J_\lambda$ with $\mathcal J_\lambda=\ker i_\lambda^*$, and the right side is $\mathrm H_A(\Gr_{\check G},\mathcal F)^{\mathcal J_\lambda}$. So this is \cite[Thm.~1.4.1]{ginzburg2022differentialoperatorsgugelfandgraev}.
\end{theorem}
As in \cite[(1.4.3)]{ginzburg2022differentialoperatorsgugelfandgraev}, the theorem says that $\mathrm H_A$ induces:
\[
\mathrm{Ext}_A(\rho_{\lambda!}\C_{Y_\lambda},\mathcal F)\xrightarrow{\ \sim\ }\Hom_{\mathrm H_A(\Gr_{\check G})}\big(\mathrm H_A(\rho_{\lambda!}\C_{Y_\lambda}),\mathrm H_A(\mathcal F)\big).
\]
This is exactly a shadow of purity results in \cite{ginzburg2025pointwisepurityderivedsatake}, quantized, i.e.\, with the loop rotation turning on.

\begin{proof}
First, $\Theta_\lambda$ is $\mathrm H_A(\Gr_{\check G})$-linear by the projection formula. $\Theta_\lambda$ is injective, because $\Theta_\lambda(x)(1)=\rho_{\lambda*}x$, and $\rho_*$ is injective on $\mathrm H_A(\Gr_{\check L},\rho^!\mathcal F)\cong\tE_L$ (Theorem~\ref{thm:G}; free over $\St$), being an isomorphism after localization, as all $A$-fixed points $t^\eta$ of $\Gr_{\check G}$ lie in $\Gr_{\check L}$. Summing over $\lambda$, with $Y:=\bigsqcup_\lambda Y_\lambda$, it suffices to compare Poincar\'e series:
\[
P\big(\mathrm H_A(\Gr_{\check L},\rho^!\mathcal F)\big)\ \overset{\ref{thm:G}}{=\!=\!=}\ P(\tE_L)\ \overset{\ref{thm:main}}{=\!=\!=}\ P(\widetilde{\cB}_V)\ \overset{\ref{thm:Wgeo}}{=\!=\!=}\ P\Big(\Hom_{\mathrm H_A(\Gr_{\check G})}\big(\mathrm H_A(Y),\mathrm H_A(\Gr_{\check G},\mathcal F)\big)\Big).
\]
The middle equality is $\tilde\kappa\circ\tilde\delta:\tE_L\xrightarrow{\sim}\widetilde{\cB}_V$ (\S\ref{sec:basechange}). For the last, recall that: $\widetilde{\cB}_V=\{a\in\HH_L\otimes_{\St}\tE_G:\ \sC(\hc^L_Gz)a=\sR(z)a\ \forall z\in\Zg\}$, with $\HH_L=\mathrm H^A_{BM}(\Gr_{\check L})$, $\sC(z)=-\cap c_z$, $\tE_G=\mathrm H_A(\Gr_{\check G},\mathcal F)$, $\sR(z)=c_z\cup-$ (Theorem~\ref{thm:Wgeo}). For $Y'\subset\Gr_{\check L}$ closed and paved, we have: $\mathrm H^A_{BM}(Y')=\Hom_{\St}(\mathrm H_A(Y'),\St)$, with $-\cap c$ dual to $c\cup-$. Since $c_z|_{\Gr_{\check L}}=c_{\hc^L_Gz}$, the elements of $\widetilde{\cB}_V$, supported on $Y'$, are the $\St[c_z]_{z\in\Zg}$-linear maps: $\mathrm H_A(Y')\to\tE_G$. For $Y\subset Y'$, these are $\mathrm H_A(\Gr_{\check G})$-linear, and factor through $\mathrm H_A(Y)$. To see this, after localization, $\mathrm H_A$ becomes functions on the fixed points. Now, $c_z|_{t^\eta}=\tau_\eta(\hc z)$ separate those fixed points, and $\tE_{G,K}$ lives on the fixed points in $\operatorname{supp}(\mathcal F)$.
\end{proof}

In \cite[\S7.5]{ginzburg2022differentialoperatorsgugelfandgraev} the three equalities are \cite[Thm.~2.2.4]{ginzburg2014differentialoperatorsguaffine} (costalks), the isomorphism $\kappa_{V,\mu,\hbar}$ of \cite[Prop.~7.4.2]{ginzburg2022differentialoperatorsgugelfandgraev}, and \cite[Thm.~6]{bezrukavnikov2008equivariantsatake} (global cohomology); here they are Theorem~\ref{thm:G}, Theorem~\ref{thm:main}, and Theorem~\ref{thm:Wgeo}.

\subsection*{The Iwahori filtration and pointwise purity}\label{sec:geo-purity}
$F_{\le\eta}\HH_L$ is the filtration by supports for $\Gr_{\check L}=\bigsqcup_\eta I_\eta$. Since $I_\eta\cong\mathbb A^{d(\eta)}$ contracts to $t^\eta$, so it only sees $\tE_L^{(\eta)}$ (Lemma~\ref{lem:leading}). Theorem~\ref{thm:surj} says the long exact sequences of the stratification split. Moreover, property $(\mathrm T)$ follows from pointwise purity of $\rho^!\IC_\reg$ \cite{ginzburg2025pointwisepurityderivedsatake}.
Local surjectivity at a $\beta$-wall is localization to the rationally smooth Schubert varieties of $\Gr_{\check G_\beta}$.

\subsection*{Transitivity}\label{sec:geo-trans}
By Theorem~\ref{thm:G} for $\check T$ and $\check L$, and $\rho_{\check T\subset\check G}^!=\rho_{\check T\subset\check L}^!\circ\rho^!$, Theorem~\ref{thm:relmain} is \eqref{eq:ginzburg} for $\check T\subset\check L$, applied to $\rho^!\IC_\reg$. Because $\Gr_{\check T}=\Lambda$, we see that $\mathrm H_A(\Gr_{\check T},\rho_{\check T\subset\check G}^!\IC_V)=\bigoplus_\eta\mathrm H_A(i_\eta^!\IC_V)$ matches with: $E_T(V)=\bigoplus_\eta E_T^{(\eta)}$, and $\nu'$ is restriction to the fixed points. Algebraically this is Proposition~\ref{prop:N}, the ``transitivity for a pair of Levi subgroups'' of \cite[\S4.4]{bezrukavnikov2008equivariantsatake}; geometrically \cite[\S3.4]{bezrukavnikov2008equivariantsatake}.

\subsection*{The Weyl group}\label{sec:geo-weyl}
Since $N_{\check G}(\check L)$ acts on $\Gr_{\check L}$, and preserves $\rho^!\IC_\reg$, so $\Omega_L$ acts on $\mathrm H_{\check L(\mathcal O)\rtimes\Gm}(\Gr_{\check L},\rho^!\IC_\reg)$. This will give $\sigma^\cD$ under Theorem~\ref{thm:G}, and $\sigma_w$ on $\W$ is its action on the convolution algebra. For $L=T$ this is the action of $W$ on $\bigoplus_\eta\mathrm H_A(i_\eta^!\IC_\reg)$, by permuting the fixed points, and that gives the Gelfand--Graev action. Theorem~\ref{thm:weyl-GG} is then the compatibility of the $N_{\check G}(\check L)\cap N_{\check G}(\check T)$-actions with $\rho^!_{\check T\subset\check G}=\rho^!_{\check T\subset\check L}\circ\rho^!$.

\bibliographystyle{alpha}
\bibliography{reference}

@misc{ginzburg2025pointwisepurityderivedsatake,
      title={Pointwise purity, derived Satake, and Symplectic duality},
      author={Victor Ginzburg},
      year={2025},
      eprint={2508.15958},
      archivePrefix={arXiv},
      primaryClass={math.RT},
      url={https://arxiv.org/abs/2508.15958},
}

@article{ginzburg2022differentialoperatorsgugelfandgraev,
      title={Differential operators on {$G/U$} and the {G}elfand--{G}raev action},
      author={Victor Ginzburg and David Kazhdan},
      journal={Advances in Mathematics},
      volume={403},
      year={2022},
      note={arXiv:1804.05295},
}

@article{ginzburg2014differentialoperatorsguaffine,
      title={Differential operators on {$G/U$} and the affine {G}rassmannian},
      author={Victor Ginzburg and Simon Riche},
      journal={Journal of the Institute of Mathematics of Jussieu},
      volume={14},
      number={3},
      pages={493--575},
      year={2015},
      note={arXiv:1306.6754},
}

@incollection{ginzburg2018nilheckealgebraswhittaker,
      title={Nil {H}ecke algebras and {W}hittaker {$\mathcal D$}-modules},
      author={Victor Ginzburg},
      booktitle={Lie groups, geometry, and representation theory},
      series={Progress in Mathematics},
      volume={326},
      publisher={Birkh\"auser},
      year={2018},
      note={arXiv:1706.06751},
}

@article{Gannon_2025,
   title={The Cotangent Bundle of {$G/U_P$} and {K}ostant--{W}hittaker Descent},
   volume={2025},
   ISSN={1687-0247},
   url={http://dx.doi.org/10.1093/imrn/rnae285},
   DOI={10.1093/imrn/rnae285},
   number={2},
   journal={International Mathematics Research Notices},
   publisher={Oxford University Press (OUP)},
   author={Gannon, Tom},
   year={2025},
   note={arXiv:2407.16844},
}

@article{bezrukavnikov2008equivariantsatake,
      title={Equivariant {S}atake category and {K}ostant--{W}hittaker reduction},
      author={Roman Bezrukavnikov and Michael Finkelberg},
      journal={Moscow Mathematical Journal},
      volume={8},
      number={1},
      pages={39--72},
      year={2008},
      note={arXiv:0707.3799},
}

@article{BFM2005,
      title={Equivariant homology and {K}-theory of affine {G}rassmannians and {T}oda lattices},
      author={Roman Bezrukavnikov and Michael Finkelberg and Ivan Mirkovi\'c},
      journal={Compositio Mathematica},
      volume={141},
      pages={746--768},
      year={2005},
}

@article{Kostant1978,
      title={On {W}hittaker vectors and representation theory},
      author={Bertram Kostant},
      journal={Inventiones Mathematicae},
      volume={48},
      pages={101--184},
      year={1978},
}

@misc{macerato2026equivariantlevirestriction,
      title={Equivariant Levi restriction}, 
      author={Mark Macerato and Wenqing Wei and Peisheng Yu},
      year={2026},
      eprint={2611.31669},
      archivePrefix={arXiv},
      primaryClass={math.RT},
      url={https://arxiv.org/abs/2611.31669}, 
}

@article{Broer1997,
author = {Broer, Abraham},
journal = {Journal für die reine und angewandte Mathematik},
pages = {153-170},
title = {A vanishing theorem for Dolbeault cohomology of homogeneous vector bundles.},
url = {http://eudml.org/doc/153961},
volume = {493},
year = {1997},
}

@article{PREMET20021,
title = {Special Transverse Slices and Their Enveloping Algebras},
journal = {Advances in Mathematics},
volume = {170},
number = {1},
pages = {1-55},
year = {2002},
issn = {0001-8708},
doi = {https://doi.org/10.1006/aima.2001.2063},
url = {https://www.sciencedirect.com/science/article/pii/S0001870801920638},
author = {Alexander Premet},
}

\Addresses

\end{document}